\documentclass[11pt, oneside, reqno]{amsart}
\usepackage[margin=2.5cm]{geometry}
\usepackage{tikz-cd}
\usepackage{amssymb,amsrefs, mathrsfs, bm, bbm, enumitem, tensor}
\usepackage{phoenician}
\usepackage{mathtools}
\usepackage[draft=false]{hyperref}
\usepackage[noabbrev,capitalise,nameinlink]{cleveref}
\usepackage{bookmark}
\hypersetup{                                                         
  pdfauthor={},
  pdftitle={},
  colorlinks=true, 
  linkcolor={},
    citecolor={},
    urlcolor={},
    linktocpage=true                                                      
}

\makeatletter \renewenvironment{proof}[1][\proofname]{ \par \pushQED{\qed} \normalfont \topsep=0pt \partopsep=0pt \trivlist \item[\hskip\labelsep\bfseries #1] \ignorespaces }{ \popQED \endtrivlist \@endpefalse } \makeatother

\usepackage{setspace} 

\usepackage{csquotes}

\usepackage{fancyhdr} 

\usepackage{parskip}
\usepackage{amsthm} \makeatletter \newenvironment{proofof}[1][Proof of]{ \par \pushQED{\qed} \normalfont \topsep6\p@\@plus6\p@\relax \trivlist \item[\hskip\labelsep\bfseries\upshape #1] }{ \popQED \endtrivlist \@endpefalse } \makeatother

\makeatletter \renewenvironment{proof}[1][\proofname]{ \par \pushQED{\qed} \normalfont \topsep2pt plus 1pt minus 1pt \trivlist \item[\hskip\labelsep\bfseries\upshape #1\@addpunct{.}] \ignorespaces }{ \popQED \endtrivlist \@endpefalse } \makeatother

\usepackage{enumitem} 

\setlist[enumerate]{label=\textup{(\arabic*)}}

\setlist[enumerate,1]{ label=(\arabic*), font=\normalfont }

\setlist[itemize]{ itemsep=0pt, parsep=0pt, topsep=0\baselineskip, partopsep=0pt } 

\setlist[enumerate]{ itemsep=0pt, parsep=0pt, topsep=0\baselineskip, partopsep=0pt }

\renewcommand{\proofname}{\textbf{\upshape Proof}}

\makeatletter \renewenvironment{proofof}[1][\textbf{\upshape Proof of}]{ \par \pushQED{\qed} \normalfont \topsep=0pt \partopsep=0pt \trivlist \item[\hskip\labelsep\bfseries #1] \ignorespaces }{ \popQED \endtrivlist \@endpefalse } \makeatother

\newcommand{\im}{{\rm{im}}}

\newcommand{\supp}{{\rm supp}}

\newtheorem{thm}{Theorem}[section]

\newtheorem*{thmA}{Theorem A}
\newtheorem*{corB}{Corollary B}

\newtheorem*{corC}{Corollary C}
\newtheorem*{thmD}{Theorem D}

\newtheorem*{thmE}{Theorem E}

\newtheorem*{thmG}{Theorem G}
\newtheorem*{thmH}{Theorem H}
\newtheorem*{thmI}{Theorem I}
\newtheorem*{thmJ}{Theorem J}
\newtheorem*{corF}{Corollary F}

\newtheorem{cor}[thm]{Corollary}

\newtheorem{lem}[thm]{Lemma}
\newtheorem{prp}[thm]{Proposition}

\theoremstyle{definition}

\newtheorem{rmk}[thm]{Remark}
\theoremstyle{remark}

\BeforeBeginEnvironment{rmk}{ \setlength{\topsep}{0pt} \setlength{\partopsep}{0pt} }

\numberwithin{equation}{section}

\makeatletter
\@namedef{subjclassname@2020}{%
  \textup{2020} Mathematics Subject Classification}
\makeatother

\begin{document}
\date{\today}
\title[Quasi-regular representations, algebraic covers, and singular ideals]{Quasi-regular representations, algebraic covers, and singular ideals
}

\author[Hume]{Jeremy B. Hume}
\address{Jeremy B. Hume, School of Mathematics and Statistics  \\
University of New South Wales\\ Kensington NSW 2052\\ Australia}
\email{jeremybhume@gmail.com}

\begin{abstract}
We use the theory of groupoid C*-algebras to characterize, for discrete amenable groups, when quasi-regular representations from subgroups weakly contain the left regular representation in terms of an algebraic property of the finite limits of the subgroups' conjugates. We provide an appropriate generalization to non-amenable groups. This leads to a characterization of when the singular ideal in an \'etale groupoid C*-algebra is zero in terms of an algebraic property of the underlying topology of the groupoid. As applications, we completely characterize when Nekrashevych algebras from self-similar groups are Kirchberg algebras and simplicity for holonomy groupoid C*-algebras of regular foliations on manifolds.
\end{abstract}

\thanks{This research was supported by ARC grant DP250100297.}
\maketitle

\vspace{-0.4cm}
\section*{Introduction}

The quasi-regular representation $\lambda_{\Gamma/\Lambda}$ of a discrete group $\Gamma$ associated to a subgroup $\Lambda$ is the fundamental example in Mackey's theory of induced representations \cite{M49} and occupies an important place in representation theory (\cite{AGV14}, \cite{B90}, \cite{M52}, \cite{BH97}), especially in regards to its relationship, through \emph{weak containment}, with the regular representation $\lambda_{\Gamma}$. For instance $\lambda_{\Gamma/\Lambda}$ is weakly contained in $\lambda_{\Gamma}$ if and only if $\Lambda$ is \emph{amenable} \cite{H64}.  A striking result of \cite{BKKMN17} says $\lambda_{\Gamma/\Lambda}$ weakly contains $\lambda_{\Gamma}$ for all amenable subgroups $\Lambda$ if and only if $\Gamma$ is \emph{C*-simple}. Recently in \cite{H25}, the last remaining obstacle in understanding C*-simplicity of \'etale groupoids was reduced to characterizing when quasi-regular representations weakly contain $\lambda_{\Gamma}$. 

We solve this problem for amenable groups and, more generally, prove an unconditional characterization of when \emph{symmetric} quasi-regular representations weakly contain the \emph{symmetric} regular representation. The answer is completely algebraic and follows from a more general result which explains the rigid nature of the solution - that the C*-kernel of a quasi-regular representation associated to $\Lambda$ equals \enquote{up to a set of measure zero in $B(\ell^{2}(\Gamma))$}  the joint C*-kernel of the quasi-regular representations associated to the \emph{finite} limits of conjugates of $\Lambda$ in the \emph{Chabauty topology}.

A quasi-regular representation $\lambda_{\Gamma/\Lambda}$ arises from the  action $\Gamma\curvearrowright\Gamma/\Lambda$ by translation on the left coset space of $\Lambda$, whereas the \emph{symmetric quasi-regular representation associated to $\Lambda$} of $\Gamma^{2}$ arises from the commuting left and right actions $\Gamma\curvearrowright \Gamma/\Lambda\backslash\Gamma\curvearrowleft\Gamma$ on the \emph{symmetric coset space}. The bi-regular representation, or as we say, the \emph{symmetric regular representation} $\sigma_{\Gamma}$ is the special case $\Lambda = \{e\}$. For subgroups $\mathcal{X}\subseteq \text{Sub}(\Gamma)$, denote $\sigma_{\Gamma/\mathcal{X}}:= \bigoplus_{\Lambda\in\mathcal{X}}\sigma_{\Gamma/\Lambda}$ and $\lambda_{\Gamma/\mathcal{X}}:= \bigoplus_{\Lambda\in\mathcal{X}}\lambda_{\Gamma/\Lambda}$.

Say a set $X$ is \emph{algebraically covered} by a collection of subsets $\mathfrak{X}$ if $\text{span}_{\mathbb{Q}}\{\mathbbm{1}_{Y\cap F}:Y\in\mathfrak{X}\} = \mathbb{Q}^{F}$ for every finite set $F\subseteq X$. Recall for unitary representations $\pi$ and $\vartheta$ of $\Gamma$, $\pi$ \emph{is weakly contained in }$\vartheta$ (written $\pi\prec\vartheta$) if the matrix coefficients of $\pi$ can be approximated pointwise by those of $\oplus_{\mathbb{N}}\vartheta$. They are \emph{weakly equivalent} if $\pi\prec\vartheta$ and $\vartheta\prec \pi$ and this is written $\pi\sim \vartheta$.

We state our results for collections of subgroups $\mathcal{X}\subseteq \text{Sub}(\Gamma)$ which are closed in the Chabauty topology (\cite{C50}, \cite{GL25}) and conjugation invariant. By \cite{BK26}, for any collection $\mathcal{Y}\subseteq \text{Sub}(\Gamma)$, $\lambda_{\Gamma/\mathcal{Y}}\sim \lambda_{\Gamma/\mathcal{X}}$, where $\mathcal{X}$ is the orbit closure of $\mathcal{Y}$ (the same is true for the symmetric versions), so the general case follows by adding \enquote{limits of conjugates} to the statements.

\begin{thmA}[\ref{thm:main_thm}]
    Let $\Gamma$ be a countable group and $\mathcal{X}$ a closed conjugation-invariant collection of subgroups. Then, $\sigma_{\Gamma}\prec \sigma_{\Gamma/\mathcal{X}}$ if and only if $\Gamma$ is algebraically covered by the cosets of finite subgroups in $\mathcal{X}$.
    \vspace{-10pt}
\end{thmA}
 We observe in Section \ref{ss:proof} that the finite subgroups that are \emph{minimal} with respect to containment are contained in the subgroup $\mathrm{T}(\Gamma)$ of torsion elements with finite conjugacy class, the \emph{torsion FC centre}, and $\Gamma$ is algebraically covered as above if and only if $\mathrm{T}(\Gamma)$ is algebraically covered by the cosets of finite minimal subgroups in $\mathcal{X}$.
 
\begin{corB}[\ref{cor:amen}]
     Let $\Gamma$ be a countable amenable discrete group and $\mathcal{X}$ a closed conjugation-invariant collection of subgroups. Then, $\lambda_{\Gamma}\prec \lambda_{\Gamma/\mathcal{X}}$ if and only if $\mathrm{T}(\Gamma)$ is algebraically covered by the cosets of finite minimal subgroups in $\mathcal{X}$.
    \vspace{-5pt}
\end{corB}
When $\Gamma$ is amenable, $\lambda_{\Gamma}\prec\lambda_{\Gamma/\mathcal{X}}$ is the same as  $\lambda_{\Gamma}\sim \lambda_{\Gamma/\mathcal{X}}$, so Corollary B provides an answer to the special case of the main question in \cite{BK26} of when two quasi-regular representations are weakly equivalent. It would be interesting to know whether the ideas developed here can answer this question in full for amenable groups. We mention an interesting case of Corollary B.

\begin{corC}
    Let $\Gamma$ be a countable amenable group with torsion-free FC centre and $\Lambda$ a subgroup. Then, $\lambda_{\Gamma}\sim \lambda_{\Gamma/\Lambda}$ if and only if there is $(\gamma_{n})\subseteq \Gamma$ such that $\gamma_{n}\Lambda\gamma^{\scriptscriptstyle-1}_{n}\to e$ in the Chabauty topology.
    \vspace{-5pt}
\end{corC}

To prove Theorem A we utilize the theory of groupoid C*-algebras to study quasi-regular representations. It was observed in \cite{H25} that the set of cosets $\Gamma/\mathcal{X}=\{\gamma\Lambda:\gamma\in\Gamma,\Lambda\in\mathcal{X}\}$ for a closed and conjugation-invariant collection $\mathcal{X}\subseteq\text{Sub}(\Gamma)$ has the structure of an \'etale groupoid, the \emph{coset groupoid}, given by inversion and pointwise multiplication of cosets (when it makes sense). It also appears for Lie groups in \cite{M22} and \cite{BHY25}. The map $\gamma\in\Gamma\to \gamma\mathcal{X}$ induces a *-homomorphism $i:C^{*}(\Gamma)\to C^{*}(\Gamma/\mathcal{X})$ such that  $\lambda_{\Lambda}\circ i =  \lambda_{\Gamma/\Lambda}$, where $\lambda_{\Lambda}$ is the \emph{left-regular representation of $\Gamma/\mathcal{X}$ at $\Lambda$}. Similarly, $\sigma_{\Gamma/\Lambda}$ factors through the \emph{symmetric regular representation of $\Gamma/\mathcal{X}$ at $\Lambda$}.  

In general, a unitary representation of $\Gamma$ which factors through $C^{*}(\Gamma/\mathcal{X})$ arises from a unitary representation $(U_{\gamma\Lambda})_{\gamma\Lambda\in\Gamma/\mathcal{X}}$ of $\Gamma/\mathcal{X}$ on a measurable vector bundle of Hilbert spaces $(H_{\Lambda})_{\Lambda\in\mathcal{X}}$ - this is Renault's Disintegration Theorem \cite{R87} and it is the main insight we employ from the theory of groupoid C*-algebras. Assuming $\sigma_{\Gamma}\prec\sigma_{\Gamma/\mathcal{X}}$, it allows us to decompose the canonical trace $\tau$ on $C^{*}_{r}(\Gamma)$ as the integral of states $(\tau_{\Lambda})_{\Lambda\in\mathcal{X}}$ whose Fourier coefficients are constant on cosets of $\Lambda\in\mathcal{X}$. 

The central role of the trace in our proof allows us to generalize Corollary B to groups satisfying \emph{Kirchberg's Factorization Property}, the groups for which $\tau$ is amenable on $C^{*}(\Gamma)$ \cite[6.4.2]{BO08}. Since this amenability is at the level of the universal group C*-algebra, we must replace $\lambda_{\Gamma/\mathcal{X}}$ with $\pi_{\Gamma/\mathcal{X}}$, the \emph{quasi-universal representation of $\Gamma$ associated to $\mathcal{X}$}, which is universal for representations of $\Gamma$ arising from unitary representations of $\Gamma/\mathcal{X}$. Let $\pi_{\Gamma}$ denote the universal representation of $\Gamma$.
\begin{thmD}[\ref{cor:KFP_alg_cover_char}]
    Let $\Gamma$ be a countable group satisfying Kirchberg's Factorization Property and $\mathcal{X}$ a closed conjugation-invariant collection of subgroups. Then, $\pi_{\Gamma}\prec \pi_{\Gamma/\mathcal{X}}$ if and only if $\mathrm{T}(\Gamma)$ is algebraically covered by the cosets of finite minimal subgroups in $\mathcal{X}$.
    \vspace{-7pt}
\end{thmD}
Our next result provides an explanation for the rigid behaviour of quasi-regular representations with respect to weak containment. Let $P$ denote the projection of $\ell^{2}(\Gamma)$ onto the closed linear span of $\mathbbm{1}_{\gamma\Lambda}$, where $\gamma\in\Gamma$ and $\Lambda\in\mathcal{X}$ is finite, and $\overline{(-)}^{\mathrm{w}}$ denote closure in the weak operator topology.
\begin{thmE}[\ref{cor:main_cor}, \ref{prp:loc_fin}, \ref{cor:amen_l.f._alg_char}, \ref{prp:q_mapping}]
Let $\Gamma$ be a countable group and $\mathcal{X}$ a closed conjugation-invariant collection of subgroups. Then,
    \begin{enumerate}
        \item  $\overline{\sigma_{\Gamma}\big(\ker(\sigma_{\Gamma/\mathcal{X}})\big)}^{\mathrm{w}}  = (I-P)\sigma_{\Gamma}(\Gamma\times\Gamma)''$,
        \vspace{5pt}
        \item $\overline{\lambda_{\Gamma}\big(\ker(\pi_{\Gamma/\mathcal{X}})\big)}^{\mathrm{w}} = \overline{\lambda_{\Gamma}\big(\ker(\pi_{\Gamma/\mathcal{X_{\mathrm{l.f}}}})\big)}^{\mathrm{w}},$ where $\mathcal{X}_{\mathrm{l.f}}$ is the locally finite subgroups in $\mathcal{X}$,
        \vspace{5pt}
        \item $\overline{\lambda_{\Gamma}\big(\ker(\lambda_{\Gamma/\mathcal{X}})\big)}^{\mathrm{w}} = (I-P)\lambda_{\Gamma}(\Gamma)''$ when the group generated by $\Lambda\in \mathcal{X}_{\mathrm{l.f}}$ is amenable,
        \vspace{5pt}
        \item $\tilde{\lambda}_{\Gamma}(\ker(\tilde{\lambda}_{\Gamma/\mathcal{X}})) = (I-P)\lambda_{\Gamma}(\Gamma)''$,
    \end{enumerate}
    where $\tilde{\lambda}_{\Gamma}$ and $\tilde{\lambda}_{\Gamma/\mathcal{X}}$ are the normal extensions to the universal group von-Neumann algebra.
   \vspace{-5pt}
\end{thmE}
By Theorem \ref{thm:main_thm}, the projection $P = I$ if and only if $\mathrm{T}(\Gamma)$ is algebraically covered by the cosets of finite minimal subgroups in $\mathcal{X}$, so Theorem A and Corollary B follow as corollaries. In general, $I-P$ is the projection representing $\overline{\sigma_{\Gamma}\big(\ker(\sigma_{\Gamma/\mathcal{X}_{\mathrm{f}}})\big)}^{\mathrm{w}}$ and $\overline{\lambda_{\Gamma}\big(\ker(\lambda_{\Gamma/\mathcal{X}_{\mathrm{f}}})\big)}^{\mathrm{w}}$ so Theorem E justifies our earlier statement of the C*-kernels being, up to a set of measure zero, that from the finite subgroups.

Given two representations $\pi$ and $\vartheta$, say $\pi$ is \emph{quasi contained} in $\vartheta$ (written $\pi\prec_{q}\vartheta$) if $\pi$ is unitarily equivalent to a subrepresentation of an amplification of $\vartheta$. The last equality in Theorem E shows quasi-regular representations possess a type of representational rigidity with respect to the left regular representation.
\begin{corF}[\ref{cor:q_contained}]
    Let $\Gamma$ be a countable amenable group and $\mathcal{X}$ a closed conjugation-invariant collection of subgroups. Then, $\lambda_{\Gamma}\prec \lambda_{\Gamma/\mathcal{X}}$ if and only if $\lambda_{\Gamma}\prec_{q}\lambda_{\Gamma/\mathcal{X}}$.
   \vspace{-5pt}
\end{corF}
A different form of rigidity for certain quasi-regular representations was noticed in \cite{BK26}. It would be interesting to investigate the conjugation rigidity in \cite{BK26} and the subgroups which display it using our groupoid techniques.

Our paper deals with one instance in which \'etale groupoid C*-algebras arise naturally and aid in the study of a problem, but there are many others, such as in problems concerning boundary actions of discrete groups \cite{KS22}, the structure and representation theory of semigroups \cite{S10}, classifying dynamical systems through topological invariants \cite{GPS95} and the geometry of foliations \cite{C82}. Therefore, understanding their fundamental structural properties, such as simplicity, is of great importance and has a broad range of applications across many areas of mathematics. 

In \cite{KKLRU24} (see also \cite{CEPSS19}), simplicity, more generally the ideal intersection property, of \'etale groupoid C*-algebras $C^{*}_{r}(G)$ is characterized  by groupoid properties except for the assumption the \emph{singular ideal} $J$, consisting of functions in $C^{*}_{r}(G)$ which vanish on a dense set, is zero. Note that $J = \{0\}$ necessarily if $G$ is Hausdorff, though this is not a reasonable assumption for many classes of groupoids, such as groupoids from foliations, germ groupoids of group actions, groupoids from semigroups and the Nekrashevych groupoids from self-similar groups.

A groupoid characterization for when $J=\{0\}$ was first asked for in \cite{CEPSS19}, and has remained elusive, with progress only in special cases  (\cite{H25}, \cite{GNSA25}, \cite{BGHL25}). The main result of \cite{BGHL25} provides a characterization of when the intersection of $J$ with the canonical dense *-subalgebra $\mathcal{C}_{c}(G)$ is zero. In \cite{H25}, it is shown, for groupoids with virtually torsion-free and solvable isotropy, $J\cap \mathcal{C}_{c}(G) = \{0\}$ if and only if $J = \{0\}$. 

As applications to our above work on quasi-regular representations, we provide the first completely groupoid-theoretic characterization of when $J = \{0\}$ for a vast class of \'etale groupoids. Moreover, the characterization only depends on the underlying topology of $G$. The fibres $J_{x}$ of $J$ in the isotropy group C*-algebras, for $x\in G^{0}$, (in the sense of \cite{CN24}) are calculated in \cite{H25}. Specifically, it is shown $J_{x}$ is the kernel of a coset groupoid representation weakly containing $\lambda_{G^{x}_{x}/\mathcal{X}(x)}$ for some associated closed and conjugation-invariant collection of subgroups $\mathcal{X}(x)\subseteq \text{Sub}(G^{x}_{x})$. Consequently, we can apply our results above to characterize  when $J = 0$ ($J_{x} = 0$ for all $x\in G^{0}$).

We say a finite set $F = \{g_{1},...,g_{n}\}\subseteq G$ is \emph{persistent} if for all open neighbourhoods $U_{i}$ of $g_{i}$ and compact sets $K$ disjoint from $F$, we have $F\subseteq \overline{\text{int}\big(\bigcap_{i} U_{i}\setminus K\big)}$.

\begin{thmG}[\ref{thm:KFP_iso_J_char}]
    Let $G$ be an \'etale groupoid with amenable isotropy groups. Then, the singular ideal $J = \{0\}$ if and only if $G$ is algebraically covered by its persistent sets.
    \vspace{-5pt}
\end{thmG}
The same characterization holds if we only assume the locally finite subgroups in $\mathcal{X}(x)$ generate amenable groups (Theorem \ref{thm:amen_l.f._iso_J_char}). It is shown in Proposition \ref{prp:persistent_char} that persistent sets are exactly the $G$-cosets of the \emph{finite subgroups} in $\mathcal{X}(x)$. The characterization in \cite{BGHL25} of when $J\cap\mathcal{C}_{c}(G) = \{0\}$, in the language of our paper, is equivalent to the $G$-cosets of \emph{all} subgroups in $\mathcal{X}(x)$, $x\in G^{0}$, forming an algebraic cover of $G$. In principle, it is easier to check when $J = \{0\}$, as the cover provided by the finite groups will be less complicated.

Moreover, one only needs to check whether isotropy groups are algebraically covered by its persistent sets, and there is a co-meagre set of $x\in G^{0}$ where this is automatic. Together with $G$-invariance of the collection of persistent sets, we see  the algebraic covering property only needs to checked at $G^{x}_{x}$ for some exceptional set of $x\in G^{0}$, which is small in practice. The above characterization can be specialized considerably, depending on the class of groupoids, as we show for groupoids from self-similar groups and from foliations.

Self-similar groups \cite{N05} form a vast class of groups which can be studied by, or used to study, fractal geometry \cite{LGN01}, complex dynamics \cite{BN06}, and tiling theory \cite{BHN06}, to name a few. The Nekrashevych algebra of a self-similar group encodes the representation theory of the self-similar structure and have been widely studied, see \cite{N09}, \cite{LRRW14}, \cite{BBGHSW24}. A characterization of simplicity in the contracting case was given in \cite{GNSA25} using the extra structure. 

We specialize our characterization of zero singular ideal to obtain a complete characterization, in terms of the self-similar structure, of when a Nekrashevych algebra is a \emph{Kirchberg algebra} (separable, nuclear, simple, purely infinite). For Nekrashevych algebras this is equivalent to nuclear and simple, so, modulo the UCT, we now know when Nekrashevyvch algebras are classfied by their K-theory. Succesful tools to compute their K-theory have been developed in \cite{MS25}.

Given a self-similar group $(\Gamma, X)$, say a finite set $\{\gamma_{1},...,\gamma_{m}\}\subseteq \Gamma$ is \emph{regular at }$x\in X^{\omega}$ if there is a sequence $(v_{n})\subseteq X^{*}$ converging to $x$ such that
\begin{enumerate}
    \item $\gamma_{i}(v_{n}) = \gamma_{j}(v_{n}) =: w_{n}$ and $\gamma_{i}|_{v_{n}} = \gamma_{j}|_{v_{n}}$ for all $i,j\leq m$, $n\in\mathbb{N}$, and
    \vspace{0.25\baselineskip}
    \item if $\gamma\in\Gamma$ satisfies $\gamma(v_{n}) = w_{n}$ infinitely often, then $\gamma|_{x_{1,k}}  = \gamma_{i}|_{x_{1,k}}$ for some $i\leq m$, $k\in\mathbb{N}$,
\end{enumerate}
where $x_{1,\!\; k} = x_{1}\dots x_{k}$.

\begin{thmH}[\ref{thm:Nek_Kirch}]
    Let $(\Gamma, X)$ be a self-similar group. Then, $\mathcal{O}_{\Gamma\;\!,X}$ is a Kirchberg algebra (nuclear and simple) if and only if the germ groupoid of $\Gamma\curvearrowright X^{\omega}$ is amenable and for every $x\in X^{\omega}$, $\Gamma$ is algebraically covered by $x$-regular sets.
\vspace{-12pt}
\end{thmH}
We also characterize when a Nekrashevych algebra is simple, assuming the germ groupoid's isotropy satisfies Kirchberg's Factorization Property; see Proposition \ref{prp:nek_alg_simplicity_char}.

In Section \ref{ss:reg} we show the set of $x\in X^{\omega}$ whose $x$-regular sets algebraically cover $\Gamma$ is shift invariant, as well as $\Gamma$-\;\!invariant. This means, in practice, the property only needs to be checked at a few exceptional points.  We apply our characterization to determine when the Nekrashevych algebra of a \emph{mother group}, introduced in \cite{BKN10}, is simple; see Section \ref{ss:mother_groups}.

Holonomy groupoids were first introduced in \cite{C81} (see also \cite{C82}) to study foliations and were one of the principal motivations for the development and application of groupoid C*-algebras in noncommutative geometry \cite{DS20}. In Section \ref{s:Fol} we characterize, for the first time, the simplicity of the C*-algebra of a regular foliation. A foliation is \emph{regular} when every leaf has the same dimension, or equivalently, it admits a \emph{complete transversal}. The reduction of the holonomy groupoid to a complete transversal is \'etale, so in this way, we are able to apply Theorem \ref{thm:amen_l.f._iso_J_char}. We then translate this characterization, through the transversal, to the entire holonomy groupoid.

We say $g\in G$ is \emph{Hausdorff} if every net converging to $g$ converges to no other element, and $g\in G$ is \emph{approximately Hausdorff} if there is a net of Hausdorff elements with $g$ as the unique accumulation point. Note that $G$ is Hausdorff if and only if every $g\in G$ is Hausdorff. We will say $G$ is \emph{approximately Hausdorff} when every $g\in G$ is approximately Hausdorff.

\begin{thmI}[\ref{thm:loc_euc}, \ref{prp:persistent_char}]
 Suppose $G$ is an effective \'etale groupoid with locally Euclidean unit space. Then, $J=0$ if and only if $G$ is approximately Hausdorff.
 \vspace{-10pt}
\end{thmI}

Then, we show this characterization is preserved under groupoid equivalence to obtain our application to holonomy groupoids.
\begin{thmJ}[\ref{thm:hol}]
    Let $\mathcal{H}_{\mathcal{F}, M}$ be the holonomy groupoid of a regular foliation $\mathcal{F}$ of a second countable manifold $M$. Then, $C^{*}_{r}(\mathcal{H}_{\mathcal{F}, M})$ is simple if and only if every leaf is dense in $M$ and $\mathcal{H}_{\mathcal{F}, M}$ is approximately Hausdorff.
    \vspace{-10pt}
\end{thmJ}

We would like to thank Julian Gonzales for allowing us to use an unpublished observation of his on locally Euclidean groupoids for which the characterization of C*-simplicity for locally Euclidean and holonomy groupoids depends on.

\subsection*{Tool Disclosure}
No LLMs were used in the research or production of this paper.
\section{Preliminaries}

\subsection{Weak Containment of Representations}
Given two representations $\pi$ and $\vartheta$ of a $C^{*}$-algebra $A$, $\pi$ is \emph{weakly contained in} $\vartheta$ (written $\pi\prec \vartheta$) if $\ker(\vartheta)\subseteq \ker(\pi)$. Equivalently, there is a *-homomorphism $\im(\vartheta)\to \im(\pi)$ making the diagram
$$\begin{tikzcd}
A \arrow[r, "\vartheta"] \arrow[rd, "\pi"] & \im(\vartheta) \arrow[d] \\
                                           & \im(\pi)                
\end{tikzcd}$$
commute. $\pi$ is said to be \emph{weakly equivalent to }$\vartheta$ (written $\pi\sim\vartheta$) if $\pi\prec \vartheta$ and $\vartheta\prec \pi$. When $A = C^{*}(\Gamma)$ for a discrete group $\Gamma$, $\pi\prec\vartheta$ if and only if every matrix coefficient of $\pi$ is the pointwise limit of matrix coefficients in $\oplus_{\mathbb{N}}\vartheta$. This is taken as the definition in \cite{BHA08} and the equivalence is shown in \cite[Theorem~F.4.4]{BHA08}. Our general definition is from \cite{F62}.

From \cite[Proposition~F.2.2]{BHA08}, a net $(\pi_{i})$ of representations \emph{converges to $\pi$ in the Fell topology} if $\pi\prec \oplus_{j}\pi_{i_{j}}$ for every subnet $(\pi_{i_{j}})$.
\subsection{Quasi-Regular Representations}
A discrete group $\Gamma$ acts on the left coset space $\Gamma/\Lambda:= \{\gamma\Lambda:\gamma\in\Gamma\}$ of a subgroup $\Lambda$ by translation. Let $\lambda_{\Gamma/\Lambda}$ be the associated unitary representation on $\ell^{2}(\Gamma/\Lambda)$, the \emph{quasi-regular representation of $\Gamma$ associated to $\Lambda$}, defined by
\begin{equation*}
    \lambda_{\Gamma/\Lambda}(\gamma)\psi(\eta\Lambda) = \psi(\gamma^{\scriptscriptstyle-1}\eta\Lambda),\text{ }\gamma\in\Gamma,\text{ }\psi\in\ell^{2}(\Gamma/\Lambda), \text{ }\eta\Lambda\in\Gamma/\Lambda.
\end{equation*}
The classical reference on quasi-regular representations is \cite{M49}. For modern treatments, see \cite{KT13} and \cite[Appendix~B]{BHA08}. Both of these references consider the general situation for locally compact groups.  For the discrete group setting and considerations most resembling ours, see \cite{BK26}.

When $\Lambda = \{e\}$, $\lambda_{\Gamma/\Lambda} = \lambda_{\Gamma}$, the \emph{regular representation of $\Gamma$}. We let $L(\Gamma):= \lambda_{\Gamma}(\Gamma)''$, the \emph{group von-Neumann algebra of $\Gamma$}. We will denote by $\rho_{\Gamma/\Lambda}$ the analogous representations of $\Gamma$ from the right coset space actions $\Lambda\backslash\Gamma\curvearrowleft\Gamma$. Recall from \cite[Theorem~6.1.4]{BO08} that the \emph{right-regular representation} $\rho_{\Gamma}$ commutes with $\lambda_{\Gamma}$ and satisfies $\rho_{\Gamma}(\Gamma)'  = L(\Gamma)$. Therefore there is a representation $\sigma_{\Gamma} := \lambda_{\Gamma}\times \rho_{\Gamma}$ of $\Gamma\times\Gamma$, which we will call the \emph{symmetric regular representation of $\Gamma$}. It is commonly called the bi-regular representation.
\subsection{Chabauty Topology}
\label{ss:Fell_Top}
Given a countable group $\Gamma$, we equip the subsets $\mathcal{P}(\Gamma)$ of $\Gamma$ with the topology induced from the bijection
\begin{equation*}
    \mathcal{P}(\Gamma)\xrightarrow{\sim} \{0,1\}^{\Gamma}, \; \Lambda\mapsto\mathbbm{1}_{\Lambda},
\end{equation*}
where $\{0,1\}^{\Gamma}$ is equipped with the product topology. Concretely, a sequence $(\Lambda_{n})\subseteq \mathcal{P}(\Gamma)$ converges to $\Lambda$ if and only
\begin{itemize}
    \item for every $\gamma\in\Lambda$, $\gamma\in\Lambda_{n}$ eventually, and
   \vspace{0.25\baselineskip}
    \item if $\gamma\notin\Lambda$, then $\gamma\notin\Lambda_{n}$ eventually.
\end{itemize}
If we regard $\Gamma$ as a (discrete) topological space, then the above coincides with the \emph{Chabauty topology} of \cite{C50} (see also \cite{GL25}). Given two finite sets $F,K\subseteq \Gamma$ the set
\begin{equation*}
    Z(F,K) = \{\Lambda\in\mathcal{P}(\Gamma): F\subseteq \Lambda,\text{ }K\cap \Lambda = \emptyset\}
\end{equation*}
is clopen, and such sets form a basis for the topology.
\subsection{Coset Groupoids}
\label{ss:Coset_Groupoids}
It is easy to see the set of subgroups $\text{Sub}(\Gamma)$ is closed in the Chabauty topology and the conjugation action 
\begin{equation*}
\setlength{\abovedisplayskip}{2pt} \setlength{\belowdisplayskip}{2pt}
    \Gamma\times \text{Sub}(\Gamma)\to \text{Sub}(\Gamma),\text{ } (\gamma,\Lambda)\mapsto \gamma\Lambda\gamma^{\scriptscriptstyle-1}
\end{equation*}
is continuous.

Given a conjugation-invariant collection of subgroups $\mathcal{X}\subseteq \text{Sub}(\Gamma)$, denote the left coset space by 
\begin{equation*}
\setlength{\abovedisplayskip}{2pt}
    \Gamma/\mathcal{X} = \{\gamma\Lambda:\gamma\in\Gamma,\text{ }\Lambda\in\mathcal{X}\}\subseteq\mathcal{P}(\Gamma)
\end{equation*}
Since $\mathcal{X}$ is conjugation invariant, this is also equal to the right coset space $\mathcal{X}\backslash\Gamma$. We equip $\Gamma/\mathcal{X}$ with the groupoid structure given by 
\begin{equation*}
(\gamma\Lambda)^{\scriptscriptstyle-1} = \Lambda\gamma^{\scriptscriptstyle-1}\text{ and }\gamma\Lambda\cdot \Lambda\eta = \gamma\Lambda\eta,\text{ for all }\gamma,\eta\in\Gamma\text{, }\Lambda\in\mathcal{X},
\end{equation*}
where the product is defined only for pairs of cosets which can be expressed as above. It follows that the source and range maps are $s(\gamma\Lambda) = \Lambda$ and $r(\gamma\Lambda) = \gamma\Lambda\gamma^{\scriptscriptstyle-1}$ for all $\gamma\Lambda\in\Gamma/\mathcal{X}$, so that the unit space $(\Gamma/\mathcal{X})^{0} = \mathcal{X}$, with
\begin{equation*}
\setlength{\belowdisplayskip}{2pt}
    s^{-1}(\Lambda) = \Gamma/\Lambda\text{ and }r^{-1}(\Lambda) = \Lambda\backslash\Gamma\text{ for all }\Lambda\in\mathcal{X}.
\end{equation*}

Additionally, assume $\mathcal{X}$ is closed. The sets $\gamma\mathcal{X} = \{\gamma\Lambda:\Lambda\in\mathcal{X}\} = Z(\{\gamma\},\emptyset)\cap\Gamma/\mathcal{X}$ are then clopen in $\Gamma/\mathcal{X}$ and are bisections implementing the conjugation action by $\gamma$, for every $\gamma\in\Gamma$. Therefore, the \emph{coset groupoid} $\Gamma/\mathcal{X}$ is a locally compact Hausdorff \'etale groupoid. The assignment $\gamma\mapsto \gamma\mathcal{X}$ determines a *-homomorphism
\begin{equation*}
\setlength{\belowdisplayskip}{2pt}
    i:\mathbb{C}[\Gamma]\to C_{c}(\Gamma/\mathcal{X}),\; \sum_{i}a_i\gamma_i\mapsto \sum_i a_i\mathbbm{1}_{\gamma_i\mathcal{X}},\text{ }(a_{i})\subseteq\mathbb{C},\text{ }(\gamma_{i})\subseteq\Gamma, 
\end{equation*}
of the respective convolution algebras. 

The general construction of coset groupoids for discrete groups first appears in \cite{H25}. Prior to that, coset groupoids constructed from certain subgroups of Lie groups appear in \cite{M22} under the name \enquote{blow-up groupoids}. Coset groupoids arising from Lie groups are studied more systematically in \cite{BHY25} and \cite{BHY25II} and are used to give a C*-algebraic proof of the Harish-Chandra principle. We thank Nigel Higson for making us aware of this line of work. 

\subsection{Quasi-Regular Representations of $\Gamma$ as Regular Representations of $C^{*}_{r}(\Gamma/\mathcal{X})$}
For each $\Lambda\in\mathcal{X}$, let $\lambda_{\Lambda}$ denote the left-regular representation of $C_{c}(\Gamma/\mathcal{X})$ on $\ell^{2}(s^{-1}(\Lambda)) = \ell^{2}(\Gamma/\Lambda)$, which is given by
\begin{equation*}
\setlength{\abovedisplayskip}{3pt} \setlength{\belowdisplayskip}{2pt}
    \lambda_{\Lambda}(f)(\psi)(\eta\Lambda) = \sum_{\gamma\Lambda}f(\eta\Lambda\gamma^{\scriptscriptstyle-1})\psi(\gamma\Lambda)\text{ for }f\in C_{c}(\Gamma/\mathcal{X})\text{ and }\psi\in \ell^{2}(\Gamma/\Lambda).
\end{equation*}
In particular, $ \lambda_{\Lambda}(\mathbbm{1}_{\gamma\mathcal{X}})(\psi)(\eta\Lambda) = \psi(\gamma^{\scriptscriptstyle-1}\eta\Lambda)$ for $\gamma\in\Gamma$, so that 
\begin{equation*}
    \lambda_{\Lambda}\circ i = \lambda_{\Gamma/\Lambda}.
\end{equation*}
This has been observed before in \cite{H25} and also \cite{BHY25}. Therefore, 
\begin{prp}
\label{prp:quasi_reg}
    Let $\Gamma$ be a discrete group and $\mathcal{X}$ a closed conjugation-invariant collection of subgroups. Then the representation $\lambda_{\Gamma/\mathcal{X}}:= \bigoplus_{\Lambda\in\mathcal{X}}\lambda_{\Gamma/\Lambda}$ is weakly equivalent to $\pi\circ i$ for any faithful representation $\pi$ of the reduced groupoid C*-algebra $C^{*}_{r}(\Gamma/\mathcal{X})$. 
\end{prp}
We record the following result from \cite{BK26}.
\begin{prp}[{\cite[Proposition~3.3]{BK26}}]
\label{prp:lambda_continuity}
     Let $\Gamma$ be a discrete group. Then the mapping $\Lambda\in\mathrm{Sub}(\Gamma)\mapsto \lambda_{\Gamma/\Lambda}$ is continuous from the Chabauty topology on subgroups to the Fell topology on representation of $\Gamma$.
\end{prp}

\subsection{Symmetric Quasi-Regular Representations of $\Gamma$} 
For a subgroup $\Lambda$ of a discrete group $\Gamma$, the \emph{symmetric coset space} $\Gamma/\Lambda\backslash\Gamma = \{\gamma\Lambda\eta^{\scriptscriptstyle-1}:\gamma,\eta\in\Gamma\}$ admits commuting left/right actions $\Gamma\curvearrowright\Gamma/\Lambda\backslash\Gamma\curvearrowleft\Gamma$ via translation. These actions in turn induce a unitary representation $\sigma_{\Gamma/\Lambda}$ of $\Gamma^{2}$ on $\ell^{2}(\Gamma/\Lambda\backslash\Gamma)$, the \emph{symmetric quasi-regular representation associated to $\Lambda$}, defined as 
\begin{equation*}
    \sigma_{\Gamma/\Lambda}(\gamma\otimes\eta)\psi(\dot{\gamma}\Lambda\dot{\eta}) = \psi(\gamma^{\scriptscriptstyle-1}\dot{\gamma}\Lambda\dot{\eta}^{\scriptscriptstyle-1}\eta)\text{ for }\gamma,\eta\in \Gamma\text{ and }\psi\in \ell^{2}(\Gamma/\Lambda\backslash\Gamma).
\end{equation*}
As far as we are aware, these representations have not been considered before. If we let $\mathcal{O}(\Lambda)$ denote the set of conjugates of $\Lambda$, then 
\begin{equation*}
    \Gamma/\mathcal{O}(\Lambda) = \Gamma/\Lambda\backslash\Gamma = \mathcal{O}(\Lambda)\backslash\Gamma\text{ and }\sigma_{\Gamma/\Lambda} = \lambda_{\Gamma/\mathcal{O}(\Lambda)}\times\rho_{\Gamma/\mathcal{O}(\Lambda)},
\end{equation*}
where $\lambda_{\Gamma/\mathcal{O}(\Lambda)} = \bigoplus_{\Delta\in\mathcal{O}(\Lambda)}\lambda_{\Gamma/\Delta}$ and $\rho_{\Gamma/\mathcal{O}(\Lambda)} = \bigoplus_{\Delta\in\mathcal{O}(\Lambda)}\rho_{\Gamma/\Delta}$. These left and right factors are related through the \emph{modular involution}
\begin{equation*}
\delta:\ell^{2}(\Gamma/\Lambda\backslash\Gamma)\to \ell^{2}(\Gamma/\Lambda\backslash\Gamma),\text{ }\gamma\Lambda\eta^{\scriptscriptstyle-1}\to \big(\gamma\Lambda\eta^{\scriptscriptstyle-1}\big)^{\scriptscriptstyle-1} = \eta\Lambda\gamma^{\scriptscriptstyle-1},
\end{equation*}
which is a unitary such that $\delta^{2} = I$ and $\delta \lambda_{\Gamma/\mathcal{O}(\Lambda)}\delta^{*} = \rho_{\Gamma/\mathcal{O}(\Lambda)}$. Therefore, $\rho_{\Gamma/\mathcal{O}(\Lambda)}\sim_{u.e.}\lambda_{\Gamma/\mathcal{O}(\Lambda)}\sim_{u.e.} \oplus_{|\mathcal{O}(\Lambda)|}\lambda_{\Gamma/\Lambda}$.

Moreover, $\sigma_{\Gamma/\Lambda}$ extends to a representation of the coset groupoid C*-algebra $C^{*}(\Gamma^{2}/\mathcal{X}^{2})$, where $\mathcal{X}^{2}:= \{\Lambda_{1}\times \Lambda_{2}:\Lambda_{1},\Lambda_{2}\in\mathcal{X}\}$. To see this, note the representations $\lambda_{\mathcal{O}(\Lambda)} = \bigoplus_{\Delta\in\mathcal{O}(\Lambda)}\lambda_{\Lambda}$ and $\rho_{\mathcal{O}(\Lambda)} = \delta\lambda_{\mathcal{O}(\Lambda)}\delta^{*}$ of $C_{c}(\Gamma/\mathcal{X})$ commute, inducing a representation $\sigma_{\Lambda}$ of $C^{*}(\Gamma/\mathcal{X})\otimes_{\mathrm{max}}C^{*}(\Gamma/\mathcal{X})$ such that $\sigma_{\Lambda}\circ (i\otimes_{\mathrm{max}}i) = \sigma_{\Gamma/\Lambda}$. Therefore, after identifying $C^{*}(\Gamma/\mathcal{X})\otimes_{\mathrm{max}}C^{*}(\Gamma/\mathcal{X})$ with the coset groupoid C*-algebra $C^{*}(\Gamma^{2}/\mathcal{X}^{2})$, we obtain our desired representation $\sigma_{\Lambda}$ such that $\sigma_{\Lambda}\circ i = \sigma_{\Gamma/\Lambda}$.

We now show these representations enjoy the same continuity properties as for quasi-regular representations.
\begin{prp}
\label{prp:fell_cont}
    Let $\Gamma$ be a countable group and $\mathcal{X}$ a closed conjugation-invariant collection of subgroups. The mapping $\Lambda\in\mathcal{X}\mapsto \sigma_{\Gamma/\Lambda}$ is continuous from the Chabauty topology on subgroups to the Fell topology on representations of $\Gamma^{2}$.
\end{prp}
\begin{proof}
Suppose $\Lambda_{n}\to \Lambda$ in $\mathcal{X}$ and $\psi:\Gamma/\Lambda\backslash\Gamma\to \mathbb{C}$ is supported on the (pairwise distinct) elements $\gamma_{1}\Lambda\eta^{\scriptscriptstyle-1}_{1},\dots,\gamma_{m}\Lambda\eta^{\scriptscriptstyle-1}_{m}$ for some choice of $\gamma_{i},\eta_{i}\in\Gamma$. Using the description of the topology on $\mathcal{X}$ in Section \ref{ss:Fell_Top}, we can find $N\in\mathbb{N}$ large enough so that $\gamma_{1}\Lambda_{n}\eta^{\scriptscriptstyle-1}_{1},\dots,\gamma_{m}\Lambda_{n}\eta_{m}^{\scriptscriptstyle-1}$ are pairwise distinct for every $n\geq N$, and define $\psi_{n}:\Gamma/\Lambda\backslash\Gamma\to\mathbb{C}$ by $\psi_{n}(g) = \psi(\gamma_{i}\Lambda\eta^{\scriptscriptstyle-1}_{i})$ if $g = \gamma_{i}\Lambda_{n}\eta^{\scriptscriptstyle-1}_{i}$ for some $i\leq m$, and zero otherwise. Then, for any $a\in \mathbb{C}[\Gamma]\odot \mathbb{C}[\Gamma]$, there is $M\in\mathbb{N}$ such that
\begin{equation*}
    \langle \sigma_{\Gamma/\Lambda_{n}}(a)\psi_{n},\sigma_{\Gamma/\Lambda_{n}}(a)\psi_{n}\rangle =  \langle \sigma_{\Gamma/\Lambda}(a)\psi, \sigma_{\Gamma/\Lambda}(a)\psi\rangle\text{ for all }n\geq M,
\end{equation*}
which implies, by approximation, that if $a\in C^{*}(\Gamma^{2})$ is such that $\sigma_{\Gamma/\Lambda}(a)\psi\neq 0$, then there is $L\in\mathbb{N}$ such that $\sigma_{\Gamma/\Lambda_{n}}(a)\psi_{n}\neq 0$ for all $n\geq L$. Since the finitely supported vectors are dense in $\ell^{2}(\Gamma/\Lambda\backslash\Gamma)$, the proposition follows.
\end{proof}
Define $\sigma_{\Gamma/\mathcal{X}} = \bigoplus_{\Lambda\in\mathcal{X}}\sigma_{\Gamma/\Lambda}$, the \emph{symmetric quasi-regular representation of $\Gamma$ associated to $\mathcal{X}$}. 
\begin{rmk}
    Since the orbit space $\mathcal{O}(\mathcal{X})$ of $\mathcal{X}$ is a standard Borel space, we could instead define $\sigma_{\Gamma/\mathcal{X}}$ as a direct integral of the representations $\sigma_{\Gamma/\Lambda}$ over the measurable Hilbert bundle $\mathcal{O}(\Lambda)\to \ell^{2}(\Gamma/\mathcal{O}(\Lambda))$ with respect to some Borel measure of full support. This has the advantage of being separable and, by Proposition \ref{prp:fell_cont}, the two definitions are weakly equivalent. We will not do this, however.\qed
\end{rmk}
\vspace{-5pt}
\subsection{Characterization of Unitary Representations of $\Gamma$ arising from $\Gamma/\mathcal{X}$} So far, we have seen some explicit examples of unitary representations of $\Gamma$ which factor through a representation of $C^{*}(\Gamma/\mathcal{X})$. We would like to consider now the \emph{universal} such representation, but before this we mention a characterization of this factorization property.
\begin{thm}
\label{thm:char_unitary_rep}
   Let $\Gamma$ be a countable group and $\mathcal{X}$ a closed conjugation-invariant collection of subgroups. Every unitary representation of $\Gamma$ of the form $\pi\circ i$, where $\pi$ is a unital representation of $C^{*}(\Gamma/\mathcal{X})$, is unitarily equivalent to a representation $U$ on a direct integral $H = \int_{\mathcal{X}}^{\oplus}H_{\Lambda}d\mu(\Lambda)$ of Hilbert spaces by a Radon measure $\mu$ quasi-invariant relative to $\Gamma\curvearrowright\mathcal{X}$ such that for any Borel vector field $\xi\in (H_{\Lambda})_{\Lambda\in\mathcal{X}}$,
\begin{equation*}
    (U_{\gamma}\xi)_{\Lambda} =\theta^{\scriptscriptstyle-1/2}(\Lambda\gamma)U_{\Lambda\gamma}\cdot \xi_{\gamma^{\scriptscriptstyle-1}\Lambda\gamma}\text{ for all }\gamma\in\Gamma\text{ and }\Lambda\in\mathcal{X},
\end{equation*}
where $\theta$ is a co-cycle for $\Gamma\curvearrowright\mathcal{X}$ and
$\big(U_{\Lambda\gamma}:H_{\gamma^{\scriptscriptstyle-1}\Lambda\gamma}\to H_{\Lambda}\big)_{\gamma\Lambda\in\Gamma/\mathcal{X}}$ are unitaries such that
\begin{itemize}
    \item $\theta(\gamma\Lambda) = \frac{d\gamma_{*}\mu}{d\mu}(\Lambda)$ for $\mu-$a.e. $\Lambda\in\mathcal{X}$, for all $\gamma\in\Gamma$, and
    \vspace{0.25\baselineskip}
    \item $U^{\scriptscriptstyle-1}_{\gamma\Lambda} = U_{\Lambda\gamma^{\scriptscriptstyle-1}}$ and $U_{\gamma\Lambda}\circ U_{\Lambda\eta} = U_{\gamma\Lambda\eta}$ for all $\gamma\Lambda,\Lambda\eta\in\Gamma/\mathcal{X}$.
\end{itemize}
 \vspace{1pt}
 \indent
Moreover, every collection of unitaries as above gives rise to a unitary representation of $\Gamma$ of the form $U = \pi\circ i$, for a unital representation $\pi$ of $C^{*}(\Gamma/\mathcal{X})$.
\end{thm}
\begin{proof}
    By Renault's Disintegration Theorem \cite[Theorem~8.2]{W19}, every unital representation $\pi$ of $C^{*}(\Gamma/\mathcal{X})$ is unitarily equivalent to an integrated unitary representation of $\Gamma/\mathcal{X}$. The fact that $\theta$ is a co-cycle follows from \cite[Proposition~7.6]{W19}. Composition with $i$ yields the characterization.
\end{proof}

We will let $\pi_{\Gamma/\mathcal{X}}:= \pi_{\mathcal{X}}\circ i$, where $\pi_{\mathcal{X}}$ is the universal representation of $C^{*}(\Gamma/\mathcal{X})$, the \emph{quasi-universal representation of $\Gamma$ associated to} $\mathcal{X}$. It has the property that any separable representation defined as in Theorem \ref{thm:char_unitary_rep} is unitarily equivalent to a sub-representation of $\oplus_{\mathbb{N}}\pi_{\Gamma/\mathcal{X}}$. We now observe that $\pi_{\Gamma/\mathcal{X}}$ is weakly equivalent to $\lambda_{\Gamma/\mathcal{X}}$ when $\Gamma$ is amenable.
\begin{prp}
\label{prp:wk_cont}
    Let $\Gamma$ be a discrete group and $\mathcal{X}$ a closed conjugation-invariant collection of subgroups. If $\Gamma$ is amenable, then $\Gamma/\mathcal{X}$ is amenable. Consequently, $\lambda_{\Gamma/\mathcal{X}}\sim \pi_{\Gamma/\mathcal{X}}$.
\end{prp}
\begin{proof}
    If $\Gamma$ is amenable, the transformation groupoid $\Gamma\ltimes \mathcal{X}$ is amenable. The mapping $\Gamma\ltimes \mathcal{X}\to \Gamma/\mathcal{X}$, $(\gamma,\Lambda)\mapsto \gamma\Lambda$, is a continuous surjective groupoid homomorphism preserving the unit space, so \cite[Proposition~2.17]{MS25} implies $\Gamma/\mathcal{X}$ is amenable. Therefore, by \cite[Corollary~6.10]{BGHL25}, the projection $C^{*}(\Gamma/\mathcal{X})\to C^{*}_{r}(\Gamma/\mathcal{X})$ is an isomorphism, proving $\lambda_{\Gamma/\mathcal{X}}\sim\pi_{\Gamma/\mathcal{X}}$.
\end{proof}
\section{Proof of Main Theorem}
\label{ss:proof}
The proof of the following result contains the main ideas in the proof of Theorem A. Given  a discrete group $\Gamma$ and $\mathcal{X}$ a closed conjugation-invariant collection of subgroups, denote by $\mathcal{X}_{\mathrm{f}}$ the set of  finite subgroups in $\mathcal{X}$ and let
\begin{equation*}
     \ell^{2}_{\mathcal{X}_{\mathrm{f}}}(\Gamma):= \overline{\mathrm{span}}_{\mathbb{C}}\{\mathbbm{1}_{\gamma\Lambda}:\gamma\Lambda\in \Gamma/\mathcal{X}_{\mathrm{f}}\}\subseteq \ell^{2}(\Gamma).
\end{equation*}
Note that conjugation-invariance of $\mathcal{X}_{\mathrm{f}}$ implies $\ell^{2}_{\mathcal{X}_{\mathrm{f}}}(\Gamma)$ is $\sigma_{\Gamma}$-invariant. We let $\Gamma^{2}/\mathcal{X}$ denote the coset groupoid $\big(\Gamma/\mathcal{X}\big)\times\Gamma = (\Gamma\times\Gamma)/(\mathcal{X}\times\{e\})$.

\begin{thm}
\label{thm:main_idea}
    Let $\Gamma$ be a countable group, $\mathcal{X}$ a closed conjugation-invariant collection of subgroups and $\sigma_{H}$ the restriction of $\sigma_{\Gamma}$ to a closed invariant subspace $H$. If $ \sigma_{H}\prec\pi_{\Gamma^{2}/\mathcal{X}}$, then $H\subseteq\ell^{2}_{\mathcal{X}_{\mathrm{f}}}(\Gamma)$.
\end{thm}
\begin{proof}
The case $H = \{0\}$ is trivial so we assume $H$ is non-zero.  By definition, $\ker(\pi_{\Gamma^{2}/\mathcal{X}}) = \ker(i)$, where $i\!:C^{*}(\Gamma^{2})\to C^{*}(\Gamma^{2}/\mathcal{X})$ is as in Section \ref{ss:Coset_Groupoids}, hence $ \sigma_{H}\prec\pi_{\Gamma^{2}/\mathcal{X}}$ implies $\ker(i)\subseteq \ker(\sigma_{H})$. Therefore there is a unital *-homomorphism $\im(i)\to \im(\sigma_{H})$ and a u.c.p extension (by Arveson's Extension Theorem) $\Phi:C^{*}(\Gamma^{2}/\mathcal{X})\to B(H)$ making the diagram
$$
\begin{tikzcd}
C^{*}(\Gamma^{2}) \arrow[r, "i"] \arrow[rd, "\sigma_{H}"] & \im(i) \arrow[d] \arrow[r, hook] & C^{*}(\Gamma^{2}/\mathcal{X}) \arrow[ld, "\Phi"'] \\
                                                                   & B(H)                  &       
\end{tikzcd}
$$
commute. In particular $\Phi|_{\im(i)}$ is a unital *-homomorphism, so \cite[Theorem~3.18]{P03} implies $\im(i)$ is in the multiplicative domain of $\Phi$. Let $q\in B(\ell^{2}(\Gamma))$ be the projection onto $H$ and regard $\Phi$ as a c.p.c map into $B(\ell^{2}(\Gamma))$ such that $q\Phi = \Phi q = \Phi$. Note $q\sigma_{\Gamma} = \sigma_{\Gamma}q$ also holds due to $\sigma_{\Gamma}\;\!$-\;\!invariance of $H$. Because $\im(i)$ is in the mulitplicative domain of $\Phi$ and $\Phi\circ i = q\sigma_{\Gamma} = \sigma_{\Gamma}q$, for $\gamma\in\Gamma$, $a\in C^{*}(\Gamma/\mathcal{X})$ and $\Psi(a):= \Phi(a\otimes e)$, we have
\begin{equation*}
    \rho_{\Gamma}(\gamma)\Psi(a) = \rho_{\Gamma}(\gamma)q\Psi(a) = \sigma_{\Gamma}(e\otimes \gamma)q\Phi(a\otimes e) = \Phi(a\otimes \gamma) = \Psi(a)\rho_{\Gamma}(\gamma),
\end{equation*}
proving $\Psi(a)\in \rho_{\Gamma}(\Gamma)'$. Note $\rho_{\Gamma}(\Gamma)' =L(\Gamma)$, so we have constructed a c.p.c map
\begin{equation*}
    \Psi:C^{*}(\Gamma/\mathcal{X})\to L(\Gamma)\text{ such that }\Psi\circ i = q\lambda_{\Gamma}.
\end{equation*}
Let $\varpi(a) = \frac{1}{\tau(q)}\tau(qa)$, $a\in L(\Gamma)$, where $\tau$ is the canonical (faithful) trace on $L(\Gamma)$. Since $0\neq q\in \sigma_{\Gamma}(\Gamma\times \Gamma)' = L(\Gamma)'\cap L(\Gamma)$, $\varpi$ is a (well-defined) tracial state. Together with the fact that $\im(i)$ is in the multiplicative domain of $\Psi$, we have that the states $\nu:= \varpi\circ\Psi$ and  $\omega:= \varpi\circ \lambda_{\Gamma}$ satisfy
\begin{equation}
\label{eqn:tracial}
   \nu\circ i = \omega\text{ and } \nu(i(a)g) = \nu(gi(a))\text{ for all }a\in C^{*}(\Gamma)\text{ and }g\in C^{*}(\Gamma/\mathcal{X}).
\end{equation}
Now, let $\pi_{\nu}:C^{*}(\Gamma/\mathcal{X})\to B(H_{\nu})$ be the GNS representation of $\nu$, with $\xi\in H_{\nu}$ the cyclic vector representing $\nu$. Renault's Disintegration Theorem implies $\pi_{\nu}$ is unitarily equivalent to the integrated form of a unitary representation of $\Gamma/\mathcal{X}$ on a Hilbert bundle over the unit space $\mathcal{X}.$ Importantly for us, there is
\begin{itemize}
    \item  a Hilbert space $H_{\Lambda}$, for every $\Lambda\in\mathcal{X}$, 
    \vspace{0.25\baselineskip}
    \item  a unitary $U_{\Lambda\gamma}:H_{\gamma^{\scriptscriptstyle-1}\Lambda\gamma}\to H_{\Lambda}$, for every coset $\Lambda\gamma\in \mathcal{X}\backslash\Gamma = \Gamma/\mathcal{X}$ satisfying
\begin{equation}
\label{eqn:groupoid_rep}
    U_{\eta\Lambda}\circ U_{\Lambda\gamma} = U_{\eta\Lambda\gamma},\text{ for all }\eta,\gamma\in\Gamma,\text{ }\Lambda\in\mathcal{X},
\end{equation}
    \item a vector field $\Lambda\in \mathcal{X}\to \xi_{\Lambda}\in H_{\Lambda}$ (obtained from applying the unitary equivalence to $\xi$),
    \vspace{0.25\baselineskip}
    \item a Radon measure $m$ on $\mathcal{X}$ that is $\Gamma/\mathcal{X}$-\;\!quasi-invariant (with associated Radon-Nikodyn cocycle $\theta:\Gamma/\mathcal{X}\to\mathbb{R}_{>0}$),
\end{itemize}
such that for every $\gamma\in \Gamma$, the function 
\begin{equation}
\label{eqn:functionals}
    \Lambda\mapsto \nu_{\Lambda}(\gamma):= \theta^{\scriptscriptstyle-1/2}(\Lambda\gamma)\langle U_{\Lambda\gamma}\xi_{\gamma^{\scriptscriptstyle-1}\Lambda\gamma}, \xi_{\Lambda}\rangle
\end{equation}
is Borel measurable and $m$-integrable, and for every clopen set $\mathcal{Z}\subseteq \mathcal{X}$ and $a\in\mathbb{C}[\Gamma]$, we have 
\begin{equation}
\label{eqn:state_disintegration}
    \nu(\mathbbm{1}_{\mathcal{Z}}i(a)) = \int_{\mathcal{Z}}\nu_{\Lambda}(a)\text{ }\text{d}m(\Lambda),
\end{equation}
where $\nu_{\Lambda}(a) := \sum_{\gamma\in\Gamma}a(\gamma)\nu_{\Lambda}(\gamma)$. By Equation \ref{eqn:tracial} and positivity of $i(a)\mathbbm{1}_{\mathcal{Z}}i(a^*)$, we have 
\begin{equation*}
    \nu(\mathbbm{1}_{\mathcal{Z}}i(a^{*}a)) = \nu(i(a)\mathbbm{1}_{\mathcal{Z}}i(a^*)) \geq 0.
\end{equation*}
Combining this with Equation \ref{eqn:state_disintegration}, it follows that 
\begin{equation*}
     \int_{\mathcal{Z}}\nu_{\Lambda}(a^{*}a)\text{d}m(\Lambda)\geq 0\text{ for every clopen set } \mathcal{Z}\subseteq\mathcal{X}.
\end{equation*}
 Since $\mathcal{X}$ has a basis of clopen sets and $m$ is a Radon measure, this positivity is enough to imply $\nu_{\Lambda}(a^{*}a)\geq 0$ for all $\Lambda\in \mathcal{X}\setminus \mathcal{N}_{a}$, where $\mathcal{N}_{a}$ is an $m$-null set. Let $\mathcal{N}$ be the union over all sets $\mathcal{N}_{a}$ where $a\in\mathbb{C}[\Gamma]$ takes values in $\mathbb{Q} + i\mathbb{Q}$. Since this is a countable union, $\mathcal{N}$ remains $m$-null, and by continuity of the map $a\in\mathbb{C}[F]\mapsto \nu_{\Lambda}(a^{*}a)$ for finite sets $F\subseteq \Gamma$, it follows that
\begin{equation}
\label{eqn:positivity}
    \nu_{\Lambda}(a^{*}a)\geq 0\text{ for all }a\in\mathbb{C}[\Gamma]\text{ and }\Lambda\in \mathcal{X}\setminus \mathcal{N}.
\end{equation}
For convenience, we will consider the Borel probability measure $E\mapsto \mu(E) := \int_{E}\nu_{\Lambda}(e)\text{d}m(\Lambda)$ and for $\gamma\in \Gamma$ define $\omega_{\Lambda}(\gamma):= \frac{\nu_{\Lambda}(\gamma)}{\nu_{\Lambda}(e)}$ when $\Lambda\in\mathcal{X}\setminus \mathcal{N}$ and $\nu_{\Lambda}(e)\neq 0$, and set $\omega_{\Lambda} = 0$ otherwise. Therefore, (by Equation \ref{eqn:positivity}) $(\omega_{\Lambda})_{\Lambda\in\mathcal{X}}$ is a family of positive definite functions, with norms either $0$ or $1$, such that for every $a\in\mathbb{C}[\Gamma]$, $\Lambda\mapsto \omega_{\Lambda}(a): = \sum_{\gamma\in\Gamma}a(\gamma)\omega_{\Lambda}(\gamma)$ is bounded, Borel measurable and $\omega(a) = \int_{\mathcal{X}}\omega_{\Lambda}(a)\text{d}\mu(\Lambda)$. Hence, for any $a\in C^{*}(\Gamma)$, $\Lambda\mapsto \omega_{\Lambda}(a)$ is bounded, measurable and, by the Dominated Convergence Theorem,
\begin{equation}
\label{eqn:state_disintegration2}
    \omega(a) = \int_{\mathcal{X}}\omega_{\Lambda}(a)\text{d}\mu(\Lambda)\text{ for all }a\in C^{*}(\Gamma).
\end{equation}
\vspace{-15pt}

Let $C^{*}(\Gamma)^{**}$ denote the double dual of $C^{*}(\Gamma)$ and $\omega^{**}$, $(\omega^{**}_{\Lambda})_{\Lambda\in\mathcal{X}}$ the corresponding weak* continuous extensions to positive functionals on $C^{*}(\Gamma)^{**}$. By Goldstine's Theorem, the unit ball of $C^{*}(\Gamma)$ is weak* dense in the unit ball of $C^{*}(\Gamma)^{**}$, so for every $a\in C^{*}(\Gamma)^{**}$, there is $(a_{n})\subseteq C^{*}(\Gamma)$ such that $\|a_{n}\|\leq \|a\|$ and $a_{n}\to a$ in the weak* topology. Hence, $\Lambda\mapsto \omega^{**}_{\Lambda}(a) = \lim_{n}\omega_{\Lambda}(a_n)$ is bounded and Borel measurable. The Dominated Convergence Theorem then implies
\begin{equation}
\label{eqn:state_disintegration3}
    \omega^{**}(a) = \int_{\mathcal{X}}\omega^{**}_{\Lambda}(a)\text{d}\mu(\Lambda)\text{ for all }a\in C^{*}(\Gamma)^{**}.
\end{equation}
Now, equip $L(\Gamma)$ with the weak* topology arising from its pre-dual. Equivalently, this is the weak topology arising from the bounded linear functionals 
\begin{equation}
\label{eqn:functional}
    T\in B(H)\mapsto \sum_{n}\langle \xi_n, T(\zeta_{n})\rangle: (\xi_{n}),(\zeta_{n})\subseteq \ell^{2}(\Gamma)\text{ satisfy }\sum_{n} \|\xi_{n}\|^{2}<\infty\text{ and }\sum_{n} \|\zeta_{n}\|^{2}<\infty
\end{equation}
restricted to $L(\Gamma)$ \cite[Theorem~4.6.17]{P89}. Let $\tilde{\lambda}_{\Gamma}:C^{*}(\Gamma)^{**}\to  L(\Gamma)$ be the weak* continuous extension of $\lambda_{\Gamma}$, which is a surjection onto $L(\Gamma)$. Denote by $J = \ker(\tilde{\lambda}_{\Gamma})$. Since $\omega = \varpi\circ\lambda_{\Gamma}$ and $\varpi$ is of the form in \ref{eqn:functional}, it is  weak* continuous, so that, by uniqueness of extension, $\omega^{**} = \varpi\circ \tilde{\lambda}_{\Gamma}$ and therefore
\begin{equation}
\label{double_dual_tau}
    \omega^{**}(a) = 0\text{ for all }a\in J.
\end{equation}
Since $C^{*}(\Gamma)$ is separable, the unit ball of $C^{*}(\Gamma)^{**}$ is weak* separable, so the positive unit ball $J_{1,+}$ of $J$ contains a countable weak* dense subset $(a_{n})$. By Equation \ref{eqn:state_disintegration3} and \ref{double_dual_tau}, it follows that $\Lambda\mapsto \omega^{**}_{\Lambda}(a_{n})$ is a bounded positive measurable function such that 
\begin{equation*}
   0= \omega^{**}(a_{n}) =  \int_{\mathcal{X}}\omega^{**}_{\Lambda}(a_{n})\text{d}\mu(\Lambda).
\end{equation*} Positivity of the function then implies $\omega^{**}_{\Lambda}(a_{n}) = 0$ for all $\Lambda\in\mathcal{X}\setminus \mathcal{O}_{n}$, where $\mathcal{O}_{n}$ is $\mu$-null. Set $\mathcal{O} = \bigcup_{n\in\mathbb{N}}\mathcal{O}_{n}$, which remains $\mu$-null. Since $(a_n)$ is weak* dense in $J_{1,+}$, it follows that $\omega^{**}_{\Lambda}(a) = 0$ for all $\Lambda\in\mathcal{X}\setminus \mathcal{O}$, for all $a\in J_{1,+}$. Since $J$ is an ideal, it is equal to the weak* closed linear span of $J_{1,+}$. Hence, weak* continuity of $\omega^{**}_{\Lambda}$ implies
\begin{equation*}
    \omega^{**}_{\Lambda}(a) = 0 \text{ for all }\Lambda\in\mathcal{X}\setminus \mathcal{O}\text{ and }a\in J.
\end{equation*}
Consequently, there are positive linear functionals $\varpi_{\Lambda}:L(\Gamma)\to\mathbb{C}$ such that $\omega^{**}_{\Lambda} = \varpi_{\Lambda}\circ \tilde{\lambda}_{\Gamma}$ for all $\Lambda\in\mathcal{X}\setminus \mathcal{O}.$ Since every bounded sequence in $L(\Gamma)$ has a subsequence lifting (via $\tilde{\lambda}_{\Gamma}$) to a bounded weak* convergent subsequence in $C^{*}(\Gamma)^{**}$, it follows from $\omega^{**}_{\Lambda} = \varpi_{\Lambda}\circ \tilde{\lambda}_{\Gamma}$ and weak* continuity of $\omega^{**}_{\Lambda}$ and $\tilde{\lambda}_{\Gamma}$ that $\varpi_{\Lambda}$ is weak* continuous on bounded sets. The Uniform Boundedness Principle then implies $\varpi_{\Lambda}$ is weak* continuous.

Now, if $\Lambda\in\mathcal{X}\setminus \mathcal{O}$ is infinite, choose a sequence $(\lambda_{n})\subseteq\Lambda$ such that $\lambda_{n}\to\infty$. Note that $\lambda_{\Gamma}(\lambda_{n})\to 0$ weakly. Since the weak* topology agrees with the weak topology on bounded sets \cite[Proposition~4.6.14]{P89}, it follows from weak* continuity of $\varpi_{\Lambda}$ that
\begin{equation}
\label{eqn:c0}
    \omega_{\Lambda}(\lambda_{n}) = \varpi_{\Lambda}(\lambda_{\Gamma}(\lambda_{n}))\to 0.
\end{equation}
But $\Lambda\lambda = \Lambda$ for all $\lambda\in\Lambda$ and Equation \ref{eqn:functionals} imply
\begin{equation}
\label{eqn:invar}
    \omega_{\Lambda}(\lambda) = \omega_{\Lambda}(e)\text{ for all }\lambda\in\Lambda,
\end{equation}
so Equation \ref{eqn:c0} implies $\omega_{\Lambda}(e) = 0$ and therefore $\varpi_{\Lambda} = 0$. We have arrived at

\begin{equation}
\label{eqn:true_support}
    \varpi(a) = \int_{\mathcal{X}_{\mathrm{f}}}\varpi_{\Lambda}(a)\text{d}\mu(\Lambda)\text{ for all }a\in L(\Gamma).
\end{equation}

Define
\begin{equation}
\label{eqn:projections}
    p_{\Lambda} := \frac{1}{|\Lambda|}\sum_{\lambda\in\Lambda}\lambda\in\mathbb{C}[\Gamma],\text{ for }\Lambda\in\mathcal{X}_{\mathrm{f}},
\end{equation}
which is a projection. Let $P$ be the join of the projections $P_{\Lambda}:= \lambda_{\Gamma}(p_{\Lambda})$, $\Lambda\in\mathcal{X}_{\mathrm{f}}$. Since $P_{\Delta}\mathbbm{1}_{\gamma} = \frac{1}{|\Lambda|}\mathbbm{1}_{\gamma\Lambda}$ when $\Delta = \gamma\Lambda\gamma^{\scriptscriptstyle-1}$, for all $\gamma\in\Gamma$ and $\Lambda\in\mathcal{X}_{\mathrm{f}}$, conjugation-invariance of $\mathcal{X}_{\mathrm{f}}$ and the definition of the join implies $P$ is the projection onto the $\sigma_{\Gamma}\!\;$-\!\;invariant subspace $\ell^{2}_{\mathcal{X}_{\mathrm{f}}}(\Gamma)$, and therefore $P\in L(\Gamma)'\cap L(\Gamma)$. Equation \ref{eqn:invar} implies $\varpi_{\Lambda}(I - P_{\Lambda}) = 0$, and so $P_{\Lambda}\leq P$ implies $\varpi_{\Lambda}(I-P) = 0$. Equation \ref{eqn:true_support} then implies $\varpi(I -P) = 0$. By definition of $\varpi$, it follows that $\tau(q(I-P)) = 0$. Since both $q$ and $P$ are central, $q(I-P)$ is positive, and hence $\tau$ being faithful implies $q(I-P) = 0$. Re-arranging, we have $q\leq P$. Therefore,
\begin{equation*}
    H = \im(q)\subseteq \im(P) = \ell^{2}_{\mathcal{X}_{\mathrm{f}}}(\Gamma)
\end{equation*}
proving the theorem.
\end{proof}

\begin{rmk}
    Note that the state $\nu$ defined in the above proof is not necessarily $C(\mathcal{X})$-central, so the state disintegration result of \cite{N13} cannot be applied to obtain $(\nu_{\Lambda})_{\Lambda\in\mathcal{X}}$. It was certainly inspiration for this step of the proof, however. \qed
\end{rmk}
\vspace{-5pt}
To prove the rest of Theorem A, we study $\mathcal{X}_{\mathrm{f}}$ in depth. Let
\begin{equation*}
    \text{T}(\Gamma) = \text{FC}(\Gamma)\cap \text{Tor}(\Gamma),
\end{equation*}
where $\text{FC}(\Gamma)$ denotes the elements with finite conjugacy class and $\text{Tor}(\Gamma)$ the torsion elements.
\begin{lem}
\label{lem:increasing_finite}
    Let $\Gamma$ be a countable group. Then $\mathrm{T}(\Gamma)$ is a group. Moreover, it is an increasing union of finite normal subgroups.
\end{lem}
\begin{proof}
    Every finite set $\{\gamma_{1},...,\gamma_{n}\}\subseteq \text{T}(\Gamma)$ is contained in a possibly larger finite set $\{\eta_{1},...\eta_{m}\}\subseteq \text{T}(\Gamma)$ which is conjugation invariant. The collection of finite cyclic groups $\Lambda_{i}$ generated by $\eta_{i}$ is therefore conjugation invariant, so \cite[Lemma~7.9]{H25} implies the group $\Lambda$ generated by $\Lambda_{i}$, $i\leq m$, is finite and normal, and hence $\Lambda\subseteq \text{T}(\Gamma).$
\end{proof}
We call $\mathrm{T}(\Gamma)$ the \emph{FC torsion group} of $\Gamma$. Now, let 
\begin{equation*}
    \mathcal{X}_{\text{min}} = \{\Lambda\in\mathcal{X}: \Lambda_{0}\subseteq\Lambda\text{ and }\Lambda_{0}\in\mathcal{X}\implies \Lambda_{0}=\Lambda\},
\end{equation*}
the \emph{minimal subgroups of} $\mathcal{X}$ with respect to containment, and $\mathcal{X}_{\mathrm{f},\text{min}} = \mathcal{X}_{\mathrm{f}}\cap\mathcal{X}_{\text{min}}$, the finite minimal subgroups in $\mathcal{X}$.
\begin{prp}
\label{prp:contained}
    Let $\Gamma$ be a countable group and $\mathcal{X}$ a closed conjugation-invariant collection of subgroups. Then every finite minimal subgroup $\Lambda\in \mathcal{X}_{\mathrm{f},\mathrm{min}}$ is contained in $\mathrm{T}(\Gamma)$. Moreover, for every $n\in\mathbb{N}$, there are finitely many $\Lambda\in\mathcal{X}_{\mathrm{f},\mathrm{min}}$ of size at most $n$.
\end{prp}
\begin{proof}
    For $n\in\mathbb{N}$, let $\mathcal{X}_{n}$ denote the groups in $\mathcal{X}$ of size at most $n$. Observe this is a closed and conjugation invariant subset of $\mathcal{X}$. By \cite[Lemma~4.14]{GH26}, $(\mathcal{X}_{n})_{\text{min}}$ is a finite and conjugation invariant collection of subgroups. Therefore, every $\Lambda\in (\mathcal{X}_{n})_{\text{min}}$ is contained in $\text{T}(\Gamma)$. Finally, note that $(\mathcal{X}_{n})_{\text{min}} = \mathcal{X}_{n}\cap\mathcal{X}_{\text{min}}$.
\end{proof}
Now, recall from the introduction that we say a countable set $X$ is \emph{algebraically covered by} a collection $\mathfrak{X}$ of subsets if
\begin{equation*}
    \text{span}_{\mathbb{Q}}\{\mathbbm{1}_{Y\cap F}: Y\in\mathfrak{X}\} = \mathbb{Q}^{F}\text{ for every finite set }F\subseteq X,
\end{equation*}
where $\mathbb{Q}^{F}$ is the rational vector space of functions on $F$ and $\mathbbm{1}_{Y\cap F}$ is the indicator function on $Y\cap F$. Note that $\mathbb{Q}$ can be replaced here with $\mathbb{C}$ without changing the property. Now we establish Theorem A, amongst other equivalences.
\begin{thm}
\label{thm:main_thm}
     Let $\Gamma$ be a countable group and $\mathcal{X}$ a closed conjugation-invariant collection of subgroups. The following are equivalent.
    \begin{enumerate}
        \item $\lambda_{\Gamma}\prec\lambda_{\Gamma/\mathcal{X}_{\mathrm{f}}}$.
        \item $\Gamma$ is algebraically covered by $\Gamma/\mathcal{X}_{\mathrm{f}}$.

        \item $\mathrm{T}$ is algebraically covered by $\mathrm{T}/\mathcal{X}_{\mathrm{f},\mathrm{min}}$, where $\mathrm{T} = \mathrm{T}(\Gamma)$.

        \item $\lambda_{\mathrm{T}}\prec \lambda_{\mathrm{T}/\mathcal{X}_{\mathrm{f},\mathrm{min}}}$.
        \item $\ell^{2}(\Gamma) = \ell^{2}_{\mathcal{X}_{\mathrm{f}}}(\Gamma)$.
        \item $\sigma_{\Gamma}\prec\sigma_{\Gamma/\mathcal{X}_{\mathrm{f}}}$.
        \item $\sigma_{\Gamma}\prec \sigma_{\Gamma/\mathcal{X}}$.
        \item $\sigma_{\Gamma}\prec \pi_{\Gamma^{2}/\mathcal{X}}$.
    \end{enumerate}
\end{thm}
\begin{proofof}
$\bm{(5)}$$\bm{\implies}$$\bm{(1)}$: Recall from \ref{eqn:projections} the projections $p_{\Lambda}$ and set $Q_{\Lambda} = \rho_{\Gamma}(p_{\lambda})$, $\Lambda\in\mathcal{X}_{\mathrm{f}}$. The unitary
    \begin{equation}
    \label{eqn:unitaries}
        U_{\Lambda}:\ell^2(\Gamma/\Lambda)\to \im(Q_{\Lambda}),\text{ }\gamma\Lambda\to Q_{\Lambda}(\gamma) = \frac{1}{|\Lambda|}\mathbbm{1}_{\gamma\Lambda}\text{ implements }\lambda_{\Gamma/\Lambda}\sim_{u.e}\lambda_{\Gamma}|_{\im(Q_{\Lambda})}.
    \end{equation}
So, if $a\in C^{*}(\Gamma)$ satisfies $\lambda_{\Gamma/\Lambda}(a) = 0$, for all $\Lambda\in\mathcal{X}_{\mathrm{f}}$, then $\lambda_{\Gamma}(a)\psi = 0$ for all $\psi\in \im(Q_{\Lambda})$, $\Lambda\in\mathcal{X}_{\mathrm{f}}$. The closed linear span of $\psi\in \im(Q_{\Lambda})$, for $\Lambda\in\mathcal{X}_{\mathrm{f}}$ equals that of $\mathbbm{1}_{\gamma\Lambda}$, for $\gamma\Lambda\in\Gamma/\mathcal{X}_{\mathrm{f}}$, so $\ell^{2}_{\mathcal{X}_{\mathrm{f}}}(\Gamma) = \ell^{2}(\Gamma)$ implies $\lambda_{\Gamma}(a) = 0$.\qed

\noindent
\textbf{Proof of }\bm{$(1)$$\implies$$(2)$}: The fact that \ref{eqn:unitaries} holds implies $\lambda_{\Gamma/\mathcal{X}_{\mathrm{f}}}\prec \lambda_{\Gamma}$, so we can regard $\lambda_{\Gamma/\mathcal{X}_{\mathrm{f}}}$ as a representation of $C^{*}_{r}(\Gamma)$. Let $J_{\Gamma,\mathcal{X}_{\mathrm{f}}}:= \bigcap_{\Lambda\in\mathcal{X}_{\mathrm{f}}}\ker(\lambda_{\Gamma/\Lambda})\trianglelefteq C^{*}_{r}(\Gamma)$. Then, 
\begin{equation}
\label{eqn:ideal}
    J_{\Gamma,\mathcal{X}_{\mathrm{f}}} = 0\text{ if and only if }\lambda_{\Gamma}\prec \lambda_{\Gamma/\mathcal{X}_{\mathrm{f}}}
\end{equation}
and, by a simlar proof as in \cite[Lemma~5.3]{H25},
\begin{equation}
\label{eqn:alg_ideal}
    J_{\Gamma,\mathcal{X}_{\mathrm{f}}}\cap\mathbb{C}[\Gamma] = \{0\}\text{ if and only if }\Gamma\text{ is algebraically covered by }\Gamma/\mathcal{X}_{\mathrm{f}},
\end{equation}
so $(1)$$\implies$$(2)$: is immediate from $J_{\Gamma,\mathcal{X}_{\mathrm{f}}} = 0$.\qed

\noindent
\textbf{Proof of }\bm{$(2)$$\iff$$(3)$$\iff$$(4)$}:  For $\Lambda_{1},\Lambda_{2}\in\mathcal{X}_{\mathrm{f}}$ such that $\Lambda_{1}\subseteq\Lambda_{2}$, we have $\im(Q_{\Lambda_{2}})\subseteq \im(Q_{\Lambda_{1}})$, so \ref{eqn:unitaries} implies $\lambda_{\Gamma/\Lambda_{2}}\prec \lambda_{\Gamma/\Lambda_{1}}$. Since every subgroup in $\mathcal{X}_{\mathrm{f}}$ contains one in $\mathcal{X}_{\mathrm{f},\mathrm{min}}$, it follows that $\lambda_{\Gamma/\mathcal{X}_{\mathrm{f},\mathrm{min}}}\sim \lambda_{\Gamma/\mathcal{X}_{\mathrm{f}}}$, so that
\begin{equation}
\label{eqn:reduction}
    J_{\Gamma,\mathcal{X}_{\mathrm{f}}} = J_{\Gamma,\mathcal{X}_{\mathrm{f},\mathrm{min}}}
\end{equation}
By Proposition \ref{prp:contained}, every $\Lambda\in\mathcal{X}_{\mathrm{f},\mathrm{min}}$ is contained in $\mathrm{T}$, and so the same is true for $\Lambda\in \overline{\mathcal{X}}_{\mathrm{f},\mathrm{min}}$. By Proposition \ref{prp:lambda_continuity}, 
\begin{equation}
\label{eqn:closure}
    J_{\Gamma,\mathcal{X}_{\mathrm{f},\mathrm{min}}} = J_{\Gamma,\overline{\mathcal{X}}_{\mathrm{f},\mathrm{min}}}\text{ and }J_{\mathrm{T},\mathcal{X}_{\mathrm{f},\mathrm{min}}} = J_{\mathrm{T},\overline{\mathcal{X}}_{\mathrm{f},\mathrm{min}}}.
\end{equation}
Now, \ref{eqn:closure}, together with \cite[Proposition~7.7]{H25}, implies
\begin{equation}
\label{eqn:induction}
    J_{\Gamma,\mathcal{X}_{\mathrm{f},\mathrm{min}}} = \{0\}\iff J_{\mathrm{T},\mathcal{X}_{\mathrm{f},\mathrm{min}}} = 0\text{ and }J_{\Gamma,\mathcal{X}_{\mathrm{f},\mathrm{min}}}\cap\mathbb{C}[\Gamma] = \{0\}\iff J_{\mathrm{T},\mathcal{X}_{\mathrm{f},\mathrm{min}}}\cap\mathbb{C}[\mathrm{T}] = \{0\}.
\end{equation}
By Lemma \ref{lem:increasing_finite}, $\mathrm{T}$ is a countable increasing union of finite groups, and therefore satisfies the \emph{intersection property} (\cite[Corollary~7.6]{H25}), so that
\begin{equation}
\label{eqn:intersection_property}
    J_{\mathrm{T},\mathcal{X}_{\mathrm{f},\mathrm{min}}}\cap\mathbb{C}[T] = \{0\}\iff J_{\mathrm{T},\mathcal{X}_{\mathrm{f},\mathrm{min}}} = \{0\}.
\end{equation}
Now, $(2)$$\iff$$(3)$ follows the second equivalence in \ref{eqn:induction} and \ref{eqn:alg_ideal}. $(3)$$\iff$$(4)$ follows from \ref{eqn:intersection_property} together with  \ref{eqn:alg_ideal} and \ref{eqn:ideal}. \qed

\noindent
\textbf{Proof of }\bm{$(4)$$\implies$$(5)$}: Set $\mathcal{Y} = \overline{\mathcal{X}}_{\mathrm{f}, \mathrm{min}}$. $\lambda_{\mathrm{T}}\prec \lambda_{\mathrm{T}/\mathcal{X}_{\mathrm{f},\mathrm{min}}}$ implies
$\lambda_{\mathrm{T}^{2}}\sim \lambda_{\mathrm{T}}\times\lambda_{\mathrm{T}}\prec \lambda_{\mathrm{T}/\mathcal{Y}}\times\lambda_{\mathrm{T}}\sim \lambda_{\mathrm{T}^{2}/\mathcal{Y}}.$ Because $\mathrm{T}$ is amenable (Lemma \ref{lem:increasing_finite}), $\sigma_{\mathrm{T}}\prec\lambda_{\mathrm{T}^{2}}$, and hence $\sigma_{\mathrm{T}}\prec \lambda_{\mathrm{T}^{2}/\mathcal{Y}}$. Theorem \ref{thm:main_idea} then implies $\ell^{2}_{\mathcal{Y}_{\mathrm{f}}}(\mathrm{T}) = \ell^{2}(\mathrm{T})$. Viewing $\ell^{2}(\mathrm{T})\subseteq \ell^{2}(\Gamma)$, so that $\ell^{2}_{\mathcal{Y}_{\mathrm{f}}}(\mathrm{T})\subseteq \ell^{2}_{\mathcal{X}_{\mathrm{f}}}(\Gamma)$, the equality $\ell^{2}_{\mathcal{Y}_{\mathrm{f}}}(\mathrm{T}) = \ell^{2}(\mathrm{T})$ and $\lambda_{\Gamma}\!\;$-\!\;invariance of $\ell^{2}_{\mathcal{X}_{\mathrm{f}}}(\Gamma)$ implies $(5)$.\qed

\noindent
\textbf{Proof of }\bm{$(5)$$\implies$$(6)$}: By Proposition \ref{prp:contained}, $\mathcal{X}_{\mathrm{f},\mathrm{min}}$ is countable and has finite orbits. Let $\mathcal{O}_{1},\mathcal{O}_{2},\dots$ be the distinct orbits of $\mathcal{X}_{\mathrm{f},\mathrm{min}}$. Write $\ell^{2}(\Gamma/\mathcal{O}_{n}) = \bigoplus_{\Lambda\in\mathcal{O}_{n}}\ell^{2}(\Gamma/\Lambda)$. Consider the bounded linear maps
    \begin{equation*}
        S:\ell^{2}(\Gamma/\mathcal{O}_{n})\to \ell^{2}(\Gamma),\text{ }\; \xi\mapsto \sum_{\Lambda\in\mathcal{O}_{n}}U_{\Lambda}\xi_{\Lambda},\text{ }\; T:\ell^{2}(\Gamma)\to \ell^{2}(\Gamma/\mathcal{O}_{n}),\text{ }\;\psi\mapsto\oplus_{\Lambda\in\mathcal{O}_{n}} U^{*}_{\Lambda}Q_{\Lambda}\psi,
    \end{equation*}
    where $U_{\Lambda}$ is as in \ref{eqn:unitaries}. Then for every $\gamma\in\Gamma^{2}$, we have
    \begin{equation}
    \label{eqn:drop_down}
        S\circ\sigma_{\Gamma/\mathcal{O}_{n}}(\gamma)\circ T = \big(\sum_{\Lambda\in\mathcal{O}_{n}}Q_{\Lambda}\big)\sigma(\gamma).
    \end{equation}
    Suppose $a\geq 0$ and  $\sigma_{\Gamma/\mathcal{O}_{n}}(a) = 0$. Then, \ref{eqn:drop_down} implies $(\sum_{\Lambda\in\mathcal{O}_{n}}Q_{\Lambda})\sigma_{\Gamma}(a) = 0$. Since $\sum_{\Lambda\in\mathcal{O}_{n}}Q_{\Lambda}$ is in the centre of $\im(\sigma_{\Gamma})$, the measurable functional calculus implies $Q_{n}\sigma_{\Gamma}(a) = 0$, where  
    \begin{equation*}
        Q_{n} := \bigvee_{\Lambda\in\mathcal{O}_{n}}Q_{\Lambda} = \text{S.O.T}-\lim_{n}\big(\sum_{\Lambda\in\mathcal{O}_{n}}Q_{\Lambda}\big)^{1/n}.
    \end{equation*}
 So, if $a\geq 0$, and $\sigma_{\Gamma/\mathcal{X}_{\mathrm{f},\mathrm{min}}}(a) = 0$, then $Q_{n}\sigma_{\Gamma}(a) = 0$ for all $n\in\mathbb{N}$. For every $\Lambda\in\mathcal{X}_{\mathrm{f}}$, there is $\Lambda_{0}\in\mathcal{X}_{\mathrm{f},\mathrm{min}}$ such that $\Lambda_{0}\subseteq \Lambda$ ($Q_{\Lambda}\leq Q_{\Lambda_{0}}$), hence $(5)$ implies  $\bigvee_{n} Q_{n} = \bigvee_{\Lambda\in\mathcal{X}_{\mathrm{f}}}Q_{\Lambda} = I$, proving $\sigma_{\Gamma}(a) = 0$. \qed

\noindent
\textbf{Proof of }\bm{$(6)$$\implies$$(7)$$\implies$$(8)$}: Follows from $\sigma_{\Gamma/\mathcal{X}_{\mathrm{f}}}\prec \sigma_{\Gamma/\mathcal{X}}\prec\pi_{\Gamma^{2}/\mathcal{X}}$.\qed
 
 \noindent
\textbf{Proof of }\bm{$(8)$$\implies$$(5)$}: This is Theorem \ref{thm:main_idea}.
\end{proofof}
To emphasize the above property is computable, we note the following.
\begin{prp}
Let $\Gamma$ be a countable group and $\mathcal{X}$ a closed conjugation-invariant collection of subgroups. Write $\mathrm{T}=\mathrm{T}(\Gamma)$ as an increasing union of finite groups $\mathrm{T}_{n}$, then $\mathrm{T}$ is algebraically covered by $\mathrm{T}/\mathcal{X}_{\mathrm{f},\mathrm{min}}$ if and only if the matrices $\mathrm{A}_{n}\in M_{\mathrm{T}_{n}\times \mathrm{T}_{n}}(\mathbb{N})$ defined by
\begin{equation}
    \big(\mathrm{A}_{n}\big)_{\gamma,\eta} = \# \{\Delta = \Lambda\cap T_{n}:\gamma^{\scriptscriptstyle-1}\eta\in \Delta,\text{ }\Lambda\in\mathcal{X}_{\mathrm{f},\mathrm{min}}\},\text{ }\gamma,\eta\in \mathrm{T}_{n}
\end{equation}
have non-zero determinants, for all $n\in\mathbb{N}$.
\end{prp}
\begin{proof}
    To see this, observe $\mathrm{A}_{n} = i^{*}_{n}i_{n}$, where $i_{n} = i:\mathbb{C}[T_{n}]\to \mathbb{C}[T_{n}/\mathcal{X}_{\mathrm{f},\mathrm{min}}]$ is as in Section \ref{ss:Coset_Groupoids}.
\end{proof}

As a first application, we establish Corollary B. We will see in the next section that more can be said about the ideal $\ker(\lambda_{\Gamma/\mathcal{X}})$ and its relationship with $\lambda_{\Gamma}.$

\begin{cor}
\label{cor:amen}
    Let $\Gamma$ be a countable amenable group and $\mathcal{X}$ a closed conjugation-invariant collection of subgroups. Then, $\lambda_{\Gamma}\prec\lambda_{\Gamma/\mathcal{X}}$ if and only if $\mathrm{T}(\Gamma)$ is algebraically covered by $\mathrm{T}(\Gamma)/\mathcal{X}_{\mathrm{f},\mathrm{min}}$.
\end{cor}
\begin{proof}
    If $\lambda_{\Gamma}\prec \lambda_{\Gamma/\mathcal{X}}$, then $\lambda_{\Gamma}\times\lambda_{\Gamma}\prec \lambda_{\Gamma/\mathcal{X}}\times\lambda_{\Gamma}$. Since $\lambda_{\Gamma/\mathcal{X}}\times\lambda_{\Gamma}\prec\pi_{\Gamma^{2}/\mathcal{X}}$ and $\sigma_{\Gamma}\prec \lambda_{\Gamma}\times\lambda_{\Gamma}$ (by amenability), the corollary immediately follows from Theorem \ref{thm:main_thm} [$(8)$$\implies$$(3)$] and [$(3)$$\implies$$(1)$].
\end{proof}

\section{Measure-Theoretic Properties of Coset Representations}
\label{s:meas}
In this section we apply Theorem \ref{thm:main_idea} to calculate weak closures of the various C*-kernels from coset representations appearing in the last section. The results can be summed up to say, up to a \enquote{set of measure zero} in $B(\ell^{2}(\Gamma))$, they are equal to the part of the C*-kernels associated to the finite subgroups. This provides some clarity to the rigidity phenomena for weak containment discovered in Theorem \ref{thm:main_idea}. As applications, we show the algebraic covering property in Theorem \ref{thm:main_thm} is equivalent to quasi-containment of $\lambda_{\Gamma}$ inside $\lambda_{\Gamma/\mathcal{X}}$, injectivity of $C^{*}(\Gamma)\to C^{*}(\Gamma/\mathcal{X})$ when $\Gamma$ satisfies \emph{Kirchberg's Factorization Property}, and, in general, the \emph{relative weak injectivity} of $C^{*}(\Gamma)\to C^{*}(\Gamma/\mathcal{X})$.

We denote by  $\overline{(-)}^{\mathrm{w}}$ the weak closures in $B(H)$. In our case, since we are working with *-subalgebras, the weak closures considered are equal to the closures in the other usual weak topologies considered on $B(H)$ (e.g. $\sigma$-weak, strong operator topology). Throughout, we implicitly use the observation that if $I$ is a self-adjoint ideal in a *-subalgebra $A$ of $B(H)$, then $\overline{I}^{\mathrm{w}} = q\overline{A}^{\mathrm{w}}$, where $q$ is the projection onto $\overline{IH}$.
\begin{cor}
\label{cor:main_cor}
    Let $\Gamma$ be a countable group and $\mathcal{X}$ a closed conjugation-invariant collection of subgroups. Then,
    \begin{equation*}
         \overline{\sigma_{\Gamma}\big(\ker(\pi_{\Gamma^{2}/\mathcal{X}})\big)}^{\mathrm{w}} =\overline{\sigma_{\Gamma}\big(\ker(\sigma_{\Gamma/\mathcal{X}})\big)}^{\mathrm{w}}  = (I-P)S(\Gamma),
    \end{equation*}
    where $S(\Gamma) = \sigma_{\Gamma}(\Gamma\times\Gamma)''$ and $P$ is the projection onto the closed linear span of $\mathbbm{1}_{\gamma\Lambda}$, $\gamma\in\Gamma$, $\Lambda\in\mathcal{X}_{\mathrm{f}}$.
\end{cor}
\begin{proof}
    Let $H = \overline{\sigma_{\Gamma}\big(\ker(\pi_{\Gamma^{2}/\mathcal{X}})\big)\ell^{2}(\Gamma)}$. Then, $\sigma_{\Gamma}|_{H^{\perp}}\prec \pi_{\Gamma^{2}/\mathcal{X}}$, so Theorem \ref{thm:main_idea} implies $H^{\perp}\subseteq \ell^{2}_{\mathcal{X}_{\mathrm{f}}}(\Gamma)$, and therefore $\im(I-P)\subseteq H$. The reverse inclusion holds because $\ker(\pi_{\Gamma^{2}/\mathcal{X}})\subseteq \ker(\sigma_{\Gamma/\mathcal{X}_{\mathrm{f}}})$ and every $a\in \ker(\sigma_{\Gamma/\mathcal{X}_{\mathrm{f}}})$ satisfies $\sigma_{\Gamma}(a)\mathbbm{1}_{\gamma\Lambda} = 0$ (see the proof of Theorem \ref{thm:main_thm} [$(5)$$\implies$$(6)$]), so that $\overline{\sigma_{\Gamma}(\ker(\sigma_{\mathcal{X}_{\mathrm{f}}}))\ell^{2}(\Gamma)}\subseteq \im(I-P)$. Hence, $H = \im(I-P)$, proving $\overline{\sigma_{\Gamma}\big(\ker(\pi_{\Gamma^{2}/\mathcal{X}})\big)}^{\mathrm{w}}  = (I-P)S(\Gamma)$. Since $\ker(\pi_{\Gamma^{2}/\mathcal{X}})\subseteq \ker(\sigma_{\Gamma/\mathcal{X}})\subseteq \ker(\sigma_{\Gamma/\mathcal{X}_{\mathrm{f}}})$, we also have $\overline{\sigma_{\Gamma}\big(\ker(\sigma_{\Gamma/\mathcal{X}})\big)}^{\mathrm{w}} = (I-P)S(\Gamma)$.
\end{proof}

Recall that a \emph{weak expectation} for a *-homomorphism $i:A\to B$ is a c.p.c map $\Phi:B\to A^{**}$ such that $\Phi\circ i$ equals the standard inclusion $A\subseteq A^{**}$. This a property for \emph{injective} *-homomorphisms. By \cite[Proposition~3.1]{K93}, it is equivalent to injectivity of $i\otimes_{\mathrm{max}}\text{id}_{C^{*}(\mathbb{F}^{\infty})}$, so if $A$ is nuclear and $i$ is injective, then $i\otimes_{\mathrm{max}}\text{id}_{C^{*}(\mathbb{F}^{\infty})} = i\otimes_{\mathrm{min}}\text{id}_{C^{*}(\mathbb{F}^{\infty})}$ implies a weak expectation always exists.

\begin{cor}
\label{cor:image}
    Let $\Gamma$ be a countable group and $\mathcal{X}$ a closed conjugation-invariant collection of subgroups. If $\im(i)\subseteq C^{*}(\Gamma/\mathcal{X})$ admits a weak expectation, then
\begin{equation*}
    \overline{\lambda_{\Gamma}\big(\ker(\pi_{\Gamma/\mathcal{X}})\big)}^{\mathrm{w}} = (I-P)L(\Gamma).
\end{equation*}
 where $L(\Gamma) = \lambda_{\Gamma}(\Gamma)''$ and $P$ is the projection onto the closed linear span of $\mathbbm{1}_{\gamma\Lambda}$, $\gamma\in\Gamma$, $\Lambda\in\mathcal{X}_{\mathrm{f}}$.
\end{cor}
\begin{proof}
Note that $\ker(\pi_{\Gamma^{2}/\mathcal{X}}) = \ker(i\otimes_{\mathrm{max}}\text{id}_{C^{*}(\Gamma)})$. Let $\pi = i:C^{*}(\Gamma)\to \im(i)$ and $\iota:\im(i)\to C^{*}(\Gamma/\mathcal{X})$ the inclusion, so that $\iota\circ \pi = i$.  Since $\iota$ admits a weak expectation $\Phi$, the map $\iota\otimes_{\mathrm{max}}\text{id}_{C^{*}(\Gamma)}$ remains injective (apply $\Phi\otimes_{\mathrm{max}}\text{id}_{C^{*}(\Gamma)}$). Therefore,
\begin{equation*}
    \ker(i\otimes_{\mathrm{max}}\text{id}_{C^{*}(\Gamma)}) = (\pi\otimes_{\mathrm{max}}\text{id}_{C^{*}(\Gamma)})^{-1}\big(\ker(\iota\otimes_{\mathrm{max}}\text{id}_{C^{*}(\Gamma)})\big) = \ker(\pi\otimes_{\max}\text{id}_{C^{*}(\Gamma)}).
\end{equation*}
Since $\pi$ is surjective and $\otimes_{\mathrm{max}}$ is projective,
\begin{equation*}
    \ker(\pi\otimes_{\max}\text{id}_{C^{*}(\Gamma)}) = \ker(\pi)\otimes_{\mathrm{max}}C^{*}(\Gamma) = \ker(\pi_{\Gamma/\mathcal{X}})\otimes_{\mathrm{max}}C^{*}(\Gamma),
\end{equation*}
and therefore $\ker(\pi_{\Gamma^{2}/\mathcal{X}}) = \ker(\pi_{\Gamma/\mathcal{X}})\otimes_{\mathrm{max}}C^{*}(\Gamma)$. Hence,
\begin{equation*}
    \overline{\sigma_{\Gamma}\big(\ker(\pi_{\Gamma^{2}/\mathcal{X}})\big)\ell^{2}(\Gamma)} = \overline{\lambda_{\Gamma}\big(\ker(\pi_{\Gamma/\mathcal{X}})\big)\ell^{2}(\Gamma)},
\end{equation*}
so that Corollary \ref{cor:main_cor} implies $\im(I-P) = \overline{\lambda_{\Gamma}\big(\ker(\pi_{\Gamma/\mathcal{X}})\big)\ell^{2}(\Gamma)}$.
\end{proof}

\begin{rmk}
    When $\Gamma$ is amenable, a weak expectation for $\im(i)\subseteq C^{*}(\Gamma/\mathcal{X})$ always exists, and $\pi_{\Gamma/\mathcal{X}}\sim \lambda_{\Gamma/\mathcal{X}}$ (Proposition \ref{prp:wk_cont}), so the corollary above shows
    \begin{equation}
\overline{\lambda_{\Gamma}\big(\ker(\lambda_{\Gamma/\mathcal{X}})\big)}^{\mathrm{w}} = (I-P)L(\Gamma).\tag*{\qed}
\end{equation}
\end{rmk}
\vspace{-5pt}
We provide a sufficient condition for the existence of a weak expectation which is more general than amenability of $\Gamma$.
\begin{prp}
\label{prp:reduction}
    Let $\Gamma$ be a countable group and $\mathcal{X}$ a closed conjugation-invariant collection of subgroups. Let $N$ be a subgroup of $\Gamma$ containing every $\Lambda\in\mathcal{X}$. Then, $\im(i)\subseteq C^{*}(\Gamma/\mathcal{X})$ admits a weak expectation if and only if $\im(i_{N})\subseteq C^{*}(N/\mathcal{X})$ does, where $i_{N} = i:C^{*}(N)\to C^{*}(N/\mathcal{X})$.

    Assuming a weak expectation exists,  $i$ is injective if and only if $i_{N}$ is injective.
\end{prp}
\begin{proof}
The diagram
$$\begin{tikzcd}
C^{*}(\Gamma) \arrow[r, "i"] \arrow[d, "\mathbb{E}"'] & C^{*}(\Gamma/\mathcal{X}) \arrow[d, "\mathbb{E}_{\mathcal{X}}"] \\
C^{*}(N) \arrow[r, "i_{N}"]                           & C^{*}(N/\mathcal{X})                                           
\end{tikzcd}$$
commutes, where $\mathbb{E}$ and $\mathbb{E}_{\mathcal{X}}$ are the conditional expectations given by restriction on compactly supported functions. Therefore, $\mathbb{E}_{\mathcal{X}}(\im(i)) = \im(i_{N})$, so that if $\Phi:C^{*}(\Gamma/\mathcal{X})\to  \im(i)^{**}$ is a weak expectation for $\im(i)\subseteq C^{*}(\Gamma/\mathcal{X})$, then $\mathbb{E}_{\mathcal{X}}^{**}\circ \Phi|_{C^{*}(N/\mathcal{X})}$ is a weak expectation for $\im(i_{N})\subseteq C^{*}(N/\mathcal{X})$.

For the reverse direction, suppose $\Psi:C^{*}(N/\mathcal{X})\to \im(i_{N})^{**}$ is a weak expectation. For $\gamma\in\Gamma$ and a function $f\in C_{c}(\gamma N/\mathcal{X})$, let $g\in C_{c}(N/\mathcal{X})$ be the unique function such that $f = i(\gamma)g$. Define 
\begin{equation}
    \Phi(f) := i(\gamma)\Psi(g).
\end{equation}
This definition is independent of the coset representative $\gamma$ for $\gamma N$. For if $\gamma' = \gamma n$ for some $n\in N$, let $g'\in C_{c}(N/\mathcal{X})$ be such that $f = i(\gamma')g'$. Then, $i(n)g' = g$, so that $i(\gamma)\Psi(g) = i(\gamma)\Psi(i(n)g')$. Since $\im(i_{N})$ is in the multiplicative domain of $\Psi$ (\cite[Theorem~3.18]{P03}), we have $i(\gamma)\Psi(i(n)g') = i(\gamma)i(n)\Psi(g') = i(\gamma')\Psi(g')$. This proves that $\Phi$ is well defined. Extend the definition linearly to all of $C_{c}(\Gamma/\mathcal{X})$. By construction, we have that $\Phi\circ i(\gamma) = i(\gamma)$ (the latter viewed as in $\im(i)^{**}$), so it remains to show complete positivity.

Every $A\in M_{n}(C_{c}(\Gamma/\mathcal{X}))$ can be written as $A = \sum^{m}_{j=1}A_{j}$, where $A_{j}\in M_{n}(C_{c}(\gamma_{i}N/\mathcal{X}))$ for some $\gamma_{1},...,\gamma_{m}\in\Gamma$. Write $A_{j} = \mathrm{I}(\gamma_{j})B_{j}$, where $B_{j}\in C_{c}(N/\mathcal{X})$ and $\mathrm{I}(\gamma_{j})$ is the diagonal matrix with all (non-zero) entries $i(\gamma_{j})$. Then, $\Phi^{(n)}(A^{*}A) = \sum_{i,j\leq m}\mathrm{I}(\gamma_{i})^{*}\Psi^{(n)}(B^{*}_{i}B_{j})\mathrm{I}(\gamma_{j})\geq 0$ by complete positivity of $\Psi$.

Now, suppose $\ker(i_{N}) = 0$, and let $\Psi_{0}$ be the weak expectation for $i_{N}$ satisfying $\Psi = \pi^{**}\circ\Psi_{0}$, where $\pi = i_{N}:C^{*}(N)\to \im(i_{N})$. By repeating the same construction above applied to $\Psi_{0}$, we obtain a weak expectation $\Phi_{0}:C^{*}(\Gamma/\mathcal{X})\to C^{*}(\Gamma)^{**}$ for $i$, proving $i$ is injective.

Finally, assume $i$ is injective The commutative diagram above implies $\mathbb{E}(\ker(i))\subseteq \ker(i_{N})$. Since $i|_{C^{*}(N)}  = i_{N}$, we have $\ker(i)\cap C^{*}(N) = \ker(i_{N})$, so the reverse inclusion holds. Therefore, if $\ker(i) = 0$, then $\ker(i_{N}) = \mathbb{E}(\ker(i))  = 0$.
\end{proof}

\begin{rmk}
     It may seem unnecessary to assume the existence of a weak expectation for injectivity of $i_{N}$ to imply injectivity of $i$, but in some cases the two properties are equivalent; let $\Gamma = N\times\mathbb{F}^{\infty}$ and $\mathcal{X}$ be a closed conjugation-invariant collection of subgroups in $N$ such that $i_{N}$ is injective. Then, $i = i_{N}\otimes_{\mathrm{max}}\text{id}_{C^{*}(\mathbb{F}^{\infty})}$, so that, by \cite[Proposition~3.1]{K93}, $i$ is injective if and only if $i_{N}$ admits a weak expectation.\qed
\end{rmk}
\vspace{-5pt}

Ultimately, existence of a weak expectation for $i$ is equivalent to the algebraic covering property. 

\begin{cor}
\label{cor:WEP_char}
    Let $\Gamma$ be a countable group and $\mathcal{X}$ a closed conjugation-invariant collection of subgroups. Then, $C^{*}(\Gamma)\to C^{*}(\Gamma/\mathcal{X})$ admits a weak expectation if and only if $\Gamma$ is algebraically covered by $\Gamma/\mathcal{X}_{\mathrm{f}}$.
\end{cor}
\begin{proof}
We first prove the \enquote{only if} direction. Let $\Phi$ be a weak expectation for $C^{*}(\Gamma)\to C^{*}(\Gamma/\mathcal{X})$. Then, $\pi^{**}\circ\Phi$ is a weak expectation for $\im(i)\subseteq C^{*}(\Gamma/\mathcal{X})$, where $\pi = i:C^{*}(\Gamma)\to \im(i)$. Therefore, Corollary \ref{cor:image} applies to show $0  = \overline{\lambda_{\Gamma}\big(\ker(\pi_{\Gamma/\mathcal{X}})\big)}^{\mathrm{w}}  =(I-P)L(\Gamma)$, and hence $\ell_{\mathcal{X}_{\mathrm{f}}}^{2}(\Gamma) = \ell^{2}(\Gamma)$. Theorem \ref{thm:main_thm} [$(5)$$\implies$$(2)$] implies $\Gamma$ is a algebraically covered by $\Gamma/\mathcal{X}_{\mathrm{f}}$.

    To prove the \enquote{if} direction, let $\mathcal{Y} = \overline{\mathcal{X}}_{\mathrm{f},\mathrm{min}}$. By Proposition \ref{prp:contained}, every subgroup in $\mathcal{Y}$ is contained in $\mathrm{T} = \mathrm{T}(\Gamma)$ and Theorem \ref{thm:main_thm} [$(2)$$\implies$$(4)$] together with Proposition \ref{prp:quasi_reg} shows $i_{\mathrm{T}}:C^{*}(\mathrm{T})\to C^{*}(\mathrm{T}/\mathcal{Y})$ is injective. Since $\mathrm{T}$ is amenable, $i_{\mathrm{T}}$ admits a weak expectation. Proposition \ref{prp:reduction} then implies $C^{*}(\Gamma)\to C^{*}(\Gamma/\mathcal{Y})$ is injective and admits a weak expectation $\Psi$. Then, $\Phi = \Psi\circ \kappa$ is a weak expectation for $C^{*}(\Gamma)\to C^{*}(\Gamma/\mathcal{X})$, where $\kappa:C^{*}(\Gamma/\mathcal{X})\to C^{*}(\Gamma/\mathcal{Y})$ is the *-homomorphism extending the restriction map.
\end{proof}

Recall that $\Gamma$ satisfies \emph{Kirchberg's Factorization Property} if $\sigma_{\Gamma}$ descends to a representation of $C^{*}(\Gamma)\otimes_{\mathrm{min}}C^{*}(\Gamma)$ \cite[Definition~6.4.2]{BO08}. For such groups, we show the existence of a weak expectation in the context of Corollary \ref{cor:WEP_char} is unnecessary.

\begin{prp}
\label{prp:K}
    Let $\Gamma$ be a countable group satisfying Kirchberg's Factorization Property and $\mathcal{X}$ a closed conjugation-invariant collection of subgroups. If $i:C^{*}(\Gamma)\to C^{*}(\Gamma/\mathcal{X})$ is injective, then $\Gamma$ is algebraically covered by $\Gamma/\mathcal{X}_{\mathrm{f}}.$
\end{prp}
\begin{proof}
    Recall that $\ker(\pi_{\Gamma^{2}/\mathcal{X}}) = \ker(i\otimes_{\mathrm{max}}\text{id}_{C^{*}(\Gamma)})$. By injectivity of $i$ and $\otimes_{\mathrm{min}}$, it follows that $\ker(i\otimes_{\mathrm{min}}\text{id}_{C^{*}(\Gamma)}) = 0$. Therefore, $\pi\big(\ker(\pi_{\Gamma^{2}/\mathcal{X}})\big) = \pi\big(\ker(i\otimes_{\mathrm{max}}\text{id}_{C^{*}(\Gamma)})\big)\subseteq \ker(i\otimes_{\mathrm{min}}\text{id}_{C^{*}(\Gamma)}) = 0$, where $\pi: C^{*}(\Gamma)\otimes_{\mathrm{max}}C^{*}(\Gamma)\to C^{*}(\Gamma)\otimes_{\mathrm{min}}C^{*}(\Gamma)$ is the projection. By Kirchberg's Factorization Property, $\sigma_{\Gamma}$ factors through $\pi$, and therefore $\sigma_{\Gamma}\big(\ker(\pi_{\Gamma^{2}/\mathcal{X}})\big) = 0$. Corollary \ref{cor:main_cor} then implies $0 = \overline{\sigma_{\Gamma}(\ker(\pi_{\Gamma^{2}/\mathcal{X}}))}^{\mathrm{w}} = (I-P)S(\Gamma)$, proving $P = I$. Theorem \ref{thm:main_thm} [$(5)$$\implies$$(2)$] then shows $\Gamma$ is algebraically covered by $\Gamma/\mathcal{X}_{\mathrm{f}}$.
\end{proof}

\begin{cor}
\label{cor:KFP_alg_cover_char}
    Let $\Gamma$ be a countable group satisfying Kirchberg's Factorization Property and $\mathcal{X}$ a closed conjugation-invariant collection of subgroups. Then, $C^{*}(\Gamma)\to C^{*}(\Gamma/\mathcal{X})$ is injective if and only if $\Gamma$ is algebraically covered by $\Gamma/\mathcal{X}_{\mathrm{f}}$.
\end{cor}
\begin{proof}
    Immediate from Corollary \ref{cor:WEP_char} and Proposition \ref{prp:K}.
\end{proof}

Regardless of the existence of a weak expectation, we can still identify the $\lambda_{\Gamma}$ - weak* closure of $\ker(\pi_{\Gamma/\mathcal{X}})$ up to the contribution from subgroups in $\mathcal{X}$ that are \emph{locally finite} (increasing union of finite subgroups). Let $\mathcal{X}_{\mathrm{l.f}}$ denote the locally finite subgroups in $\mathcal{X}$. Observe that $\mathcal{X}_{\mathrm{l.f}}$ is closed and conjugation invariant. Our convention is if $\mathcal{X}_{\mathrm{l.f}} = \emptyset$, then $\pi_{\Gamma/\mathcal{X}_{\mathrm{l.f}}}$ is the zero representation.

\begin{prp}
\label{prp:loc_fin}
     Let $\Gamma$ be a countable group and $\mathcal{X}$ a closed-conjugation-invariant collection of subgroups. Then,
\begin{equation*}
\overline{\lambda_{\Gamma}\big(\ker(\pi_{\Gamma/\mathcal{X}})\big)}^{\mathrm{w}} = \overline{\lambda_{\Gamma}\big(\ker(\pi_{\Gamma/\mathcal{X_{\mathrm{l.f}}}})\big)}^{\mathrm{w}}\subseteq (I-P)L(\Gamma)
\end{equation*}
where $\mathcal{X}_{\mathrm{l.f}}$ denotes the locally finite subgroups in $\mathcal{X}$.
\end{prp}
\begin{proof}
    Let $H = \overline{\lambda_{\Gamma}\big(\ker(\pi_{\Gamma/\mathcal{X}})\big)\ell^{2}(\Gamma)}$, and $q$ the projection in $B(\ell^{2}(\Gamma))$ onto $H^{\perp}$. Note that $q$ is a central element in $L(\Gamma)$, and, by construction, $\ker(\pi_{\Gamma/\mathcal{X}})\subseteq \ker(q\lambda_{\Gamma})$. By Arveson's Extension Theorem, there is a c.p.c map $\Phi:C^{*}(\Gamma/\mathcal{X})\to B(\ell^{2}(\Gamma))$ such that $\Phi\circ i = q\lambda_{\Gamma}$. In particular, by \cite[Theorem~3.18]{P03}, $\im(i)$ is in the multiplicative domain of $\Phi$ and $q\Phi = \Phi q = \Phi$.

    For a finite set $F\subseteq \Gamma$, let $\mathcal{Z}(F) = \{\Lambda\in\mathcal{X}: F\subseteq \Lambda\}$, which is clopen in $\mathcal{X}$. Denote by $\langle F\rangle $ the subgroup of $\Gamma$ generated by $F$. We have
    \begin{equation}
    \label{eqn:cover}
        \mathcal{U}:= \mathcal{X}\setminus\mathcal{X}_{\mathrm{l.f}} = \bigcup_{|F|<\infty,\text{ } |\langle F\rangle| =\infty}\mathcal{Z}(F).
    \end{equation}
Consider $\mathbbm{1}_{\mathcal{Z}(F)}\in C(\mathcal{X})\subseteq C^{*}(\Gamma/\mathcal{X})$. Every $\Lambda\in \mathcal{Z}(F)$ contains $\langle F\rangle$, and therefore 
\begin{equation*}
    i(\gamma)\mathbbm{1}_{\mathcal{Z}(F)} = \mathbbm{1}_{\mathcal{Z}(F)}\text{ for every }\gamma\in\langle F\rangle. 
\end{equation*}
Since $q\Phi = \Phi$ and $\im(i)$ is in the multiplicative domain, it follows that 
\begin{equation}
\label{eqn:invariance}
    \lambda_{\Gamma}(\gamma)\Phi(\mathbbm{1}_{\mathcal{Z}(F)}) = q\lambda_{\Gamma}(\gamma)\Phi(\mathbbm{1}_{\mathcal{Z}(F)}) = \Phi(\mathbbm{1}_{\mathcal{Z}(F)})\text{ for every }\gamma\in\langle F\rangle. 
\end{equation}
$\lambda_{\Gamma}(\gamma)\to 0$ weakly if $\gamma\to \infty$, so if $\langle F\rangle$ is infinite, then \ref{eqn:invariance} implies $\Phi(\mathbbm{1}_{\mathcal{Z}(F)}) = 0$. By \ref{eqn:cover} and positivity of $\Phi$, it follows that $\Phi(C_{0}(\mathcal{U})) = 0$. Since $\im(i)$ is in the multiplicative domain of $\Phi$, $A = \overline{\text{span}_{\mathbb{C}}\big\{\im(i)C_{c}(\mathcal{U})\big\}}$ satisfies $\Phi(A) = 0$. Now, $C_{c}(\Gamma/\:\mathcal{U})$ is dense in the ideal $C^{*}(\Gamma/\:\mathcal{U})$ and $C_{c}(\Gamma/\:\mathcal{U}) = \text{span}_{\mathbb{C}}\big\{\im(i)C_{c}(\mathcal{U})\big\}$. Therefore,
\begin{equation}
\label{eqn:zero}
    \Phi(C^{*}(\Gamma/\:\mathcal{U})) = 0.
\end{equation}
Note that $i(\ker(\pi_{\Gamma/\mathcal{X}_{\mathrm{l.f}}}))\subseteq C^{*}(\Gamma/\:\mathcal{U})$, so \ref{eqn:zero} and $\Phi\circ i = q\lambda_{\Gamma}$ implies $q\lambda_{\Gamma}\big(\ker(\pi_{\Gamma/\mathcal{X}_{\mathrm{l.f}}})\big) =0$, and therefore
    $(1-q)\lambda_{\Gamma}\big(\ker(\pi_{\Gamma/\mathcal{X}_{\mathrm{l.f}}})\big) = \lambda_{\Gamma}\big(\ker(\pi_{\Gamma/\mathcal{X}_{\mathrm{l.f}}})\big).$
Since $\overline{\lambda_{\Gamma}\big(\ker(\pi_{\Gamma/\mathcal{X}})\big)}^{\mathrm{w}} = (1-q)L(\Gamma)$, we have shown 
\begin{equation*}
    \overline{\lambda_{\Gamma}\big(\ker(\pi_{\Gamma/\mathcal{X}_{\mathrm{l.f}}})\big)}^{\mathrm{w}}\subseteq \overline{\lambda_{\Gamma}\big(\ker(\pi_{\Gamma/\mathcal{X}})\big).}^{\mathrm{w}}
\end{equation*}
The reverse inclusion follows from $\ker(\pi_{\Gamma/\mathcal{X}})\subseteq \ker(\pi_{\Gamma/\mathcal{X}_{\mathrm{l.f}}})$. The containment in $(I-P)L(\Gamma)$ follows from $\ker(\pi_{\Gamma/\mathcal{X}})\subseteq \ker(\lambda_{\Gamma/\mathcal{X}_{\mathrm{f}}})$.
\end{proof}

This calculation allows us to characterize weak containment of $\lambda_{\Gamma}$ in $\pi_{\Gamma/\mathcal{X}}$ more broadly.

\begin{cor}
\label{cor:amen_l.f._alg_char}
    Let $\Gamma$ be a countable group and $\mathcal{X}$ a closed-conjugation-invariant collection of subgroups such that either $\mathcal{X}_{\mathrm{l.f}}=\emptyset$ or the subgroup $N$ generated from all $\Lambda\in \mathcal{X}_{\mathrm{l.f}}$ is amenable. Then, 
    \begin{equation*}
    \overline{\lambda_{\Gamma}\big(\ker(\pi_{\Gamma/\mathcal{X}})\big)}^{\mathrm{w}} = \overline{\lambda_{\Gamma}\big(\ker(\lambda_{\Gamma/\mathcal{X}})\big)}^{\mathrm{w}}  =(I-P)L(\Gamma).
    \end{equation*}
    Consequently, $\lambda_{\Gamma}\prec \pi_{\Gamma/\mathcal{X}}$ if and only if $\Gamma$ is algebraically covered by $\Gamma/\mathcal{X}_{\mathrm{f}}$.
\end{cor}
\begin{proof}

By Proposition \ref{prp:loc_fin}, we have $\overline{\lambda_{\Gamma}\big(\ker(\pi_{\Gamma/\mathcal{X}})\big)}^{\mathrm{w}} = \overline{\lambda_{\Gamma}\big(\ker(\pi_{\Gamma/\mathcal{X}_{\mathrm{l.f}}})\big)}^{\mathrm{w}}$, so the case $\mathcal{X}_{\mathrm{l.f.}} = \emptyset$ immediately follows. If $N$ is amenable, then $\im(i_{N})\subseteq C^{*}(N/\mathcal{X}_{\mathrm{l.f}})$ admits a weak expectation. Proposition \ref{prp:loc_fin} then implies $\im(i)\subseteq C^{*}(\Gamma/\mathcal{X})$ admits a weak expectation. Therefore, Corollary \ref{cor:image} implies $\overline{\lambda_{\Gamma}\big(\ker(\pi_{\Gamma/\mathcal{X}_{\mathrm{l.f}}})\big)}^{\mathrm{w}} = (I-P)L(\Gamma)$, proving $\overline{\lambda_{\Gamma}\big(\ker(\pi_{\Gamma/\mathcal{X}})\big)}^{\mathrm{w}} = (I-P)L(\Gamma)$. The final equality $\overline{\lambda_{\Gamma}\big(\ker(\lambda_{\Gamma/\mathcal{X}})\big)}^{\mathrm{w}} = (I-P)L(\Gamma)$ follows from $\ker(\pi_{\Gamma/\mathcal{X}})\subseteq \ker(\lambda_{\Gamma/\mathcal{X}})\subseteq \ker(\lambda_{\Gamma/\mathcal{X}_{\mathrm{f}}})$. The consequence is then immediate from Theorem \ref{thm:main_thm} [$(5)$$\iff$$(2)$].
\end{proof}

We determine the precise relationship between the von-Neumann algebras generated by $\lambda_{\Gamma}$ and $\lambda_{\Gamma/\mathcal{X}}$.

\begin{prp}
\label{prp:q_mapping}
     Let $\Gamma$ be a countable group and $\mathcal{X}$ a closed-conjugation-invariant collection of subgroups. Then,
     \begin{equation*}
         \tilde{\lambda}_{\Gamma}(\ker(\tilde{\lambda}_{\Gamma/\mathcal{X}})) = (I-P)L(\Gamma),
     \end{equation*}
    where $\tilde{\lambda}_{\Gamma}$ and $\tilde{\lambda}_{\Gamma/\mathcal{X}}$ denote the weak*-continuous extensions of $\lambda_{\Gamma}$ and $\lambda_{\Gamma/\mathcal{X}}$ to $C^{*}(\Gamma)^{**}$.
\end{prp}
\begin{proof}
    For $\Lambda\in\mathcal{X}$, let $\omega_{\Lambda}$ denote the weak*-continuous state $\omega_{\Lambda}(a):= \langle \mathbbm{1}_{\Lambda}, \tilde{\lambda}_{\Gamma/\Lambda}(a)\mathbbm{1}_{\Lambda}\rangle$, $a\in C^{*}(\Gamma)^{**}$. Note $\mathbbm{1}_{\Lambda}$ is cyclic for $\lambda_{\Gamma/\Lambda}$ and  
    \begin{equation}
    \label{eqn:conj_invar}
        \omega_{\Lambda}(\gamma a\gamma^{\scriptscriptstyle-1}) = \omega_{\gamma^{\scriptscriptstyle-1}\Lambda\gamma}(a)\text{  for all }\gamma\in\Gamma\text{ and }a\in C^{*}(\Gamma)^{**}.
    \end{equation}
     Therefore, conjugation invariance of $\mathcal{X}$ implies
    \begin{equation}
    \label{eqn:description}
    \ker(\tilde{\lambda}_{\Gamma/\mathcal{X}}) = \{a\in C^{*}(\Gamma)^{**}: \omega_{\Lambda}(a^{*}a) = 0,\text{ }\forall\Lambda\in\mathcal{X}\}.
    \end{equation}
Let $p_{\Lambda}\in C^{*}(\Gamma)^{**}$ be the projection such that 
\begin{equation}
\label{eqn:proj}
    C^{*}(\Gamma)^{**}(1-p_{\Lambda}) = \{a\in C^{*}(\Gamma)^{**}: \omega_{\Lambda}(a^{*}a) = 0\}.
\end{equation}
Then, by \ref{eqn:conj_invar}, we have $\gamma\: p_{\Lambda}\gamma^{\scriptscriptstyle-1} = p_{\gamma\Lambda\gamma^{\scriptscriptstyle-1}}$, for all $\Lambda\in\mathcal{X}$ and $\gamma\in\Gamma$, so that the join $p = \bigvee_{\Lambda\in\mathcal{X}}\:p_{\Lambda}$ is central. Equation \ref{eqn:description} and \ref{eqn:proj} imply
\begin{equation}
\label{eqn:kernel_identity}
     \ker(\tilde{\lambda}_{\Gamma/\mathcal{X}}) = (1-p)C^{*}(\Gamma)^{**}.
\end{equation}
Now, note that $\omega_{\Lambda}((1-\lambda)^{*}(1-\lambda)) = 0$ for all $\lambda\in\Lambda$, so that $(1-\lambda)(1-p_{\Lambda}) = 1-\lambda$. Re-arranging, and using $\lambda p_{\Lambda}\lambda^{\scriptscriptstyle-1} = p_{\Lambda}$, we have
\begin{equation*}
    \lambda\: p_{\Lambda} = p_{\Lambda}\lambda = p_{\Lambda}\text{ for all }\lambda\in\Lambda\text{ and }\Lambda\in\mathcal{X}.
\end{equation*}
Since $\lambda_{\Gamma}(\gamma)\to 0$ weakly if $\gamma\to\infty$, the above implies that if $\Lambda$ is infinite, then $\tilde{\lambda}_{\Gamma}(p_{\Lambda}) = 0.$ If $\Lambda$ is finite, by applying the unitary equivalence $\lambda_{\Gamma/\Lambda}\sim_{u.e}\lambda_{\Gamma}|_{\im(Q_{\Lambda})}$ in \ref{eqn:unitaries}, we see that 
\begin{equation*}
    \omega_{\Lambda}(a) = |\Lambda|\tau(\tilde{\lambda}_{\Gamma}(a) P_{\Lambda})\text{ for all }a\in C^{*}(\Gamma)^{**},
\end{equation*}
where $\tau$ is the canonical trace on $L(\Gamma)$ and $P_{\Lambda} = \frac{1}{|\Lambda |}\sum_{\lambda\in\Lambda}\lambda_{\Gamma}(\lambda)$. Therefore, $\tilde{\lambda}_{\Gamma}(p_{\Lambda}) = P_{\Lambda}$. Since weak* continuous *-homomorphisms commute with joins, it follows that $\tilde{\lambda}_{\Gamma}(p) =\bigvee_{\Lambda\in\mathcal{X}_{\mathrm{f}}}P_{\Lambda} = P$, and so \ref{eqn:kernel_identity} implies 
\begin{equation*}
    \tilde{\lambda}_{\Gamma}(\ker(\tilde{\lambda}_{\Gamma/\mathcal{X}})) = (I-P)L(\Gamma).\qedhere
\end{equation*}

\end{proof}

Finally, we show the algebraic covering property is equivalent to yet another property - quasi-containment of $\lambda_{\Gamma}$ in $\lambda_{\Gamma/\mathcal{X}}$. Recall that for two representation $\pi$ and $\vartheta$ of a $C^{*}$-algebra $A$, $\pi$ is \emph{quasi-contained in $\vartheta$} (written $\pi \prec_{q}\vartheta$) if $\pi$ is unitarily equivalent to a sub-representation of $\oplus_{\mathbb{N}}\vartheta$. Equivalently, as mentioned in \cite{W18}, there is a weak* continuous *-homomorphism $\vartheta(A)''\to \pi(A)''$ making the diagram
\begin{equation}
\label{eqn:alt_q_char}
\begin{tikzcd}
A^{**} \arrow[r, "\tilde{\vartheta}"] \arrow[rd, "\tilde{\pi}"] & \vartheta(A)'' \arrow[d] \\
                                                                & \pi(A)''                
\end{tikzcd}
\end{equation}
commute, where $\tilde{\pi}$ and $\tilde{\vartheta}$ are the respective weak* continuous extensions.

\begin{cor}
\label{cor:q_contained}
     Let $\Gamma$ be a countable group and $\mathcal{X}$ a closed-conjugation-invariant collection of subgroups. Then, $\lambda_{\Gamma}\prec_{q}\lambda_{\Gamma/\mathcal{X}}$ if and only if $\Gamma$ is algebraically covered by $\Gamma/\mathcal{X}_{\mathrm{f}}$.
\end{cor}
\begin{proof}
    The diagram \ref{eqn:alt_q_char} shows $\lambda_{\Gamma}\prec_{q}\lambda_{\Gamma/\mathcal{X}}$ if and only if $\tilde{\lambda}_{\Gamma}(\ker(\tilde{\lambda}_{\Gamma/\mathcal{X}})) = 0$. This happens, by Proposition \ref{prp:q_mapping} together with Theorem \ref{thm:main_thm}\:[$(5)$$\iff$$(2)$], if and only if $\Gamma$ is algebraically covered by $\Gamma/\mathcal{X}_{\mathrm{f}}$.
\end{proof}
Before moving on to applications to \'etale groupoids, we collect the main results in the last two sections which characterize the algebraic covering property.

\begin{thm}
    Let $\Gamma$ be a countable group and $\mathcal{X}$ a closed conjugation invariant collection of subgroups. The following are equivalent.
    \begin{enumerate}
    \item  $\mathrm{T}(\Gamma)$ is algebraically covered by $\mathrm{T}(\Gamma)/\mathcal{X}_{\mathrm{f},\mathrm{min}}$.
    \item $\Gamma$ is algebraically covered by $\Gamma/\mathcal{X}_{\mathrm{f}}$.
    \item $\sigma_{\Gamma}\prec\sigma_{\Gamma/\mathcal{X}}$.
    \item $\lambda_{\Gamma}\prec_{q}\lambda_{\Gamma/\mathcal{X}}$.
    \item $i: C^{*}(\Gamma)\to C^{*}(\Gamma/\mathcal{X})$ admits a weak expectation.
    \item $\pi_{\Gamma}\sim \pi_{\Gamma/\mathcal{X}}$ (assuming $\Gamma$ satisfies Kirchberg's Factorization Property).
    \item $\lambda_{\Gamma}\sim\lambda_{\Gamma/\mathcal{X}}$ (assuming $\Gamma$ is amenable).
    \end{enumerate}
\end{thm}

\section{Characterization of Vanishing Singular Ideal in \'Etale Groupoids}
Let $G$ be an \'etale groupoid. Here, we will always assume $G$ is locally compact with Hausdorff unit space $G^{0}$. Let $\mathcal{C}_{c}(G) = \text{span}_{\mathbb{C}}\{C_{c}(U):U\subseteq G\text{ an open bisection}\}$, where we regard $f\in C_{c}(U)$ as a function on $G$ by setting $f|_{G\setminus U} = 0$. We equip $\mathcal{C}_{c}(G)$ with the usual involution and convolution product which turns it into a *-algebra and let $C^{*}(G)$ and $C^{*}_{r}(G)$ denote the completions of $\mathcal{C}_{c}(G)$ in the universal and reduced norms, respectively. Recall from \cite[Section~4]{BGHL25} the \emph{singular ideal} $J\trianglelefteq C^{*}_{r}(G)$ consists of the functions in $C^{*}_{r}(G)$ which vanish on a dense set. For more background, see \cite{BGHL25} and \cite{H25}.

In \cite[Theorem~5.5]{H25}, the \emph{isotropy fibres} $J_{x} = \eta_{x}(J)$, $x\in G^{0},$ of the singular ideal are calculated, where $\eta_{x}:C_{r}^{*}(G)\to C^{*}_{r(x)}(G^x_x)$ is the c.p.c map extending restriction to the isotropy group $G^{x}_{x}$, with co-domain equipped with the quotient $C^{*}$-norm as in \cite[Theorem~1.8]{CN24}. Specifically, it is shown for \'etale groupoids covered by countably many bisections (e.g. second countable),
\begin{equation*}
    \eta_{x}(J) = \ker\big(i:C_{r(x)}^{*}(G^{x}_{x})\to C^{*}_{r(\mathcal{X})}(G^{x}_{x}/\mathcal{X})\big),
\end{equation*}
where $\mathcal{X} = \mathcal{X}(x)$ are the subgroups of $G^{x}_{x}$ that are limits of \emph{Hausdorff units} $C\subseteq G^{0}$ in the \emph{Fell topology} on the set of closed subsets $\mathfrak{C}(G)$ of $G$. The groups in $\mathcal{X}(x)$ are called the \emph{essential subgroups at $x$}. Recall that the Fell topology \cite{F62II} has basic open sets
\begin{equation}
\label{eqn:fell_topology}
    \mathcal{U}(U_{i}, K) = \{Y\in\mathfrak{C}(G): Y\cap U_{i}\neq\emptyset\text{ }\forall i\leq n\text{ and } Y\cap K =\emptyset\},
\end{equation}
where $(U_{i})_{i\leq n}\subseteq G$ are open sets $K\subseteq G$ is compact.

It is shown in \cite[Proposition~5.4]{H25} that $\mathcal{X}(x)$ is closed in $\text{Sub}(G^{x}_{x})$ and conjugation-invariant. Consequently, we can apply our results from our previous sections to characterize when $J_{x} = 0$ and therefore when $J = 0$ ($J_{x} = 0$ for all $x\in G^{0}$).
\vspace{-0.75\parskip}
\subsection{Characterization of Vanishing Singular Ideal}
\label{ss:char_van_sing_ideal}
First, we characterize when a finite set $F\subseteq G$ arises from a subgroup in $\mathcal{X}_{\mathrm{f}}(x)$.

We say a finite set $F = \{g_{1},...,g_{n}\}$ is \emph{persistent} if for all open neighbourhoods $U_{i}$ of $g_{i}$ and compact sets $K$ disjoint from $F$, we have $F\subseteq \overline{\text{int}\big(\bigcap_{i} U_{i}\setminus K\big)}$.

\begin{prp}
\label{prp:persistent_char}
    Let $G$ be an \'etale groupoid covered by countably many bisections and $F = \{g_{1},\dots g_{n}\}\subseteq G$. Then, the following are equivalent.
    \begin{enumerate}
        \item $F$ is persistent.
        \vspace{0.25\baselineskip}
        \item $s(g_{i}) = s(g_{j}) =:x$ for all $i,j\leq n$ and there exists (equivalently for any) open bisections $U_{i}$ of $g_{i}$ with the property $x\in \overline{\mathrm{int}\big(s(\bigcap_{i} U_{i}\setminus K)\big)}$  every compact set $K$ disjoint from $F$. 
        \vspace{0.25\baselineskip}
        \item $F = g X$, for some $X\in\mathcal{X}_{\mathrm{f}}(x)$, $g\in G^{y}_{x}$, and $x,y\in G^{0}$.
    \end{enumerate}
\end{prp}
\begin{proofof} \bm{$(1)$$\implies$$(2)$}: Since $G^{0}$ is Hausdorff and $s:G\to G^{0}$ is continuous, there is $x\in G^{0}$ such that $s(g_{i}) = x$ for all $i\leq n$; for if not, then there are neighbourhoods $V_{i}$, $V_{j}$ for some $g_{i}, g_{j}\in F$ such that $s(V_{i})\cap s(V_{j}) = \emptyset$, hence $V_{i}\cap V_{j}= \emptyset$, contradicting the hypothesis. Let $U_{i}$ be any open bisections for $g_{i}$.  Since $F$ is persistent and $s$ is a continuous open map, $\{x\} = s(F)\subseteq s\big(\overline{\text{int}\big(\bigcap_{i} U_{i}\setminus K\big)}\big)\subseteq \overline{\mathrm{int}\big(s(\bigcap_{i} U_{i}\setminus K)\big)}$ for every compact set $K$ disjoint from $F$. This proves the \enquote{for any} version of $(2)$.\qed

\noindent
\textbf{Proof of }\bm{$(2)$$\implies$$(3)$}: Assume the \enquote{there exists} version of $(2)$. Denote by $\mathcal{K}$ the collection of finite sets in $s^{-1}(x)$ disjoint from $F$ and let $Z\in\mathcal{K}$. Since $G$ is locally compact and locally Hausdorff, for every $h\in Z$ we can choose an open bisection $U_{h}$ of $h$ contained in a compact $K_{h}$ disjoint from $F$. Set $U = \bigcup_{h}U_{h}$ and $K = \bigcup_{h}K_{h}$.  $U\subseteq K$ and $K$ is disjoint from $F$, so the hypothesis implies $x\in \overline{\mathrm{int}\big(s(\bigcap_{i} U_{i}\setminus U)\big).}$ Since $C$ is dense (\cite[Section~2.3]{H25}) when $G$ is covered by countably many bisections, $C\cap \mathrm{int}\big(s(\bigcap_{i} U_{i}\setminus U)\big)$ is dense in $\mathrm{int}\big(s(\bigcap_{i} U_{i}\setminus U)\big)$, and therefore there is a net $(c_{\alpha})\subseteq C\cap \mathrm{int}\big(s(\bigcap_{i} U_{i}\setminus U)\big)$ such that $c_{\alpha}\to x$. Let $g_{\alpha}\in \bigcap_{i} U_{i}\setminus U$ be such that $s(g_{\alpha}) = c_{\alpha}$. Since the $U_{i}$ are bisections, $g_{\alpha}\to g_{i}$ for all $i\leq n$. Compactness of the Fell topology then implies there is a subnet $(\{g_{\beta}\})$ converging to a closed subset $Y_{Z}$ containing $F$ (since $G$ is locally Hausdorff, the singleton sets $\{g_{\beta}\}$ are closed). On the other hand, $Y_{Z}\cap Z = \emptyset$; for if not, say, $h\in Y_{Z}\cap Z$, then $g_{\beta}\in U_{h}$ eventually, contradicting $g_{\beta}\in \bigcap_{i} U_{i}\setminus U$. Since $(g_{\beta})\subseteq G|_{C}$, \cite[Section~2.3]{H25} shows $Y_{Z} = gX_{Z}$ for $g = g_{1}$ and  some $X_{Z}\in\mathcal{X}(x)$.

Now, order $\mathcal{K}$ by inclusion, so that $(X_{Z})$, $Z\in\mathcal{K}$, is a net in $\mathcal{X}(x)$ with $g^{\scriptscriptstyle-1}F\subseteq X_{Z}$ for every $Z\in \mathcal{K}$. By compactness of $\mathcal{X}(x)$ in $\text{Sub}(G^{x}_{x})$ \cite[Proposition~5.4]{H25}, there is a subnet $(X_{z})$ converging  to $X\in \mathcal{X}(x)$  with $F\subseteq Y:= gX\subseteq s^{-1}(x)$. By construction, for every $Z\subseteq s^{-1}(x)$ disjoint from $F$, $Y_{z}\cap Z = \emptyset$ eventually, and hence $Y\cap Z = \emptyset$, proving $F = Y = gX$ and $X\in\mathcal{X}_{\mathrm{f}}(x)$.\qed

\noindent
\textbf{Proof of }\bm{$(3)$$\implies$$(1)$}: Suppose $F = gX$ for some $X\in\mathcal{X}_{\mathrm{f}}(x)$. Then, there is a net $(g_{\alpha})\subseteq G$ such that $s(g_{\alpha})\in C$ and $\{g_{\alpha}\}\to gX$ in the Fell topology. Therefore, for any open neighbourhoods $U_{i}$  for $g_{i}$ and compact set $K$ disjoint from $F$, we have $\{g_{\alpha}\}\in \mathcal{U}(U_{i}, K)$ eventually. Equivalently, $g_{\alpha}\in \bigcap_{i}U_{i}\setminus K$ eventually. Since $s(g_{\alpha})\in C$ and the map $g\in G\to \{g\}\in\mathfrak{C}(G)$ is continuous on $G|_{C}$ (see \cite[Section~2.3]{H25}), there is an open neighborhood $V_{\alpha}$ of $g_{\alpha}$ such that $\{\tilde{g}_{\alpha}\}\in \mathcal{U}(U_{i}, K)$ for all $\tilde{g}_{\alpha}\in V_{\alpha}$, and hence $V_{\alpha}\subseteq \bigcap_{i}U_{i}\setminus K$, proving $g_{\alpha}\in \text{int}\big(\bigcap_{i} U_{i}\setminus K\big)$. Since every $h\in F= gX$ is a limit point of $(g_{\alpha})$, we have $F\subseteq \overline{\text{int}\big(\bigcap_{i} U_{i}\setminus K\big)}$. Therefore, $F$ is persistent.
\end{proofof}

\begin{cor}
\label{cor:alg_cov_per_char}
    Let $G$ be an \'etale groupoid covered by countably many bisections. The following are equivalent.

\begin{enumerate}
    \item $G$ is algebraically covered by its persistent sets.
    \item $G$ is algebraically covered by its \emph{minimal} persistent sets (with respect to containment).
    \item For every $x\in G^{0}$, $G^{x}_{x}$ is algebraically covered by $G^{x}_{x}/\mathcal{X}_{\mathrm{f}}(x).$
    \item For every $x\in G^{0}$, $\mathrm{T}(G^{x}_{x})$ is algebraically covered by $\mathrm{T}(G^{x}_{x})/\mathcal{X}_{\mathrm{f},\mathrm{min}}(x)$.
\end{enumerate}
\end{cor}
\begin{proof}
    Follows immediately from Proposition \ref{prp:persistent_char} and Theorem \ref{thm:main_thm} [$(2)$$\iff$$(3)$].
\end{proof}
Now, we provide our characterization of when $J = 0$. One direction is unconditional, so we prefer to break up the statement.
\begin{prp}
\label{prp:alg_cover_implies_J_zero}
     Let $G$ be an \'etale groupoid. If $G$ is algebraically covered by its persistent sets, then $J = 0$. 
\end{prp}
\begin{proof}
    We prove the contrapositive. First assume $G$ is covered by countably many bisections. If $J\neq0$, \cite[Corollary~5.9]{H25} implies $\lambda_{G^{x}_{x}}$ is not weakly contained in $\lambda_{G^{x}_{x}/\mathcal{X}(x)}$ for some $x\in D_{0}$, and therefore $G^{x}_{x}$ is not algebraically covered by $G^{x}_{x}/\mathcal{X}_{\mathrm{f}}(x)$ by the contrapositive of Theorem \ref{thm:main_thm}[$(1)$$\implies$$(2)$]. Hence, $G$ is not algebraically covered by persistent sets by Corollary \ref{cor:alg_cov_per_char}.

     In general, we can always write $G$ as a union of a net of open subgroupoids $G_{\lambda}$, ordered by inclusion, that are covered by countably many bisections. Then, $C^{*}_{r}(G)$ is the inductive limit of $C^{*}_{r}(G_{\lambda})$. Since $J = J_{G}$ satisfies $J_{G}\cap C^{*}_{r}(G_{\lambda}) = J_{G_{\lambda}}$, it is the inductive limit of $J_{G_{\lambda}}$, and therefore $J = 0$ if and only if $J_{G_{\lambda}} = 0$. If $F\subseteq G$ is persistent, then $F\cap G_{\lambda}$ is persistent relative to $G_{\lambda}$. Hence, $G$ is algebraically covered by its persistent sets if and only if every $G_{\lambda}$ is algebraically covered by its persistent sets. Now, the proof in the case of countable covering by bisections implies the proposition.
\end{proof}
Now for the converse.
\begin{prp}
    Let $G$ be an \'etale groupoid. If there is $x\in G^{0}$ such that $G^{x}_{x}$ is not algebraically covered by its persistent sets and either
    \begin{enumerate}
    \vspace{-4pt}
        \item $G^{x}_{x}$ satisfies Kirchberg's Factorization Property and $\|\cdot\|_{r(x)} = \|\cdot\|_{\mathrm{max}}$, or
        \vspace{3pt}
        \item $G$ is covered by countably many bisections and the group $N$ generated by $\Lambda\in \mathcal{X}_{\mathrm{l.f}}(x)$ is amenable,
    \vspace{-3pt}
    \end{enumerate}
    then $J\neq 0$.
\end{prp}
\begin{proof}
First, assume $(1)$ and write $G$ as a union of a net of open subgroupoids $G_{\lambda}$ covered by countably many bisections, ordered by inclusion. By \cite[Equation~1.5]{CN24}, it is easy to see the hypothesis $(1)$ on the exotic norm holds if and only if it holds for all $G_{\lambda}$. Then, as in the proof of Proposition \ref{prp:alg_cover_implies_J_zero}, the proof reduces to the case where $G$ is covered by countably many bisections.

Assuming this, $\|\cdot\|_{r(x)} = \|\cdot\|_{\max}$ implies, by \cite[Theorem~5.5]{H25}, $\eta_{x}(J) = \ker\big(C^{*}(G^{x}_{x})\to C_{r(\mathcal{X})}^{*}(G^{x}_{x}/\mathcal{X})\big)$. So, if $G^{x}_{x}$ is not algebraically covered by $\mathcal{X}_{\mathrm{f}}(x)$, then Corollary \ref{cor:KFP_alg_cover_char} implies $\eta_{x}(J)\neq 0$.

Now, suppose $(2)$ and $G^{x}_{x}$ is not algebraically covered by $\mathcal{X}_{\mathrm{f}}(x)$. Then, Corollary \ref{cor:amen_l.f._alg_char} implies $\lambda_{G^{x}_{x}}$ is not weakly contained in $\pi_{G^{x}_{x}/\mathcal{X}(x)}$. Since $\|\cdot\|_{r}\leq \|\cdot\|_{r(x)}$ (\cite[Section~1.3]{CN24}), it follows from $\eta_{x}(J) = \ker\big(C_{r(x)}^{*}(G^{x}_{x})\to C_{r(\mathcal{X})}^{*}(G^{x}_{x}/\mathcal{X})\big)$ \cite[Theorem~5.5]{H25} that $\eta_{x}(J)\neq 0$.
\end{proof}
We state a few special cases of the above propositions for convenience.
\begin{thm}
\label{thm:KFP_iso_J_char}
    Let $G$ be an \'etale groupoid with isotropy groups satisfying Kirchberg's Factorization Property and the exotic norm $\|\cdot\|_{r(x)} = \|\cdot\|_{\max}$ on $\mathbb{C}[G^{x}_{x}]$, for all $x\in D_{0}$. Then, $J = 0$ if and only if $G$ is algebraically covered by persistent sets
\end{thm}
\vspace{-4pt}
Recall that $G$ satisfies the \emph{Weak Containment Property} (WCP) if the projection $C^{*}(G)\to C^{*}_{r}(G)$ is an isomorphism. The WCP is strictly weaker than amenability, as the examples in \cite{W15} show. 
\begin{cor}
\label{cor:WCP_J_zero_char}
    Let $G$ be an \'etale groupoid with the WCP and isotropy groups satisfying Kirchberg's Factorization Property. Then, $J = 0$ if and only if $G$ is algebraically covered by persistent sets. 
\end{cor}
\begin{proof}
    By \cite[Lemma~1.3]{CN24}, the full norms are the exotic norms on the isotropy fibres of $C^{*}(G)$. The corollary is then immediate from Theorem \ref{thm:KFP_iso_J_char}.
\end{proof}

\begin{thm}
\label{thm:amen_l.f._iso_J_char}
    Let $G$ be an \'etale groupoid covered by countably many bisections such that $\langle \mathcal{X}_{\mathrm{l.f}}(x)\rangle $ is amenable or $\mathcal{X}_{\mathrm{l.f}}(x)=\emptyset$, for all $x\in D_{0}$. Then, $J = 0$ if and only if $G$ is algebraically covered by its persistent sets.
\end{thm}

\begin{rmk}
    Note the conclusion of Theorem \ref{thm:amen_l.f._iso_J_char} holds for \'etale groupoids not covered by countably many bisections if you instead assume the locally finite essential subgroups in every such countably covered open subgroupoid generate amenable groups.
\end{rmk}

\begin{rmk}
    A characterization of when  $J\cap\mathcal{C}_{c}(G) = \{0\}$ was first obtained in \cite[Theorem~4.2]{BGHL25}. \cite[Theorem~5.20]{H25} shows, using the language of this paper, that $J\cap\mathcal{C}_{c}(G) = \{0\}$ if and only if $G$ can be algebraically covered by the cosets of essential subgroups, not restricting to the finite ones.
\end{rmk}

\section{Characterization of Simplicity of Nekrashevych Algebras}
\label{s:Nek}
 In this section, we specialize Theorem \ref{thm:KFP_iso_J_char} to obtain a complete characterization of when a Nekrashevych algebra is a Kirchberg algebra (separable, nuclear, simple, purely infinite) in terms of the self-similar structure. We also obtain a characterization of simplicity for a large class of Nekrashevych beyond the nuclear setting. First, we introduce some background on these algebras and their groupoid models. After obtaining the characterization, we apply it to determine when the algebra of a mother group, introduced in \cite{BKN10}, is simple.
\vspace{-3pt}
\subsection{Nekrashevych Groupoid and Algebra}

Recall from \cite{N05} that a \emph{self-similar group} $(\Gamma, X)$ is a countable group $\Gamma$ and an action $\Gamma\curvearrowright X$ on a finite set, together with a cocycle $\Gamma\times X\to \Gamma$, $(\gamma,v)\mapsto \gamma|_{v}$, such that the induced action on finite words $X^{*} = \bigsqcup X^{n}$ in $X$ given iteratively by
\begin{equation*}
    \gamma(vw) := \gamma(v)\gamma|_{v}(w),\text{ }\gamma\in \Gamma,\text{ }v\in X,\text{ }w\in X^{*}
\end{equation*}
is faithful. Note that $\gamma|_{vw}:= (\gamma|_{v})|_{w}$ iteratively defines a cocycle $\Gamma\times X^{*}\to \Gamma$ for this action, called \emph{restriction}. We denote by $X^{\omega}$ the boundary of $X^{*}$, which is realized as the right infinite words in $X$ equipped with topology generated by the basis $wX^{\omega}$, $w\in X^{*}$. Since $\Gamma\curvearrowright X^{*}$ is word length preserving, the action extends continuously to $X^{*}\cup X^{\omega}$.

Let $\mathcal{S}_{\:\!\Gamma,\:\! X} = \{\mathfrak{s}= v\gamma w^{*}:\gamma\in\Gamma, v,w\in X^{*}\}$, which is an inverse semigroup when realized as the partial homeomorphisms of $X^{\omega}$, given by  
\begin{equation*}
    \mathfrak{s} = v\gamma w^{*}:wX^{\omega}\to vX^{\omega},\text{ } wx\mapsto v\gamma(x),\text{ }x\in X^{\omega}.
\end{equation*}
We write $\text{Dom}(\mathfrak{s}) = wX^{\omega}$ and $\text{Ran}(\mathfrak{s}) = vX^{\omega}$. The \emph{Nekrashevych groupoid} $\mathcal{G}_{\:\!\Gamma,\:\! X}$ is the germ groupoid of the action $\mathcal{S}_{\:\!\Gamma,\:\! X}\curvearrowright X^{\omega}$. Concretely, it is given by the germ equivalence classes
\begin{equation*}
    \mathcal{G}_{\:\!\Gamma,\:\! X} = \{[\mathfrak{s}, x]: (\mathfrak{s}, x)\in  \mathcal{S}_{\:\!\Gamma,\:\! X}\times\mathrm{Dom}(\mathfrak{s})\},
\end{equation*}
where $(\mathfrak{s},x)\sim (\mathfrak{t},y)$ if and only if $x = y$ and $\mathfrak{s}(\tilde{x}) = \mathfrak{t}(\tilde{x})$ for all $\tilde{x}$ in an open neighbourhood $U\subseteq \mathrm{Dom}(s)\cap \mathrm{Dom}(t)$ of $x$. The groupoid operations are
\begin{equation*}
    [\mathfrak{s},x][\mathfrak{t},y] = [\mathfrak{s}\mathfrak{t},y]\text{ whenever }x = \mathfrak{t}(y),\text{ and } [\mathfrak{s},x]^{\scriptscriptstyle-1} = [\mathfrak{s}^{*}, \mathfrak{s}(x)],
\end{equation*}
where $\mathfrak{s}^{*} = w\gamma^{\scriptscriptstyle-1}v^{*}$ if $\mathfrak{s} = v\gamma w^{*}$. The basic open sets of the topology are provided by
\begin{equation*}
    \mathcal{Z}(\mathfrak{s}) = \{[\mathfrak{s},x]:x\in \mathrm{Dom}(\mathfrak{s})\},\text{ }\mathfrak{s}\in S_{\:\!\Gamma,\:\! X}.
\end{equation*}
By \cite[Theorem~5.1]{N09}, the \emph{Nekrashevych algebra} $\mathcal{O}_{\:\!\Gamma,\:\! X}$ is *-isomorphic to $C^{*}(\mathcal{G}_{\:\!\Gamma,\:\! X})$. 
\subsection{Gauge action}
There is a continuous groupoid homomorphism $c\!:\!\mathcal{G}_{\:\!\Gamma,\:\! X}\to\mathbb{Z}$ given by $[v\gamma w^{*},x]\to |v|-|w|$, where $|\cdot|$ denotes word length. It induces a circle action $\alpha:\mathbb{T}\curvearrowright \mathcal{C}_{c}(\mathcal{G}_{\:\!\Gamma,\:\! X})$ by *-isomorphisms defined as
\begin{equation}
\label{eqn:gauge}
    \alpha_{z}(f)(g) = z^{c(g)}f(g),\text{ }z\in \mathbb{T},\text{ }f\in\mathcal{C}_{c}(\mathcal{G}_{\:\!\Gamma,\:\! X}),\text{ }g\in \mathcal{G}_{\:\!\Gamma,\:\! X}.
\end{equation}
Moreover, $z\mapsto \alpha_{z}(f)$ is continuous in the $I$-norm, for every $f\in\mathcal{C}_{c}(\mathcal{G}_{\:\!\Gamma,\:\! X})$. Therefore, $\alpha$ extends to a norm-strongly continuous action of $C^{*}(\mathcal{G}_{\:\!\Gamma,\:\! X})$, the \emph{gauge action}. It descends to a norm-strongly continuous action of $C^{*}_{r}(\mathcal{G}_{\:\!\Gamma,\:\! X})$ because it is implemented by the unitaries on $\ell^{2}$-functions  $\psi\in \ell^{2}\big((\mathcal{G}_{\:\!\Gamma,\:\! X})_{x}\big)$, for every $x\in X^{\omega}$, defined by the same formula as in \ref{eqn:gauge}.

Recall if $\alpha:\mathbb{T}\curvearrowright A$ is a strongly continuous action on a $C^{*}$-algebra $A$ by $*$-isomorphisms, then there is a conditional expectation $\mathbb{E}_{\alpha}:A\to A^{\alpha}$, where $A^{\alpha} = \{a\in A: \alpha_{z}(a) = a,\text{ }\forall z\in\mathbb{T}\}$, \emph{the fixed point algebra}, defined as 
\begin{equation}
\label{eqn:integral_eqn}
    \mathbb{E}_{\alpha}(a)= \int_{\mathbb{T}}\alpha_{z}(a)dz, \text{ }a\in A.
\end{equation}
It is faithful; for if $a$ is positive and $\omega$ is a state on $A$, $\omega\circ E_{\alpha}(a) = \int_{\mathbb{T}}\omega(\alpha_{z}(a))dz = 0$ implies, by continuity and positivity of $z\mapsto \omega(\alpha_{z}(a))$, that $\omega(\alpha_{z}(a)) = 0$ for all $z\in\mathbb{T}$.

In our case, note that $\mathcal{G}_{\:\!\Gamma,\:\! X}$ has a basis $\mathcal{U}$ of open bisections which are constant on $c$, and any $f\in C_{c}(U)$, $U\in\mathcal{U}$ satisfies $\mathbb{E}_{\alpha}(f) = f\cdot \int_{\mathbb{T}}z^{c(U)}dz$. Therefore, denoting $\ker(c) = \mathcal{D}_{\:\!\Gamma,\:\! X}$, we have $\mathbb{E}_{\alpha}(f) = f|_{\mathcal{D}_{\:\!\Gamma,\:\! X}}$ for all $f\in \mathcal{C}_{c}(\mathcal{G}_{\:\!\Gamma,\:\! X})$. Hence, $C_{r}^{*}(\mathcal{G}_{\:\!\Gamma,\:\! X})^{\alpha} = C^{*}_{r}(\mathcal{D}_{\:\!\Gamma,\:\! X})$ and  $C^{*}(\mathcal{G}_{\:\!\Gamma,\:\! X})^{\alpha} = C^{*}(\mathcal{D}_{\:\!\Gamma,\:\! X})$. We will use the fact that the clopen subgroupoid $\mathcal{D}_{\:\!\Gamma,\:\! X}$ is the increasing union of open subgroupoids
\begin{equation*}
    \mathcal{D}_{\:\!\Gamma,\:\! X}(n) = \{[v\gamma w^{*},x]: \gamma\in\Gamma, v,w\in X^{n},\text{ }x\in wX^{\omega}\}, \text{ }n\in\mathbb{N}.
\end{equation*}
Finally, we will denote the germ groupoid of $\Gamma\curvearrowright X^{\omega}$ by $\mathcal{J}_{\:\!\Gamma,\:\! X}$.

\subsection{Characterization of Simplicity of Nekrashevych Algebras}
\label{ss:Nek}
As shown in \cite{N09}, $\mathcal{G}_{\:\!\Gamma,\:\! X}$ is a minimal and effective groupoid, so \cite[Theorem~4.10]{CEPSS19} implies $C^{*}_{r}(\mathcal{G}_{\:\!\Gamma,\:\! X})$ is simple if and only the singular ideal $J_{\mathcal{G}} = 0$. Since $\mathcal{O}_{\:\!\Gamma,\:\! X}$ is modeled on the full groupoid C*-algebra, to characterize its simplicity we must characterize when $J_{\mathcal{G}} = 0$ and $C^{*}(\mathcal{G}_{\:\!\Gamma,\:\! X})\to C^{*}_{r}(\mathcal{G}_{\:\!\Gamma,\:\! X})$ is an isomorphism.

We will show that gauge-invariant ideals of $C^{*}(\mathcal{G}_{\:\!\Gamma,\:\! X})$ satisfy the intersection property with respect to $C^{*}(\mathcal{J}_{\:\!\Gamma,\:\! X})\subseteq C^{*}(\mathcal{G}_{\:\!\Gamma,\:\! X})$, which will reduce the above problem to $\mathcal{J}_{{\:\!\Gamma,\:\! X}}$ (the fact that this is an inclusion follows from the appendix).

We need the following well-known result about gauge-invariant ideals.
\begin{lem}
\label{lem:gauge_exp}
    If $\alpha:\mathbb{T}\curvearrowright A$ is a strongly continuous action on a $C^{*}$-algebra $A$ by $*$-isomorphisms and $I\trianglelefteq A$ is an $\alpha$-invariant ideal, then $\mathbb{E}_{\alpha}(I) = I\cap A^{\alpha}$.
\end{lem}
\begin{proof}
    For $a\in A$, $\mathbb{E}_{\alpha}(a)$ is the norm limit of finite linear combinations of $\alpha_{z}(a)$, $z\in\mathbb{T}$. Norm closure of $I$ and $\alpha$-invariance of $I$ then implies $\mathbb{E}_{\alpha}(I)\subseteq I\cap A^{\alpha}$. The reverse inclusion is immediate.
\end{proof}
\vspace{-2\parskip}
Now, we show the intersection property.
\begin{prp}
\label{prp:int_prop}
     Let $(\Gamma, X)$ be a self-similar group. If $I$ is a non-zero gauge-invariant ideal in the full or reduced groupoid C*-algebra $C^{*}_{u}(\mathcal{G}_{\:\!\Gamma,\:\! X})$, then $I\cap C_{u}^{*}(\mathcal{J}_{\:\!\Gamma,\:\! X})\neq \{0\}.$
\end{prp}
\begin{proof}
We will prove the proposition in the full norm case. The proof is the same in the reduced case. Since $\mathbb{E}_{\alpha}$ is faithful, Lemma \ref{lem:gauge_exp} implies $I\cap C^{*}(\mathcal{D}_{\:\!\Gamma,\:\! X}) = C^{*}(\mathcal{G}_{\:\!\Gamma,\:\! X})^{\alpha} = \mathbb{E}_{\alpha}(I)\neq \{0\}$. For each $n\in\mathbb{N}$, Lemma \ref{lem:wep_op} implies $C^{*}(\mathcal{D}_{\:\!\Gamma,\:\! X}(n))\subseteq C^{*}(\mathcal{D}_{\:\!\Gamma,\:\! X}(n+1)) $ and hence $C^{*}(\mathcal{D}_{\:\!\Gamma,\:\! X}) = \overline{\bigcup_{n}C^{*}(\mathcal{D}_{\:\!\Gamma,\:\! X}(n))}$. Therefore, \cite[Lemma~III.4.1]{D96} implies $0\neq I\cap C^{*}(\mathcal{D}_{\:\!\Gamma,\:\! X}(m))$ for some $m\in\mathbb{N}$. We have $\mathbbm{1}_{X^{\omega}} = \sum_{v\in X^{m}}\mathbbm{1}_{\mathcal{Z}(vv^{*})}$, so if $a\in I\cap C^{*}(\mathcal{D}_{\:\!\Gamma,\:\! X}(m))\setminus \{0\}$ there are $v,w\in X^{m}$ such that $\mathbbm{1}_{\mathcal{Z}(vv^{*})}a\mathbbm{1}_{\mathcal{Z}(ww^{*})}\neq 0$ and therefore $0\neq \mathbbm{1}_{\mathcal{Z}(v^{*})}a\mathbbm{1}_{\mathcal{Z}(w)}\in I\cap C^{*}(\mathcal{J}_{\:\!\Gamma,\:\! X})$.
\end{proof}

\begin{cor}
\label{cor:G_WCP_iff_J_WCP}
    Let $(\Gamma, X)$ be a self-similar group. Then,  $\mathcal{G}_{\:\!\Gamma,\:\! X}$ satisfies the WCP if and only if $\mathcal{J}_{\:\!\Gamma,\:\! X}$ satisfies the WCP.
\end{cor}
\begin{proof}
    Since $\alpha:\mathbb{T}\curvearrowright C^{*}(\mathcal{G}_{\:\!\Gamma,\:\! X})$ passes down to $C_{r}^{*}(\mathcal{G}_{\:\!\Gamma,\:\! X})$, $I = \ker\big(C^{*}(\mathcal{G}_{\:\!\Gamma,\:\! X})\to C_{r}^{*}(\mathcal{G}_{\:\!\Gamma,\:\! X})\big)$ is gauge-invariant. Proposition \ref{prp:int_prop} then implies $\mathcal{G}_{\:\!\Gamma,\:\! X}$ satisfies the WCP if and only if $I\cap C^{*}(\mathcal{J}_{\:\!\Gamma,\:\! X})\neq \{0\}$. From the commutative diagram
    $$
\begin{tikzcd}
{C^{*}(\mathcal{J}_{\:\!\Gamma,\:\! X})} \arrow[r, hook] \arrow[d] & {C^{*}(\mathcal{G}_{\:\!\Gamma,\:\! X})} \arrow[d] \\
{C^{*}_{r}(\mathcal{J}_{\:\!\Gamma,\:\! X})} \arrow[r, hook]       & {C_{r}^{*}(\mathcal{G}_{\:\!\Gamma,\:\! X})}      
\end{tikzcd}$$
we have $I\cap C^{*}(\mathcal{J}_{\:\!\Gamma,\:\! X}) = \ker\big(C^{*}(\mathcal{J}_{\:\!\Gamma,\:\! X})\to C_{r}^{*}(\mathcal{J}_{\:\!\Gamma,\:\! X})\big)$, proving the proposition.
\end{proof}

\begin{rmk}
    It is shown in \cite[Theorem~2.18]{MS25} that $\mathcal{G}_{\:\!\Gamma,\:\! X}$ is amenable if and only if $\mathcal{J}_{\:\!\Gamma,\:\! X}$ is amenable.\qed
\end{rmk}
\vspace{-5pt}
\begin{cor}
\label{cor:G_J_zero_iff_J_J_zero}
    Let $(\Gamma, X)$ be a self-similar group. Then, the singular ideal $J_{\mathcal{G}}\trianglelefteq C^{*}_{r}(\mathcal{G}_{\:\!\Gamma,\:\! X})$ is zero if and only if the singular ideal $J_{\mathcal{J}}\trianglelefteq C^{*}_{r}(\mathcal{J}_{\:\!\Gamma,\:\! X})$ is zero.
\end{cor}
\begin{proof}
     Since $\alpha_{z}(f) = z^{c}\cdot f$, where $\cdot$ is pointwise multiplication, if $f\in C^{*}_{r}(\mathcal{G}_{\:\!\Gamma,\:\! X})$ vanishes on a dense set, then so does $\alpha_{z}(f)$. Therefore $J_{\mathcal{G}}$ is $\alpha$-invariant, so that $J_{\mathcal{G}} = 0$ if and only if $J_{\mathcal{G}}\cap C^{*}_{r}(\mathcal{J}_{\:\!\Gamma,\:\! X}) = \{0\}$. Since $J_{\mathcal{G}}\cap C^{*}_{r}(\mathcal{J}_{\:\!\Gamma,\:\! X}) = J_{\mathcal{J}}$, the proposition follows.
\end{proof}

We now investigate persistent sets in the germ groupoid $\mathcal{J}_{\:\!\Gamma,\:\! X}$ with the aim to characterize when $J_{\mathcal{J}} = 0$. Say a finite set $\{\gamma_{1},...,\gamma_{m}\}\subseteq \Gamma$ is \emph{regular at }$x\in X^{\omega}$ if there is a sequence $(v_{n})\subseteq X^{*}$ converging to $x$ such that
\begin{enumerate}
    \item $\gamma_{i}(v_{n}) = \gamma_{j}(v_{n}) =: w_{n}$ and $\gamma_{i}|_{v_{n}} = \gamma_{j}|_{v_{n}}$ for all $i,j\leq m$, $n\in\mathbb{N}$, and
    \vspace{0.25\baselineskip}
    \item if $\gamma\in\Gamma$ satisfies $\gamma(v_{n}) = w_{n}$ infinitely often, then $\gamma|_{x_{1,k}}  = \gamma_{i}|_{x_{1,k}}$ for some $i\leq m$, $k\in\mathbb{N}$,
\end{enumerate}
where $x_{1,k} = x_{1}\dots x_{k}$. Equivalently, $\gamma\sim_{x}\gamma_{i}$ (germ equivalence at $x$). We will call $(v_{n})$ an $x$-\emph{regular sequence} for $\{\gamma_{1},\dots, \gamma_{m}\}$. 

We can correspond regular sets with persistent sets in $\mathcal{J}_{\:\!\Gamma,\:\! X}$.
\begin{prp}
\label{prp:reg_iff_per}
    Let $(\Gamma, X)$ be a self-similar group. Then, $\{\gamma_{1},\dots, \gamma_{m}\}\subseteq \Gamma$ is regular at $x\in X^{\omega}$ if and only if $\{[\gamma_{1}, x],\dots, [\gamma_{m}, x]\}\subseteq \mathcal{J}_{\:\!\Gamma,\:\! X}$ is persistent.
\end{prp}
\begin{proof}
Let $(v_{n})$ be an $x$-regular sequence for $\{\gamma_{1},\dots, \gamma_{m}\}$ and $x_{n}\in \mathcal{Z}(v_{n}v^{*}_{n})$ a sequence of Hausdorff units converging to $x$. Choose a subsequence  $(x_{n_{k}})$ such that  $(\{[\gamma_{1}, x_{n_{k}}]\})$ converges in the Fell topology to a set $F$. Property $(1)$ for $(v_{n})$ implies $\gamma_{i}\sim_{x_{n_{k}}}\gamma_{j}$ for all $i,j\leq m$ and $k\in\mathbb{N}$, hence $\{[\gamma_{1},x],\dots,[\gamma_{m}, x]\}\subseteq F$. To prove the reverse inclusion, suppose $[\gamma,x]\in F.$ Therefore, $[\gamma, x_{n_{k}}] = [\gamma_{1}, x_{n_{k}}]$ eventually, so that $\gamma(v_{n}) = w_{n}$ infinitely often. By property $(2)$ for $(v_{n})$, $[\gamma,x]\in \{[\gamma_{1},x],\dots,[\gamma_{m}, x]\},$ proving the reverse containment. Proposition \ref{prp:persistent_char} [$(3)$$\implies$$(1)$] then implies $F$ is persistent.

We prove the converse. Suppose $F = \{[\gamma_{1},x],\dots,[\gamma_{m}, x]\}$ is persistent. Let $K_{n}$ be a sequence of finite sets which increase to $K = \{\gamma\in\Gamma: [\gamma,x]\notin F\}$. Choose $v_{0} = x_{1, n_{0}}$ so that if $\gamma_{i}\sim_{x}\gamma_{j}$, then $\gamma_{i}|_{v_{0}} = \gamma_{j}|_{v_{0}}$. For $i\leq m$ and $n\in\mathbb{N}$, define $\mathcal{U}_{i} = \mathcal{Z}(\gamma_{i}v_{0}v^{*}_{0})$ and  $\mathcal{K}_{n} = \bigcup_{\gamma\in H_{n}}\mathcal{Z}(\gamma)$. Since $F$ is persistent, Proposition \ref{prp:persistent_char} [$(1)$$\implies$$(2)$] implies for every $n\in\mathbb{N}$, there is $v'_{n}\in x_{1,n}X^{*}$ and $\mathcal{Z}(v'_{n}v'^{*}_{n})\subseteq s(\text{int}\big(\bigcap_{i} \mathcal{U}_{i}\setminus \mathcal{K}_{n}\big))$. Therefore, 
\begin{enumerate}
    \item $\gamma_{i}(v'_{n}) = \gamma_{j}(v'_{n})=: w'_{n}$  and $\gamma_{i}|_{v'_{n}} = \gamma_{j}|_{v'_{n}} =:\eta_{n}$ for all $i,j\leq m$, $n\in\mathbb{N}$, and
    \vspace{0.25\baselineskip}
    \item if $\gamma\in H_{n}$, then for every $u_{0}\in X^{*}$, there is $u_{1}\in X^{*}$ such that $\gamma(v'_{n}u_{0}u_{1})\neq w'_{n}\eta_{n}(u_{0}u_{1})$.
\end{enumerate}
By the second property, we may apply an induction argument to the finite set $H_{n}$ to find $u_{n}\in X^{*}$ such that $v_{n} := v'_{n}u_{n}$ satisfies $\gamma(v_{n})\neq w'_{n}\eta(u_{n})$ for all $\gamma\in H_{n}$. It follows that $(v_{n})$ is an $x$-regular sequence for $F$.
\end{proof}
The covering properties of persistent sets and regular sets are also related. The following definitions will be convenient for the present and future.  For $x\in X^{\omega}$, let
\begin{equation}
    \Gamma_{x} = \{\gamma\in\Gamma:\gamma(x) = x\},\qquad\Gamma^{\circ}_{x} = \{\gamma\in\Gamma:\gamma\sim_{x} e\}.
\end{equation}
Note that $\gamma\Gamma^{\circ}_{x}\mapsto [\gamma, x]$ defines a bijection $\Upsilon_{x}:\Gamma/\Gamma^{\circ}_{x}\to (\mathcal{J}_{\:\!\Gamma,\:\! X})_{x}$ that restricts to an isomorphism $\Gamma_{x}/\Gamma^{\circ}_{x}\to (\mathcal{J}_{\:\!\Gamma,\:\! X})^{x}_{x}$ of groups.
\begin{prp}
\label{prp:alg_cover_reg_iff_alg_cover_per}
    Let $(\Gamma, X)$ be a self-similar group and $x\in X^{\omega}$. Then, $\Gamma$ is algebraically covered by $x$-regular sets if and only if $(\mathcal{J}_{\:\!\Gamma,\:\! X})_{x}$ is algebraically covered by  persistent sets.
\end{prp}
\begin{proof}
    Let $\text{Reg}(x) = \{F\subseteq \Gamma:F\text{ is }x\text{-regular}\}$, $\text{Per}(x) = \{K\subseteq (\mathcal{J}_{\:\!\Gamma,\:\! X})_{x}:K\text{ is persistent}\}$, and $q:\Gamma\to \Gamma/\Gamma_{x}^{\circ}$ the quotient map. Identify $(\mathcal{J}_{\:\!\Gamma,\:\! X})_{x}$ with $\Gamma/\Gamma^{\circ}_{x}$ via $\Upsilon_{x}$. Then, Proposition \ref{prp:reg_iff_per} implies 
    \begin{equation*}
        \text{Reg}(x) = \{F\subseteq \Gamma:F\text{ is finite and }q(F)\in \text{Per}(x)\}.
    \end{equation*}
     Choose a section $\sigma_{e}:\Gamma/\Gamma_{x}^{\circ}\to \Gamma$ of $q$. For $\gamma\in \Gamma_{x}^{\circ}\setminus\{e\}$, let $\sigma_{\gamma} = \sigma_{e}\gamma$. Then, $(\sigma_{\gamma})_{\gamma\in \Gamma_{x}^{\circ}}$ are pairwise disjoint sections whose images cover $\Gamma$ such that $\sigma_{\gamma}(K)\in \text{Reg}(x)$ whenever $K\in \text{Per}(x)$.

    Now, if $\text{Per}(x)$ algebraically covers $\Gamma/\Gamma^{\circ}_{x}$, then $\sigma_{\gamma}(\text{Per}(x))$ algebraically covers $\im(\sigma_{\gamma})$, for all $\gamma\in\Gamma$. From the above, these images are disjoint and $\sigma_{\gamma}(\text{Per}(x))\subseteq \text{Reg}(x)$. Therefore, $\Gamma$ is algebraically covered by $\text{Reg}(x)$.

    For the converse, assume $\Gamma$ is algebraically covered by $\text{Reg}(x)$. Then, $\im(\sigma_{e})$ is algebraically covered by $\{F'= F\cap \im(\sigma_{e}): F\in\text{Reg}(x)\}$, which equals $\sigma_{e}(\text{Per}(x))$ by Proposition \ref{prp:reg_iff_per}. Therefore, $\Gamma/\Gamma^{\circ}_{x}\simeq \im(\sigma_{e})$ is algebraically covered by $\text{Per}(x)$.
\end{proof}
Now, our two main applications in this section follow as corollaries. 
\begin{prp}
\label{prp:nek_alg_simplicity_char}
    Let $(\Gamma, X)$ be a self-similar group. If $\Gamma\curvearrowright X^{\omega}$ satisfies the WCP and $\Gamma$ is algebraically covered by $x$-regular sets for every $x\in X^{\omega}$, then $\mathcal{O}_{\:\!\Gamma,\:\! X}$ is simple. The converse holds if $\Gamma_{x}/\Gamma^{\circ}_{x}$ satisfies Kirchberg's Factorization Property, for all $x\in X^{\omega}$.
\end{prp}
\begin{proof}
If $\Gamma$ is algebraically covered by its $x$-regular sets for every $x\in X^{\omega}$, then Proposition \ref{prp:alg_cover_reg_iff_alg_cover_per} implies $\mathcal{J}_{\:\!\Gamma,\:\! X}$ is algebraically covered by its persistent sets. Proposition \ref{prp:alg_cover_implies_J_zero} then implies $J_{\mathcal{J}} = \{0\}$ so that, assuming the WCP of $\mathcal{J}_{\:\!\Gamma,\:\! X}$, simplicity of $\mathcal{O}_{\:\!\Gamma,\:\! X}$ follows from Corollary \ref{cor:G_WCP_iff_J_WCP} and \ref{cor:G_J_zero_iff_J_J_zero}.

For the converse, by Corollary \ref{cor:G_WCP_iff_J_WCP} and \ref{cor:G_J_zero_iff_J_J_zero}, if $\mathcal{O}_{\:\!\Gamma,\:\! X}$ is simple, then $\mathcal{J}_{\:\!\Gamma,\:\! X}$ satisfies the WCP and $J_{\mathcal{J}} = 0$. Now, assuming $\mathcal{J}_{\:\!\Gamma,\:\! X} = \Gamma_{x}/\Gamma^{\circ}_{x}$ satisfies Kirchberg's Factorization Property, for all $x\in X^{\omega}$, Corollary \ref{cor:WCP_J_zero_char} applies to show $\mathcal{J}_{\:\!\Gamma,\:\! X}$ is algebraically covered by its persistent sets, so that, by Proposition \ref{prp:alg_cover_reg_iff_alg_cover_per}, $\Gamma$ is algebraically covered by its $x$-regular sets, for every $x\in X^{\omega}$.
\end{proof}

\begin{rmk}
    The converse of Proposition \ref{prp:nek_alg_simplicity_char} holds under the weaker assumption that the group generated by the locally finite essential subgroups at $x$ (see directly above equation \ref{eqn:fell_topology})  satisfies Kirchberg's Factorization Property, for all $x\in X^{\omega}$.
\end{rmk}

\begin{thm}
\label{thm:Nek_Kirch}
    Let $(\Gamma,X)$ be a self-similar group. Then, $\mathcal{O}_{\:\!\Gamma,\:\! X}$ is a  Kirchberg algebra if and only if the germ groupoid of $\Gamma\curvearrowright X^{\omega}$ is amenable and for every $x\in X^{\omega}$, $\Gamma$ is algebraically covered by $x$-regular sets.
\end{thm}
\begin{proof}
    By \cite[Theorem~2.18]{MS25}, $\mathcal{O}_{\:\!\Gamma,\:\! X}$ is nuclear if and only if $\mathcal{J}_{\:\!\Gamma,\:\! X}$ is amenable, and by the remark after \cite[Corollary~3.5]{N09}, if $C^{*}_{r}(\mathcal{G}_{\:\!\Gamma,\:\! X})$ is simple, then it is also purely infinite. The theorem then follows from Proposition \ref{prp:nek_alg_simplicity_char}.
\end{proof}

\subsection{Properties of Regular Sets}
\label{ss:reg}
We derive some properties of regular sets to aid in their calculation. First, we observe the collection of regular sets is translation invariant.
\begin{prp}
\label{prp:reg_invar}
    Let $(\Gamma, X)$ be a self-similar group. If $F\subseteq \Gamma$ is $x$-regular, then $\gamma F$ is $x$-regular and $\gamma F\gamma^{\scriptscriptstyle-1}$ is $\gamma(x)$-regular, for every $\gamma\in\Gamma$.
\end{prp}
\begin{proof}
    It is straightforward to check that if $(v_{n})$ is an $x$-regular sequence for $F$, then it is $x$ regular for $\gamma F$. Similarly, $(\gamma(v_{n}))$ is $\gamma(x)$-regular for $\gamma F \gamma^{\scriptscriptstyle-1}$.
\end{proof}

\begin{cor}
\label{cor:reduce_to_stab}
     Let $(\Gamma, X)$ be a self-similar group. Then $\Gamma$ is algebraically covered by $x$-regular sets if and only if $\Gamma_{x}$ is, if and only if  $\Gamma_{x}/\Gamma^{\circ}_{x}$ is algebraically covered by the image of the $x$-regular sets.
\end{cor}
\begin{proof}
Note that if $F$ is $x$-regular, then either $F\subseteq \Gamma_{x}$ or $F\cap \Gamma_{x} = \emptyset$. The first \enquote{only if} direction then follows. The \enquote{if} direction is a straightforward consequence of Proposition \ref{prp:reg_invar} - every $x$-regular set is a $\Gamma$-translate of an $x$-regular set of $\Gamma_{x}$. The last \enquote{if only if} follows from Proposition \ref{prp:alg_cover_reg_iff_alg_cover_per} and the fact that $\Upsilon_{x}:\Gamma_{x}/\Gamma^{\circ}_{x}\to (\mathcal{J}_{\:\!\Gamma,\:\! X})^{x}_{x}$ is an isomorphism identifying the image of regular sets in $\Gamma_{x}$ with persistent subsets of $(\mathcal{J}_{\:\!\Gamma,\:\! X})^{x}_{x}$.
\end{proof}
\begin{rmk}
    If $(\Gamma,X)$ is contracting, then $\Gamma_{x}/\Gamma^{\circ}_{x}$ can be identified with a finite subset of the \emph{nucleus}. In this way, using Proposition \ref{prp:nek_alg_simplicity_char} and Corollary \ref{cor:reduce_to_stab}, we can recover the characterization of simplicity in \cite{GNSA25} for the contracting case.\qed
\end{rmk}
\vspace{-5pt}
Now we investigate the invariance properties of regular sets with respect to the restriction map.
\begin{prp}
\label{prp:backwards_invar}
     Let $(\Gamma, X)$ be a self-similar group, $u\in X$ and suppose $K\subseteq \Gamma_{x}$ is $x$-regular. If $\{\gamma_{1},\dots,\gamma_{m}\}\subseteq \Gamma_{ux}$ surjects onto $K\cap \big(\Gamma_{ux}|_{u}\cdot\Gamma^{\circ}_{x}\big)  = \{\eta\in K: \eta\sim_{x}\gamma|_{u}\text{ for some }\gamma\in \Gamma_{ux}\}$ via the restriction $|_{u}$, then $\{\gamma_{1},\dots,\gamma_{m}\}$ is $ux$-regular. 
\end{prp}
\begin{proof}
Suppose $\{\gamma_{1},\dots,\gamma_{m}\}$ is as above and that $(v'_{n})$ is an $x$-regular sequence for $K$, with $\eta(v'_{n}) =: w'_{n}$. Suppose $\gamma\in\Gamma_{ux}$ is such that $\gamma(uv'_{n}) = uw'_{n}$ infinitely often. Then, $\gamma|_{u}\sim_{x}\eta$ for some $\eta\in K$. By definition of $\{\gamma_{1},\dots,\gamma_{m}\}$, there is $i\leq m$ such that $\eta\sim_{x}\gamma_{i}|_{u}$. Since $\gamma(u) = \gamma_{i}(u)$ it follows that $\gamma\sim_{ux}\gamma_{i}$. This proves $v_{n} = uv'_{n}$ is a $ux$-regular sequence for $\{\gamma_{1},\dots,\gamma_{m}\}$.
\end{proof}
Recall that a self-similar group $(\Gamma, X)$ is said to be \emph{fractal} if for every $u,v\in X$ and $\eta\in\Gamma$, there is $\gamma\in\Gamma$ such that $\gamma(u) = v$ and $\gamma|_{u} = \eta$. The converse of the above proposition holds in this case.
\begin{prp}
\label{prp:forward_invar}
    Let $(\Gamma, X)$ be a fractal self-similar group, $u\in X$ and $\{\gamma_{1},\dots,\gamma_{n}\}\subseteq \Gamma_{ux}$ a $ux$-regular set. Then, $\{\gamma_{1}|_{u},\dots,\gamma_{n}|_{u}\}$ is $x$-regular.
\end{prp}
\begin{proof}
    If $(v_{n})$ is $ux$-regular for $\{\gamma_{1},\dots,\gamma_{m}\}$, by passing to a subsequence if necessary, we may assume $v_{n} = uv'_{n}$ for all $n\in\mathbb{N}$. Write $\gamma_{1}|_{u}(v'_{n}) = w'_{n}$ for all $n\in\mathbb{N}$. Suppose  $\eta\in\Gamma$ is such that $\eta(v'_{n}) = w'_{n}$ for all $n\in\mathbb{N}$. Since $(\Gamma, X)$ is fractal, there is $\gamma\in\Gamma$ such that $\gamma(u) = u$ and $\gamma|_{u} = \eta$. Regularity of $(v_{n})$ implies there is $i\leq m$ such that $\gamma\sim_{ux}\gamma_{i}$. Therefore, $\eta\sim_{x}\gamma_{i}|_{u}$, proving the proposition.
\end{proof}
\begin{rmk}
    Note the above hypothesis can be weakened from fractal to surjectivity of the restriction map $\Gamma_{ux}\to \Gamma_{x}$. \qed
\end{rmk}
\vspace{-1\parskip}
Now, we record the invariance properties of 
\begin{equation}
    \text{A}(\Gamma, X) = \{x\in X^{\omega}:\Gamma\text{ is algebraically covered by }x\text{-regular sets}\},
\end{equation} which will help in our determination of simplicity for some specific example classes of Nekrashevych algebras in Section \ref{ss:mother_groups}. We denote by $\sigma:X^{\omega}\to X^{\omega}$ the shift map. 
\begin{cor}
\label{cor:alg_cover_invar}
     Let $(\Gamma, X)$ be a self-similar group. Then, $\mathrm{A}(\Gamma, X)$ is $\Gamma$-invariant and $\sigma^{\scriptscriptstyle-1}(\mathrm{A}(\Gamma, X))\\\subseteq \mathrm{A}(\Gamma, X)$. If $(\Gamma, X)$ is fractal, then 
     $\sigma(\mathrm{A}(\Gamma, X))\subseteq  \mathrm{A}(\Gamma, X)$.
\end{cor}
\begin{proof}
    $\Gamma$-invariance follows immediately from Proposition \ref{prp:reg_invar}. Suppose $x\in \text{A}(\Gamma, X)$ and $u\in X$. By Corollary \ref{cor:reduce_to_stab}, $\Gamma_{x}/\Gamma^{\circ}_{x}$ is algebraically covered by 
    \begin{equation*}
        \mathcal{U}(x) = \{K\cdot \Gamma^{\circ}_{x}: K\text{ is }x\text{-regular and }K\subseteq \Gamma_{x}\}.
    \vspace{-2pt}
    \end{equation*}
    The restriction map $\Gamma_{ux}\to \Gamma_{x}$, $\gamma\mapsto \gamma|_{u}$, passes down to an injection $\varsigma\colon\Gamma_{ux}/\Gamma^{\circ}_{ux}\to \Gamma_{x}/\Gamma^{\circ}_{x}$. Hence, $\varsigma^{-1}(\mathcal{U}(x)) = \{\varsigma^{-1}(U): U\in\mathcal{U}(x)\}$ algebraically covers $\Gamma_{ux}/\Gamma_{ux}^{\circ}$. Proposition \ref{prp:backwards_invar} implies $\varsigma^{-1}(\mathcal{U}(x))\subseteq \mathcal{U}(ux)$. Therefore, Corollary \ref{cor:reduce_to_stab} implies $ux\in \text{A}(\Gamma, X)$.

    Note that if $(\Gamma, X)$ is fractal, then $\varsigma$ is a bijection, and Proposition \ref{prp:forward_invar} implies $\varsigma\big(\mathcal{U}(ux)\big) = \mathcal{U}(x)$. So, if $ux\in \text{A}(\Gamma, X)$, then $x\in \text{A}(\Gamma, X)$.
\end{proof}

It turns out $x$-regular subsets containing the identity eventually restrict to finite subgroups.
\begin{prp}
\label{prp:finite_groups_in_stab}
    Let $(\Gamma, X)$ be a self-similar group. If $F\subseteq \Gamma$ is $x$-regular and $e\in F$, then there is $n\in\mathbb{N}$ such that $F|_{x_{1,n}}$ is a subgroup of $\Gamma_{\sigma^{n}(x)}$.
\end{prp}
\begin{proof}
    By Proposition \ref{prp:reg_iff_per} and \ref{prp:persistent_char} [$(3)$$\implies$$(1)$], $\Lambda = \{[\gamma, x]:\gamma\in F\}$ is a group. First, choose $n'\in\mathbb{N}$ such that $K = F|_{x_{1,n'}}$ satisfies $|K| = |\Lambda|$. The group operations for $\Lambda$ are then encoded in a finite relation set $R$ with respect to generators labeled by elements in $K$. Let $w = x_{n'+1, n}$ be such that if $\eta_{1}\eta_{2}\dots\eta_{m}\in R$, then $\eta_{1}|_{w}\eta_{2}|_{w}\dots\eta_{m}|_{w}  =e$. It follows that $F|_{x_{1,n}}$ is a subgroup of $\Gamma_{\sigma^{n}(x)}$.
\end{proof}

\begin{cor}
    Let $(\Gamma, X)$ be a self-similar group with $\Gamma_{x}$ torsion-free, for all $x\in X^{\omega}$. Then, $\mathcal{O}_{\:\!\Gamma,\:\! X}$ is simple if and only if $\mathcal{J}_{\:\!\Gamma,\:\! X}$ satisfies the WCP and every compact open subset of $\mathcal{J}_{\:\!\Gamma,\:\! X}$ is regular open.
\end{cor}
\begin{proof}
By Proposition \ref{prp:reg_invar} and \ref{prp:finite_groups_in_stab}, every $x$-regular set is a $\Gamma$-translate of a finite set $F\subseteq \Gamma_{x}$ such that $F|_{x[0,n]}$ is a finite subgroup of $\Gamma_{\sigma^{n}(x)}$, for some $n\in\mathbb{N}$. So, if the stabilizers are torsion-free, then the $x$-regular sets $\text{Reg}(x) = \{\gamma F: F\subseteq \Gamma_{x}^{\circ}\text{ finite}\}$ if $\{e\}$ is $x$-regular, and $\text{Reg}(x) = \emptyset$ otherwise. Therefore, $\text{A}(\Gamma, X) = X^{\omega}$ if and only if $\{e\}$ is $x$-regular, for all $x\in X^{\omega}$. By Proposition \ref{prp:reg_iff_per} and \ref{prp:persistent_char} [$(1)$$\iff$$(3)$], $\{e\}$ is $x$-regular if and only if $\{x\}$ is an essential subgroup. By \cite[Corollary~5.6]{H25}, $\{x\in X^{\omega}: \{x\}\text{ is not an essential subgroup}\}$ is the \emph{extremely dangerous points} $D_{0}$ of $\mathcal{J}_{\:\!\Gamma,\:\! X}$. By \cite[Lemma~4.18]{BGHL25}, $D_{0}=\emptyset$ for groupoids with totally disconnected unit spaces is equivalent to every compact open subset of $\mathcal{J}_{\:\!\Gamma,\:\! X}$ being regular open.
\end{proof}
\vspace{-3pt}
\subsection{Example: the Mother Groups}
\label{ss:mother_groups}
We now determine when the Nekrashevych algebra of a \emph{mother group} $M_{d,k}$ is simple. These groups were introduced in \cite{BKN10} to reduce the amenability problem for finite state polynomial activity group to that of the mother group in which they embed into. This approach has been successful so far, with the same work proving amenability of $M_{0,k}$ (and hence for bounded automata groups), and subsequently $M_{1,k}$ (linear activity) \cite{AAV13}.

 Fix $d\geq 0$ and $k\geq 2$. We recall the definition of $M_{d,k}$ by specifying the action and restriction map on generators. Let $X_{k}=\{0,\dots ,k-1\}$ and denote by $\text{Sym}(X_{k})$ the permutations of $X_{k}$. First, for $\sigma\in \text{Sym}(X_{k})$, we define a generator $\alpha_{-1,\sigma}$ by 
 \begin{equation*}
 \setlength{\belowdisplayskip}{3pt}
     \hspace{-3.75cm}\alpha_{-1,\sigma}(v) = \sigma(v),\hspace{0.75cm} \alpha_{-1,\sigma}|_{v} = v.
 \end{equation*}
 Next, for $0\leq i \leq d$ inductively define $\alpha_{i,\sigma}$ as
 \begin{equation*}
 \setlength{\abovedisplayskip}{-1pt}
     \hspace{-0.5cm}\alpha_{i,\sigma}(v) = v,\hspace{0.8cm}\qquad \alpha_{i,\sigma}|_{v} = \begin{cases}
                    \alpha_{i,\sigma} &\text{ if  }v=0  \\
                     \alpha_{i-1,\sigma} &\text{ if }v=1\\
                     e &\text{ otherwise. }
    \end{cases}
 \end{equation*}
 Now, let $\text{Sym}_{0}(X_{k})$ be the permutations fixing $0$, and for $\rho\in \text{Sym}(X_{k})$ define $\beta_{0,\rho}$ by
 \begin{equation*}
     \hspace{-1.1cm}\beta_{0,\rho}(v) = \rho(v),\hspace{1.1cm}\beta_{0,\rho}|_{v} = 
     \begin{cases}
                    \beta_{0,\sigma} &\text{ if  }v=0  \\
                     e &\text{ otherwise, }
    \end{cases}
 \end{equation*}
 and for $1\leq i\leq d$ inductively define $\beta_{i,\rho}$ as
 \begin{equation*}
      \hspace{-0.8cm}\beta_{i,\rho}(v) = v,\hspace{1.8cm} \beta_{i,\rho}|_{v} = \begin{cases}
                    \beta_{i,\rho} &\text{ if  }v=0  \\
                     \beta_{i-1,\rho} &\text{ if }v=1\\
                     e &\text{ otherwise. }
    \end{cases}
 \end{equation*}
 The \emph{Mother group} $M_{d,k}$ is the subgroup of $\text{Aut}(X^{*}_{k})$ generated by $\alpha_{i,\sigma}$ and $\beta_{j, \rho}$, for all  $-1\leq i\leq d$, $\sigma\in\text{Sym}(X_{k})$ and   $0\leq j\leq d$,  $\rho\in\text{Sym}_{0}(X_{k}).$ We will show the following.
\begin{thm}
\label{thm:simplicity_char_mother_groups}
    The Nekrashevych algebra of $(M_{d,k}, X_{k})$ is simple if and only if $d\in\{0,1\}$, $k=2$.
\end{thm}
\vspace{-1.6\parskip} 
The proof breaks up into cases which we prove through the course of this section. First we observe the action of $M_{d,k}$ is rather special at $0^{\infty}$. Let $D_{d,k}$ be the subgroup of $M_{d,k}$ generated by all $\alpha_{i,\sigma}$, $\beta_{j,\rho}$ as above, except for $i = -1$.
\begin{lem}
\label{lem:attractor}
For $\gamma\in M_{d,k}$ and $x = x_{1}x_{2}\dots\in X_{k}^{\omega}$ such that $x_{i}\neq 0$ for infinitely many $i\in\mathbb{N}$, there is $n\in\mathbb{N}$ such that $\gamma|_{x_{1,n}} = e$.
\vspace{-5pt}

On the other hand, if $\gamma\in D_{d,k}$, then $\gamma(0) = 0$ and $\gamma|_{0} = \gamma$. For all $\eta\in M_{d,k}$, there is $n\in\mathbb{N}$ such that $\eta|_{0^{n}}\in D_{d,k}$.
\end{lem}
\begin{proof}
    Restriction to $v\in X^{*}$ does not increase the word length $\ell(\gamma)$ of $\gamma\in M_{d,k}\setminus\{e\}$ with respect to the generators described above. If $x_{i}\neq 0$ infinitely often, $x$ contains infinitely many words $v\notin\{0,1\}$ or containing at least $d+1$ $1's$. In either case,  $\ell(\gamma|_{v}) < \ell(\gamma)$. Therefore, there is $n\in\mathbb{N}$ such that $\gamma|_{x_{1,n}}  =e$.

    The fact that $\gamma\in D_{d,k}$ satisfies $\gamma(0) = 0$ and $\gamma|_{0} = \gamma$ is readily verified on its generators. Therefore, if $\eta\in M_{d,k}$ fixes $0^{\infty}$ and $\eta =\eta_{1}\alpha_{\scriptscriptstyle-1,\sigma}\eta_{2}$, where $\eta_{1}\in M_{d,k}$, $\eta_{2}\in D_{d,k}$ and $\ell(\eta) = \ell(\eta_{1}) + 1 + \ell(\eta_{2})$, then $\ell(\eta|_{0}) = \ell(\eta_{1}|_{\sigma(0)}\eta_{2}|_{0}) <\ell(\eta)$. So, if we let $n\in\mathbb{N}$ be such that $\ell(\eta|_{0^{n}}) = \ell(\eta|_{0^{n+1}})$ (which exists because restriction does not increase word length), then $\eta|_{0^{n}}\in D_{d,k}$.
\end{proof}
We now see from Lemma \ref{lem:attractor} the extra hypothesis in Proposition \ref{prp:nek_alg_simplicity_char} is satisfied.
\begin{cor}
\label{cor:extra}
    The groups $(M_{d,k})_{x}\big/(M_{d,k})^{\circ}_{x}$ satisfy Kirchberg's Factorization Property for all $x\in X^{\omega}$.
\end{cor}
\begin{proof}
    If $x_{i}\neq 0$ for infinitely many $i\in\mathbb{N}$, then Lemma \ref{lem:attractor} shows $(M_{d,k})_{x}\big/(M_{d,k})^{\circ}_{x} = \{e\}$. Suppose $x = w0^{\infty}$ for some $w\in X^{n}$. The restriction map $|_{w}:(M_{d,k})_{x}\big/(M_{d,k})^{\circ}_{x}\to (M_{d,k})_{0^{\infty}}\big/(M_{d,k})^{\circ}_{0^{\infty}}$ is injective and the quotient map $D_{d,k}\to (M_{d,k})_{0^{\infty}}\big/(M_{d,k})^{\circ}_{0^{\infty}}$ is an isomorphism by Lemma \ref{lem:attractor}. In particular, we can identify $(M_{d,k})_{x}\big/(M_{d,k})^{\circ}_{x}$ with a subgroup of $M_{d,k}$. Since the action of $M_{d,k}$ on $X^{*}$ is faithful and preserves word length, $M_{d,k}$ is residually finite. Residual-finiteness passes to subgroups and is stronger than Kirchberg's Factorization Property, so the corollary follows.
\end{proof}
We can reduce checking when $M_{d,k}$ is algebraically covered by $x$-regular sets to the case $x = 0$.
\begin{cor}
\label{cor:reg_iff_*}
    $M_{d,k}$ is algebraically covered by $x$-regular sets, for all $x\in X_{k}^{\omega}$, if and only if $D_{d,k}$ is algebraically covered by the finite sets $\{\gamma_{1},\dots,\gamma_{m}\}\subseteq D_{d,k}$ for which there exists a sequence $(v_{n})\subseteq X^{*}_{k}$ such that
    \begin{enumerate}
        \item there is $u\in X_{k}\setminus\{0\}$, $v\in X_{k}$ such that $v_{n} = uvv'_{n}$ for all $n\in\mathbb{N}$,
        \vspace{0.25\baselineskip}
        \item $\gamma_{i}(v_{n}) = \gamma_{j}(v_{n}) =: w_{n}$ and $\gamma_{i}|_{v_{n}} = \gamma_{j}|_{v_{n}}$ for all $i,j\leq m$, and
        \vspace{0.25\baselineskip}
        \item if $\gamma\in D_{d,k}$ has $\gamma(v_{n}) = w_{n}$ infinitely often, then $\gamma = \gamma_{i}$ for some $i\leq m$.
    \end{enumerate}
\end{cor}
\begin{proof}
 By Lemma \ref{lem:attractor}, $(M_{d,k})_{x} = (M_{d,k})^{\circ}_{x}$ for all $x\in X^{\omega}$ with $x_{i}\neq 0$ infinitely often. Therefore, $M_{d,k}$ is algebraically covered by $x$-regular sets for such $x$. The remaining $x\in X_{k}^{\omega}$ are of the form $x = w0^{\infty}$ for some $w\in X^{*}$. By Corollary \ref{cor:alg_cover_invar}, if $M_{d,k}$ is algebraically covered by $0^{\infty}$-regular sets, then it is algebraically covered by $w0^{\infty}$-regular sets, for all $w\in X^{*}$. 
 
 Now, we characterize when $M_{d,k}$ is algebraically covered by $0^{\infty}$-regular sets. First, note that if $\eta\in (M_{d,k})_{0^{\infty}}$ and $n\in\mathbb{N}$ is such that $\gamma:= \eta|_{0^{n}}\in D_{d,k}$ (which exists by Lemma \ref{lem:attractor}), then $\gamma\sim_{0^{\infty}}\eta$ follows from the fact that $\gamma(0) = 0$ and $\gamma|_{0} = \gamma$. Therefore, the quotient map $D_{d,k}\to (M_{d,k})_{0^{\infty}}/(M_{d,k})^{\circ}_{0^{\infty}}$ is an isomorphism, and the collection of $0^{\infty}$-regular sets $\{\gamma_{1},\dots,\gamma_{n}\}\subseteq D_{d,k}$ surjects onto the image of all the $0^{\infty}$-regular sets. Corollary \ref{cor:reduce_to_stab} then implies $M_{d,k}$ is algebraically covered by $0^{\infty}$-regular sets if and only if $D_{d,k}$ is covered by the $0^{\infty}$-regular sets contained in $D_{d,k}$.

 We show $0^{\infty}$-regular subsets of $D_{d,k}$ are characterized by the existence of $(v_{n})\subseteq X^{*}$ satisfying $(1)-(3)$ above. First, if $(v_{n})\subseteq X^{*}$ satisfy $(1)-(3)$ above, then it is a straightforward check using Lemma \ref{lem:attractor} that $(0^{n}v_{n})$ is a $0^{\infty}$-regular sequence for $\{\gamma_{1},\dots,\gamma_{m}\}$. For the converse, assume $(v_{n})$ is a $0^{\infty}$-regular sequence for $\{\gamma_{1},\dots,\gamma_{m}\}$. Then, $(v_{n}\alpha)$ remains $0^{\infty}$-regular, for any $\alpha\in X^{*}$, so we may assume there are  $u\in X_{k}\setminus \{0\}$, $v\in X_{k}$ and $(k_{n})\subseteq \mathbb{N}$ such that $v_{n} = 0^{k_{n}}uv v'_{n}$ for all $n\in\mathbb{N}$. Note that $(uv v'_{n})$ satisfies $(1)$ and $(2)$. If $\gamma\in D_{d,k}$ satisfies $\gamma(uvv'_{n}) = \gamma_{1}(uvv'_{n})$ infinitely often, then $\gamma(0^{k_{n}}) = 0^{k_{n}}$, $\gamma|_{0^{k_{n}}} = \gamma$ implies $\gamma(v_{n}) = \gamma_{1}(v_{n})$ infinitely often, and therefore $\gamma\sim_{0^{\infty}}\gamma_{i}$ for some $i\leq m$. Then, $\gamma|_{0^{n}} = \gamma$ for all $n$ implies $\gamma = \gamma_{i}$. Therefore, $(uvv'_{n})$ satisfies $(3)$.
 \end{proof}
We will call sets $\{\gamma_{1},\dots,\gamma_{m}\}\subseteq D_{d,k}$ and $(v_{n})\subseteq X^{*}_{k}$ satisfying $(1)-(3)$ above \emph{$\bigstar$-sets} and \emph{$\bigstar$-sequences}, respectively. 

We now establish Theorem \ref{thm:simplicity_char_mother_groups} in the cases where there are only infinite essential subgroups at $0^{\infty}$, which is to say there are no $\bigstar$-sets.
\begin{prp}
    If $d\geq 2$ or $d=1$ and $k\geq 3$, then there are no $\bigstar$-sets. Consequently, the Nekrashevych algebra of $(M_{d,k}, X_{k})$ in these cases is not simple.
\end{prp}
\begin{proof}
For any $d\geq 1$, $k\geq 2$, let $s$ be the permutation swapping $0$ and $1$. First, we show $\lambda = \alpha_{0,s}\alpha_{1,s}$ is torsion-free. Consider $\eta  = \alpha_{-1,s}\alpha_{0,s}$. Note that $\eta|_{0} = \alpha_{0,s}$, $\eta|_{1} = \alpha_{-1,s}$, so that $\eta^{2}|_{0} = \eta$. Suppose $\eta$ was torsion of degree $n$. Since $\eta$ acts as $s$ on $X_{k}$, $n = 2m$ for some $m\in\mathbb{N}$. Therefore $e = (\eta^{2})^{m}|_{0} = \eta^{m}$, contradicting minimality of $n$. Therefore, $\eta$ is torsion-free, and so is $\lambda$ since it fixes $1$ and $\lambda|_{1} = \eta$.

Fix a sequence $(v_{n}) = (uvv'_{n})\subseteq X^{*}_{k}$, where $u\in X_{k}\setminus\{0\}$ and $v\in X_{k}$. We show $(v_{n})$ cannot be a $\bigstar$-sequence. The proof splits into two cases.

Assume $d=1$ and $k\geq 3$. In this case, $\lambda$ defined above fixes $12X^{\omega}$. Let $\rho\in \text{Sym}_{0}(X_{k})$ be such that $\rho(1) = u$ and let $\sigma\in \text{Sym}(X_{k})$ be such that $\sigma(2) = v$. Then, $(\beta_{0,\rho}\alpha_{0,\sigma})\lambda(\beta_{0,\rho}\alpha_{0,\sigma})^{\scriptscriptstyle-1}$ fixes $uvX^{\omega}$ and is torsion-free. Therefore, $(v_{n})$ cannot be a $\bigstar$-sequence.

Now, assume $d\geq 2$ and $k\geq 2$, and consider $\gamma = \alpha_{0,s}\alpha_{2,s}\alpha_{0,s}\alpha_{1,s}$, which fixes $10X^{\omega}$. Moreover, $\gamma(11) = 11$ and $\eta:= \gamma|_{11} = \alpha_{1,s}\alpha_{-1,s}$ is torsion-free since $\eta^{2}$ fixes $1$ and $\eta^{2}|_{1} = \lambda$, which is torsion-free by the above. Therefore, $\gamma$ is torsion-free. Let $\rho\in \text{Sym}_{0}(X_{k})$ be such that $\rho(1) = u$. and $\sigma\in \text{Sym}(X_{k})$ such that $\sigma(0) = v$. Then, $(\beta_{0,\rho}\alpha_{0,\sigma})\gamma(\beta_{0,\rho}\alpha_{0,\sigma})^{\scriptscriptstyle-1}$ fixes $uvX^{\omega}$ and is torsion-free. Therefore, $(v_{n})$ cannot be a $\bigstar$-sequence.

Since for the above cases of $d$ and $k$ there are no $\bigstar$-sequences, Corollary \ref{cor:reg_iff_*} establishes $M_{d,k}$ is not algebraically covered by its regular sets. The extra hypothesis in the converse of Proposition \ref{prp:nek_alg_simplicity_char} holds (by Corollary \ref{cor:extra}), so we may apply the converse to conclude the Nekrashevych alegbras for $M_{d,k}$, $d$ and $k$ as above, are not simple. 
\end{proof}
Now, we establish Theorem \ref{thm:simplicity_char_mother_groups} in the cases where every $\{x\}$, $x\in X^{\omega}$, is a limit of Hausdorff units in the Fell topology. 
\begin{prp}
    If $d\in \{0,1\}$ and $k=2$, then $\{e\}$ is a $\bigstar$-set. Consequently, The Nekrashevych algebra of $(M_{0,2}, X_{2})$ is simple.
\end{prp}
\begin{proof}
     If $d=0$ and $k=2$, then $D_{0,2} = \langle \alpha_{0,s}\rangle\simeq \mathbb{Z}/2\mathbb{Z}$, where $s:\{0,1\}\to \{0,1\}$ is the non-trivial permutation. Since $\alpha_{0,s}(11)\neq 11$, $v_{n} = 11$ is a $\bigstar$-sequence for $\{e\}$.
     
     For $d=1$ and $k=2$, $D_{1,2} = \langle \alpha_{0,s},\alpha_{1,s}\rangle$. We show no $\gamma\in D_{1,2}$ fixes $1^{\infty}$. Since $\alpha^{2}_{0,s} = \alpha_{1,s}^{2} = e$, $D_{1,2}$ is a quotient of the infinite Dihedral group. Consequently, every element $\gamma\in D_{1,2}$ can be written as either $\gamma = (\alpha_{0,s}\alpha_{1,s})^{n}$ or $\gamma = \alpha_{0,s}(\alpha_{0,s}\alpha_{1,s})^{n}$ for some $n\in\mathbb{Z}$. 
     
     First, suppose for the sake of contradiction that $\gamma = (\alpha_{0,s}\alpha_{1,s})^{n}$ fixes $1^{\infty}$ and $n\neq 0$. Then, $\eta_{0}: = \gamma|_{1} = (\alpha_{-1,s}\alpha_{0,s})^{n}$ fixes $1^{\infty}$. Since $\eta_{0}$ acts as $s^{n}$ on the first level, we must have $n = 2m_{0}$, and $\eta_{1}: = \eta_{0}|_{1} = (\alpha_{0,s}\alpha_{-1,s})^{m_{0}}$ fixes $1^{\infty}$. Repeating this argument inductively, we eventually arrive at a restriction $\gamma|_{1^{k}} = \alpha_{0,s}\alpha_{-1,s}$ or $\gamma|_{1^{k}} = \alpha_{-1,s}\alpha_{0,s}$, but neither of these fix $1^{\infty}$, a contradiction. 
     
     Now, suppose $\gamma = \alpha_{0,s}(\alpha_{0,s}\alpha_{1,s})^{n}$ fixes $1^{\infty}$. Then, $\eta_{0}:= \gamma|_{1} = \alpha_{-1,s}(\alpha_{-1,s}\alpha_{0,s})^{n}$ fixes $1^{\infty}$. Note that $n = 2m_{0}+1$ necessarily, and $\eta_{1} := \eta_{0}|_{1} = \alpha_{-1,s}(\alpha_{0,s}\alpha_{-1,s})^{m_{0}}$ fixes $1^{\infty}$. Note that $m_{0}\neq 0$, so we can repeat this calculation once more to obtain $\eta_{2}:= \eta_{1}|_{1} = \alpha_{0,s}(\alpha_{-1,s}\alpha_{0,s})^{m_{1}}$ which must fix $1^{\infty}$, where $m_{0} = 2m_{1} +1$. Now, $m_{1}\neq 0$ necessarily and $\eta_{2}$ acts as $s^{m_{1}}$ on $X_{k}$ and hence $m_{1} = 2m_{2}$, $\eta_{3}:= \eta_{2}|_{1} = \alpha_{-1,s }(\alpha_{0,s}\alpha_{-1,s})^{m_{2}}$. The element is of the same form as $\eta_{1}$, so we may repeat this argument inductively to eventually arrive at a restriction $\gamma|_{1^{k}}$ of the form $\alpha_{-1,s}$, $\alpha_{0,s}$, $\alpha_{-1,s}\alpha_{0,s}\alpha_{-1,s}$, which do not fix $1^{\infty}$, a contradiction.
     
     We have shown no $\gamma\in D_{1,2}\setminus\{e\}$ fixes infinitely many $(1^{n})$, proving it is a $\bigstar$-sequence for $\{e\}$.

    Since the collection of $\bigstar$-sets is invariant under translation, it follows that $D_{0,2}$ and $D_{1,2}$ are algebraically covered by $\bigstar$-sets. Therefore, Corollary \ref{cor:reg_iff_*} implies $M_{0,2}$ and $M_{1,d}$ are algebraically covered by their $x$-regular sets, for all $x\in X^{\omega}$. By \cite{BKN10}, $M_{0,2}$ is amenable and by \cite{AAV13} $M_{1,2}$ is amenable, so it follows from Theorem \ref{thm:Nek_Kirch} that $\mathcal{O}_{M_{0,2}, X_{2}}$ and $\mathcal{O}_{M_{1,2}, X_{2}}$ are simple.
\end{proof}
We establish Theorem \ref{thm:simplicity_char_mother_groups} in the remaining cases where there exists finite essential subgroups at $0^{\infty}$, but nonetheless their cosets do not algebraically cover the isotropy group at $0^{\infty}$. First, we describe $D_{0,k}$.
\begin{prp}
\label{prp:identifications}
    If $\gamma\in D_{0,k}$, $u\in X_{k}\setminus\{0\}$ and $v\in X_{k}$, then $\gamma|_{uv} = e$. Moreover, the map $D_{0,k}\to \mathrm{Aut}\big((X_{k}\setminus\{0\})\times X_{k}\big)$ is an isomorphism, where we regard $(X_{k}\setminus\{0\})\times X_{k}$ with its natural tree stucture.
\end{prp}
\begin{proof}
    If $u\in X_{k}\setminus\{0\}$, then $\beta_{0,\rho}|_{u}  = e$ and $\alpha_{0,\sigma}|_{u} = e$ or $\alpha_{0,\sigma}|_{u} = \alpha_{-1,\sigma}$. Consequently,  any $\gamma\in D_{0,k}$ restricts to some element in $\langle \alpha_{-1,\sigma}:\sigma\in \text{Sym}(X_{k})\rangle$. Since $\alpha_{-1,\sigma}|_{v} = e$ for any $v\in  X_{k}$, the first part of the proposition follows.

    Now, suppose $\gamma(uv) = uv$ for all $u\in X_{k}\setminus\{0\}$ and $v\in X_{k}$. Every $x\in X^{\omega}\setminus\{0^{\infty}\}$ can be written as $0^{n}uv y$ for such $u,v$. Lemma \ref{lem:attractor} implies $\gamma(0^{n}) = 0^{n}$, $\gamma|_{0^{n}} = \gamma$, so $\gamma$ fixes $x$. Hence, $\gamma = e$, proving $D_{0,k}\to \mathrm{Aut}\big((X_{k}\setminus\{0\})\times X_{k}\big)$ is injective.

    To prove surjectivity, note that $\mathrm{Aut}\big((X_{k}\setminus\{0\})\times X_{k}\big)$ is generated by automorphisms which act trivially on the second level, and the elements $\delta_{u,\sigma}$ which act trivially on the first level, and satisfy $\delta_{u,\sigma}|_{u} = \sigma$, $\delta_{u,\sigma}|_{u'} = e$ otherwise. The image of the elements $\beta_{0,\rho}$, $\rho\in \text{Sym}_{0}(X_{k})$ is the first set of generators. If we let $\rho_{u}$ be the permutation of $X_{k}\setminus\{0\}$ swapping $1$ with $u$, then the image of the elements $\beta_{0,\rho_{u}}\alpha_{0,\sigma}\beta^{\scriptscriptstyle-1}_{0,\rho_{u}}$ for $u\in X_{k}$, $\sigma\in\text{Sym}(X_{k})$ is the second set of generators.
\end{proof}
Now, we identify the $\bigstar$-sets in $D_{0,k}$.
\begin{cor}
\label{cor:*_sets}
    Under the isomorphism $D_{0,k}\to \mathrm{Aut}\big((X_{k}\setminus\{0\})\times X_{k}\big)$, the  $\bigstar$-sets are the cosets of the stabilizer subgroups $\mathrm{Aut}_{uv}\big((X_{k}\setminus\{0\})\times X_{k}\big)$, for $u\in X_{k}\setminus\{0\}$, $v\in X_{k}$.
\end{cor}
\begin{proof}
Let $v_{n} = uv$, $u\in X_{k}\setminus\{0\}$ and $v\in X_{k}$. By Proposition \ref{prp:identifications},  for every $\gamma\in D_{0,k}$ such that $\gamma(uv) = uv$, we have $\gamma|_{uv}  = e$. Therefore, the stabilizer subgroup of $D_{0,k}$ for $uv$ is a $\bigstar$-set. Conversely, suppose $(v_{n}) = (uvv'_{n})$ is a $\bigstar$-sequence for $\{\gamma_{1},\dots\gamma_{n}\}$ which contains $e$. Then, every $\gamma_{i}$ fixes $uv$, and contains every element $\gamma$ fixing $uv$, since $\gamma|_{uv}  = e$. Therefore, the $\bigstar$-sets containing $e$ are precisely the stabilizer subgroups for $uv$. The corollary then follows by translation invariance of the collection of $\bigstar$-sets.
\end{proof}
Finally, the remaining cases of Theorem \ref{thm:simplicity_char_mother_groups} follow as a simple consequence of the Orbit-Stabilizer Theorem and our above identifications.
\begin{prp}
    If $k > 2$, $M_{0,k}$ is not algebraically covered by its $\bigstar$-sets. Consequently, the Nekrashevych algebra of $(M_{0,k}, X_{k})$ is not simple for $k > 2$.
\end{prp}
\begin{proof}
    By the Orbit Stabilizer Theorem, there are $\big|(X_{k}\setminus\{0\})\times X_{k}\big| = (k-1)k$ distinct cosets of the subgroup $\Gamma_{uv} = \mathrm{Aut}_{uv}\big((X_{k}\setminus\{0\})\times X_{k}\big)$ in $\Gamma = \mathrm{Aut}\big((X_{k}\setminus\{0\})\times X_{k}\big)$. Therefore, there is at most $(k-1)^{2}k^{2}$ equations of the form
    \begin{equation}
    \label{eqn:star}
        \sum_{\eta\in \gamma\Gamma_{uv}}a_{\eta} = 0,\text{ }\gamma\in \Gamma, \text{ }uv\in (X_{k}\setminus\{0\})\times X_{k}.
    \end{equation}
Note that elements $\rho\in \text{Sym}(X_{k}\setminus\{0\})$ and  $(\sigma_{u})_{u\in X_{k}\setminus\{0\}}\subseteq\text{Sym}(X_{k})$ uniquely define $\gamma\in\Gamma$. Hence, $\text{dim}(\mathbb{C}[\Gamma]) = |\Gamma| = (k-1)!(k!)^{k-1} > (k-1)^{2}k^{2}$ for $k >2$, so that the Rank-Nullity Theorem implies the existence of a non-zero solution in $\mathbb{C}[\Gamma]$ to the equations in (\ref{eqn:star}). Corollary \ref{cor:*_sets}, \ref{cor:reg_iff_*} and Theorem \ref{thm:Nek_Kirch} (together with amenability of $M_{0,k}$ \cite{BKN10}) then imply the proposition.
\end{proof}
\section{Applications to Locally Euclidean Groupoids and Foliations}
\label{s:Fol}
 In this section we characterize, for the first time, the simplicity of the C*-algebra of a regular foliation. A foliation is \emph{regular} when every leaf has the same dimension, or equivalently, it admits a \emph{complete transversal}. The reduction of the holonomy groupoid to a complete transversal is \'etale, so in this way, we are able to apply Theorem \ref{thm:amen_l.f._iso_J_char}. Moreover, it is \emph{locally Euclidean}, and the following observation allows us to simplify the characterization considerably. We thank Julian Gonzales for communicating to us this consequence of Newman's Theorem.

\begin{prp}[Gonzales]
\label{prp:Julian}
    If $G$ is a locally Euclidean \'etale groupoid, then $\mathrm{Tor}(\overline{G^{0}})\subseteq \mathrm{int}\big(\mathrm{Iso}(G)\big)$.
\end{prp}
\begin{proof}
    Suppose $(x_{\lambda})\subseteq G^{0}$ converges to $g\in G^{x}_{x}$ with $g^{n} = x$. Let $U$ be an open bisection of $g$ such that $V:= U^{n}\subseteq G^{0}$, with $\alpha:s(U)\to r(U)$ the homeomorphism such that $\alpha(s(\tilde{g})) = r(\tilde{g})$, for all $\tilde{g}\in U$. Then,  $\alpha^{i}(V)\subseteq s(U)$ for all $i\leq n$, with $\alpha^{n}|_{V} = \text{id}_{V}$, so that the connected component $W$ of $\bigcap^{n}_{i=1}\alpha^{i}(V)$ containing $x$ satisfies $\alpha(W) = W$ and $\alpha^{n}|_{W}  =\text{id}_{W}$. Now, $x_{\lambda}\to g$ implies $W\cap U\neq \emptyset$, hence $\alpha(\tilde{x}) = \tilde{x}$ for a non-trivial open subset of $\tilde{x}\in W$. By Newman's Theorem \cite{N31}, any periodic homeomorphism of a connected locally Euclidean space that fixes an open set must be the identity. Hence, $\alpha = \text{id}_{W}$, so that $s^{-1}(W)\cap U\subseteq \text{Iso}(G)$. 
\end{proof}
Recall that a groupoid $G$ is \emph{effective} if $\text{int}(\text{Iso}(G))= G^{0}$.

\begin{thm}
\label{thm:loc_euc}
 Suppose $G$ is an effective locally Euclidean \'etale groupoid. Then, $J=0$ if and only if $G^{0}\setminus K\subseteq \overline{\mathrm{int}\big(G^{0}\setminus K\big)}$ for every compact $K\subseteq G$.
\end{thm}
\begin{proof}
First assume $G$ is covered by countably many bisections. By assumption and Proposition \ref{prp:Julian}, $\overline{G^{0}}$ is torsion-free. Since every essential subgroup is contained in $\overline{G^{0}}$, it follows that either $\mathcal{X}_{\mathrm{l.f}}(x) = \{x\}$ or $\mathcal{X}_{\mathrm{l.f}}(x) = \emptyset$. Proposition \ref{prp:persistent_char} [$(1)$$\iff$$(3)$] and Theorem \ref{thm:amen_l.f._iso_J_char} then implies $J = 0$ if and only if $\{x\}\in\mathcal{X}(x)$ for all $x\in G^{0}$. By Proposition \ref{prp:persistent_char} [$(3)$$\implies$$(2)$] (noting $G^{0}$ is a bisection for all $x\in G^{0}$), this is equivalent to $G^{0}\setminus K\subseteq \overline{\text{int}(G^{0}\setminus K)}$ for every compact $K\subseteq G$.

For the general case, note that either property under consideration holds if and only if it holds for every open subgroupoid covered by countably many bisections.
\end{proof}

\subsection{Applications to Foliations}
As in \cite[Section~4]{CM01}, the holonomy groupoid $G$ of a regular foliation has a reduction $G_{T}$ by a \emph{complete transversal} $T$ such that $T$ is locally Euclidean and $G_{T}$ is an effective \'etale groupoid. By \cite{T04}, $C_{r}^{*}(G)$ is Morita equivalent to $C_{r}^{*}(G_{T})$, so we can apply the above result to characterize simplicity of $G$ in terms of $G_{T}$. In this section we use the equivalence of $G_{T}$ with $G$ to translate the characterization in terms of $G_{T}$ to $G$. To remove unnecessary details about foliations, we work in an abstract setting.

For an open topological groupoid $G$, we say a continuous map $\iota:T\to G^{0}$ is a \emph{complete transversal} if 
\begin{equation*}
    \pi: G{}_{s}\!\times_{\iota} T\to G^{0},\text{ }(g,t)\mapsto r(g),
\end{equation*}
is an open surjection. The \emph{reduction to }$T$ is $G_{T} = T{}_{\iota}\!\times_{r} \!G {}_{s}\!\times_{\iota} T$. With the obvious groupoid operations, $G_{T}$ is an open topological groupoid. We will frequently identify the unit space $G^{0}_{T} = \{(t, \iota(t), t): t\in T\}$ with $T$.

We say $g\in G$ is \emph{Hausdorff} if every net converging to $g$ converges to no other element, and $g\in G$ is \emph{approximately Hausdorff} if there is a net of Hausdorff elements with $g$ as its unique accumulation point. Note that $G$ is Hausdorff if and only if every $g\in G$ is Hausdorff. We will say $G$ is \emph{approximately Hausdorff} if every $g\in G$ is approximately Hausdorff. 

\begin{lem}
\label{lem:HD_invar}
  Let $G$ be an open topological groupoid. Then, $g\in G$ is Hausdorff if and only if $s(g)$ is, if and only if $r(g)$ is.
\end{lem}
\begin{proof}
    If there is a net $(g_{\lambda})$ converging to $g$ and $h$, then continuity of the groupoid operations implies $(g^{\scriptscriptstyle-1}_{\lambda}g_{\lambda}) =  (s(g_{\lambda}))$ converges to $s(g)$ and $g^{\scriptscriptstyle-1}h$. For the converse, if $(x_{\lambda})$ converges to $s(g)$ and $h$, then $s:G\to G^{0}$ open implies there is a net $(g_{\lambda})$ converging to $g$ such that $s(g_{\lambda}) = x_{\lambda}$. By continuity of the groupoid operations, $(g_{\lambda}) = (g_{\lambda}x_{\lambda})$ converges to $g$ and $gh$.
\end{proof}

\begin{lem}
\label{lem:AHD_invar}
  Let $G$ be an open topological groupoid. Then, $g\in G$ is approximately Hausdorff if and only if $s(g)$ is approximately Hausdorff, if and only if $r(g)$ is.
\end{lem}
\begin{proof}
    The proof is a straightforward application of Lemma \ref{lem:HD_invar} and the same argument in its proof.
\end{proof}

\begin{cor}
    If $G$ is an open topological groupoid with Hausdorff unit space $G^{0}$, then both the sets of Hausdorff units and approximately Hausdorff units are $G$-invariant. Furthermore, $G$ is approximately Hausdorff if and only if every unit is approximately Hausdorff.
\end{cor}
\begin{proof}
    Follows immediately from Lemma \ref{lem:HD_invar} and \ref{lem:AHD_invar}.
\end{proof}

\textbf{In what follows, we will assume} 
\begin{itemize}
    \item $G$ is a locally compact locally Hausdorff open topological groupoid.
    \item $T$ is a locally compact complete transversal, and
    \item $G^{0}$, $T$ are Hausdorff.
\end{itemize}
Note that $G_{T}$ shares the same properties above as $G$. With these assumptions, the closed subsets $\mathfrak{C}(G)$ equipped with the Fell topology is compact \cite{F62II}. It is easy to see $g\in G$ is Hausdorff if and only if the map $G\to \mathfrak{C}(G)$, $g\mapsto \{g\}$, is continuous at $g$, and $g\in G$ is approximately Hausdorff if and only if $\{g\}$ is the limit of singleton sets of Hausdorff elements in the Fell topology. We first investigate the continuity properties of $\iota$ with respect to the Fell topology.

\begin{lem}
\label{lem:iota_hom}
    Let $G$ and $T$ satisfy the above assumptions. If $(t_{\lambda})\subseteq T$ converges in the Fell topology on $\mathfrak{C}(G_{T})$ to $\textbf{t}$, then $\iota(t_{\lambda})$ converges in the Fell topology on $\mathfrak{C}(G)$ to $\iota(\textbf{t}) = \{h: (t,h,t)\in \textbf{t}\}$.
\end{lem}
\begin{proof}
Suppose a subnet $\iota(t_{\mu})$ converges to $\textbf{s}$, and let $h\in \textbf{s}$. Since $G^{0}$ is Hausdorff, we have $s(h) =\iota(t) = r(h)$, where $\{t\} = G^{0}\cap \textbf{t}$. For every open neighbourhood $U$ of $h$, $\iota(t_{\mu})\in U$ eventually, so that for every open neighbourhood $V$ of $t$, $t_{\mu} = (t_{\mu}, \iota(t_{\mu}), t_{\mu})\in V{}_{\iota}\!\times_{r} U {}_{s}\!\times_{\iota} U$ eventually. These open sets form a neighbourhood basis for $(t,h,t)$, and therefore $(t_{\mu})$ converges to $(t,h,t)$. Hence, $h\in \iota(\textbf{t})$. For the reverse inclusion, suppose $h\in \textbf{t}$ and $U$ is an open neighbourhood of $h$. Then, $t_{\mu}\in T{}_{\iota}\!\times_{r} U {}_{s}\!\times_{\iota} T$ eventually, which is equivalent to $\iota(t_{\mu})\in U$ eventually. We have proven every convergent subnet of $\iota(t_{\lambda})$ converges to $\iota(\textbf{t})$. By compactness of $\mathfrak{C}(G)$, it follows that $\iota(t_{\lambda})$ converges to $\iota(\textbf{t})$.
\end{proof}

Now, we see that Hausdorff units in $G$ are pulled back to Hausdorff units in $G_{T}$.

\begin{lem}
\label{lem:HD_push}
     Let $G$ and $T$ satisfy the above assumptions. Then, $t\in T$ is a Hausdorff unit in $G_{T}$ if and only if $\iota(t)$ is a Hausdorff unit in $G$.
\end{lem}
\begin{proof}
    If $\iota(t)$ is a Hausdorff unit in $G$, then Lemma \ref{lem:HD_invar} implies $t$ is a Hausdorff unit in $T$. For the converse, suppose $(x_{\lambda})\subseteq G^{0}$ converges to $\iota(t)$ and to $g\in G^{\iota(t)}_{\iota(t)}$. Since $\pi: G{}_{s}\!\times_{\iota} T\to G^{0}$ is open, there is a net $(t_{\lambda})\subseteq T$ converging to $t$ and a net $(g_{\lambda})\subseteq G$ converging to $\iota(t)$ such that $s(g_{\lambda}) = \iota(t_{\lambda})$ and $x_{\lambda} = r(g_{\lambda})$. By continuity of the groupoid operations, $(\iota(t_{\lambda})) = (g^{\scriptscriptstyle-1}_{\lambda}x_{\lambda}g_{\lambda})$ converges to $g$ as well. By the same argument as in the proof of Lemma \ref{lem:iota_hom}, it follows that $(t_{\lambda})$ converges to $(t,g,t)$. Since $t$ is Hausdorff, we have $g = \iota(t)$, proving the converse.
\end{proof}

\begin{prp}
\label{prp:approx_HD_invar}
    Let $G$ and $T$ satisfy the above assumptions. Then, $G$ is approximately Hausdorff if and only if $G_{T}$ is.
\end{prp}
\begin{proof}
If $G_{T}$ is approximately Hausdorff, then Lemma \ref{lem:HD_push} and \ref{lem:iota_hom} imply $\iota(t)$ is approximately Hausdorff, for all $t\in T$. Since $T$ is a complete transversal, for every $x\in G^{0}$, there is $t\in T$ and $g\in G$ such that $r(g) = x$ and $s(g) = \iota(t)$, and so Lemma \ref{lem:AHD_invar} implies every $x\in G^{0}$, and hence $G$, is approximately Hausdorff.

For the converse, let $t\in T$  and $(x_{\lambda})$ be a net of Hausdorff units converging to $\iota(t)$. Since $\pi: G{}_{s}\!\times_{\iota} T\to G^{0}$ is open, there are nets $(t_{\lambda})\subseteq T$, $(g_{\lambda})\subseteq G$ converging to $t$, $\iota(t)$ such that $s(g_{\lambda}) = \iota(t_{\lambda})$ and $r(g_{\lambda}) = x_{\lambda}$. By Lemma \ref{lem:HD_invar} and \ref{lem:HD_push}, $(t_{\lambda})$ is a net of Hausdorff units in $G_{T}$. Let $(t_{\mu})$ be a subnet such that $(\{t_{\mu}\})$ converges in the Fell topology to $\textbf{t}$. Suppose $(t,h,t)\in \textbf{t}$. Then, Lemma \ref{lem:iota_hom} implies $(x_{\mu}) = (g_{\mu}\iota(t_{\mu})g^{\scriptscriptstyle-1}_{\mu})$ converges to $h$, proving $h = \iota(t)$ and therefore $\textbf{t} = \{(t,\iota(t),t)\}$. 
\end{proof}
We can now characterize when the \enquote{singular ideal} of $C^{*}_{r}(G)$ is zero.
\begin{cor}
\label{cor:bigcor}
    Let $G$ be a second countable locally compact and locally Hausdorff groupoid with Hasudorff unit space which admits a second countable Hausdorff locally Euclidean complete transversal $T$ such that $G_{T}$ is \'etale and effective. Then, the ideal $J\trianglelefteq C^{*}_{r}(G)$ induced from the singular ideal $J_{T}\trianglelefteq C^{*}_{r}(G_{T})$ is zero if and only if $G$ is approximately Hausdorff.
\end{cor}
\begin{proof}
Note that if $G$ and $T$ are second countable, then so is $G_{T}$. Then, by Theorem \ref{thm:loc_euc} and Proposition \ref{prp:persistent_char} [$(2)$$\iff$$(3)$], $J_{T} = 0$ if and only if $G_{T}$ is approximately Hausdorff, if and only if, by Proposition \ref{prp:approx_HD_invar}, $G$ is approximately Hausdorff.
\end{proof}
\begin{rmk}
   The second countability assumption can be removed by extending the notion of persistent sets in Section \ref{ss:char_van_sing_ideal} to this setting and characterizing approximately Hausdorff elements $g\in G$ as the persistent singleton sets. This can be done since $G$ has a dense set of Hausdorff units whenever $G_{T}$ is covered by countably many bisections.\qed
   \vspace{-5pt}
\end{rmk}
Now, the main application of this section follows immediately.
\begin{thm}
\label{thm:hol}
    Let $\mathcal{H}_{\mathcal{F}, M}$ be the holonomy groupoid of a regular foliation $\mathcal{F}$ of a second countable manifold $M$. Then, $C^{*}_{r}(\mathcal{H}_{\mathcal{F}, M})$ is simple if and only if every leaf is dense in $M$ and $\mathcal{H}_{\mathcal{F}, M}$ is approximately Hausdorff.
\end{thm}
\begin{proof}
    Choose a complete transversal $T$ for $G  =\mathcal{H}_{\mathcal{F}, M}$ as in \cite[Section~4]{CM01}. Since $G_{T}$ is \'etale, effective and second countable, $C^{*}_{r}(G_{T})$ is simple if and only if $G_{T}$ is minimal and $J_{T} = 0$ by \cite[Theorem~4.10]{CEPSS19}. The theorem is then immediate from Corollary \ref{cor:bigcor} and the fact that $C^{*}_{r}(G)$ and $C^{*}_{r}(G_{T})$ are Morita equivalent \cite[Corollary~7.9]{T04}.
\end{proof}

\section{Appendix: Relative Weak Injectivity of Open Subgroupoid C*-algebras}

We prove the following folklore result which is needed in Section \ref{ss:Nek}.
\begin{lem}
\label{lem:wep_op}
    Let $G$ be an \'etale groupoid and $H$ an open subgroupoid. The inclusion $\mathcal{C}_{c}(H)\subseteq \mathcal{C}_{c}(G)$ induces a *-embedding $C^{*}(H)\subseteq C^{*}(G)$ admitting a weak expectation.
\end{lem}
\begin{proof}
Let $\mathcal{B}(G)$ be the  *-algebra consisting of the linear span of bounded Borel functions supported on open bisections of $G$. If $a\in \mathcal{B}(G)$, then $\Phi(a):=a|_{H}\in\mathcal{B}(H)$ since its support remains in a finite union of open bisections. We first show $\Phi$ is positive. For $b\in \mathcal{B}(G)$, we can always write $b = \sum_{i\leq m}b_{i}$, where $b_{i} = \sum_{j\leq n_{i}}b_{i, j}$ and $B_{i,j}:= \text{supp}(b_{i,j})$ such that
\begin{enumerate}
    \item $(B_{i,j})$ are pairwise disjoint,
      \vspace{0.25\baselineskip}
    \item $B_{i,j}$ is contained in an open bisection, for every $i\leq m,j\leq n_{i}$,
      \vspace{0.25\baselineskip}
    \item $S_{i}:= r(B_{i,j_{1}}) = r(B_{i,j_{2}})$ for all $j_{1}, j_{2}\leq n_{i}$, for all $i\leq m$, and
      \vspace{0.25\baselineskip}
    \item $(S_{i})$ are pairwise disjoint.
\end{enumerate}
Therefore, $b^{*}b = \sum_{i\leq m}b^{*}_{i}b_{i}$. So, to prove the claim, it suffices to prove positivity of $\Phi(b^{*}b)$ for $b = \sum_{j\leq m}b_{j}$, where $B_{j}:= \text{supp}(B_{j})$ are pairwise disjoint, $B_{j}$ is contained in an open bijesction $U_{j}$, and $S: = r(B_{j_{1}}) = r(B_{j_{2}})$ for all $j_{1}, j_{2}\leq m$.

Now, for $x\in S$, let $g_{j,x}\in B_{j}$ be such that $r(g_{j,x})  = x$. For each $i,j\leq m$ and $\emptyset\neq F\subseteq \{1,\dots, m\}$, choose $i_{F}\in F$ and define
\begin{equation*}
    S_{i,j} = \{x\in S: g^{\scriptscriptstyle-1}_{i,x}g_{j,x}\in H\}\text{ and }S_{F} = \bigcap_{j\in F}S_{i_{F},\;\! j}\setminus \bigcup_{j\notin F}S_{i_{F},\;\! j}.
\vspace{-2pt}
\end{equation*}
 Note that $S_{F}$ is independent of the choice $i_{F}\in F$. Since $(S_{F})$ are pairwise disjoint, if we let $b_{j,F}:= b_{j}\mathbbm{1}_{r^{-1}(S_{F})}$, then $b_{j,F}\in\mathcal{B}(G)$ ($\supp(b_{j,F})\subseteq U_{j}$) and $b_{F} = \sum_{j\in F}b_{j,F}$ satisfy $\Phi(b^{*}b) = \sum_{F}\Phi(b^{*}_{F}b_{F})$. Therefore, to prove the claim, it suffices to prove positivity of $\Phi(b^{*}b)$ for $b = \sum_{j\leq m}b_{j}$ such that 
 \begin{enumerate}
     \item $(B_{j})$ are pairwise disjoint,
       \vspace{0.25\baselineskip}
     \item $B_{j}$ is contained in an open bisection $U_{j}$ for every $j\leq m$,
       \vspace{0.25\baselineskip}
     \item $S:= r(B_{i}) = r(B_{j})$ for all $i,j\leq m$, and
       \vspace{0.25\baselineskip}
     \item $g^{\scriptscriptstyle-1}_{i,x}g_{j,x}\in H$ for all $x\in S$, for all $i,j\leq m$.
 \end{enumerate}
Assuming all that, for $i\leq m$, define $c_{i}\in\mathcal{B}(H)$ by letting $c_{i}(h) = b_{i}(g_{1,x}h)$ for $h = g^{\scriptscriptstyle-1}_{1,x}g_{i,x}$, $x\in S$, and $c_{i}(h) = 0$ otherwise. Because $\supp(c_{i})\subseteq (U^{\scriptscriptstyle-1}_{1}U_{j})\cap H$, we have $c_{i}\in\mathcal{B}(H)$. Moreover, $\Phi(b^{*}_{i}b_{j}) = c^{*}_{i}c_{j}$, so that $\Phi(b^{*}b) = c^{*}c$, where $c = \sum_{i\leq m}c_{i}$. We have shown $\Phi$ is positive.

To show $\Phi$ is completely positive, consider the amplifications $\Phi^{(n)}\!:M_{n}(\mathcal{B}(G))\to M_{n}(\mathcal{B}(H))$. Under the isomorphisms $M_{n}(\mathcal{B}(G))\simeq \mathcal{B}(R_{n}\times G)$ and $M_{n}(\mathcal{B}(H))\simeq \mathcal{B}(R_{n}\times H)$, where $R_{n}$ is the full equivalence relation on $n$ points, $\Phi^{(n)}$ becomes $\Phi:\mathcal{B}(R_{n}\times G)\to \mathcal{B}(R_{n}\times H)$ and is therefore positive. This proves complete positivity.

Now, let $\pi:\mathcal{C}_{c}(H)\to B(\mathcal{H})$ be the universal representation for $C^{*}(H)$. By \cite[Lemma~6.7]{BGHL25}, $\pi$ extends to a $*$-homomorphism $\tilde{\pi}:\mathcal{B}_{c}(H)\to \pi(C^{*}(H))''$, where $\mathcal{B}_{c}(H)$ is the *-algebra consisting of Borel functions with support contained in a compact. The proof of \cite[Lemma~6.7]{BGHL25}, however, shows the extension is well defined on the larger *-algebra of bounded Borel functions supported on finitely many open bisections (which is $ \mathcal{B}(H)$). 
Hence, $\tilde{\pi}\circ \Phi =:\Psi:\mathcal{C}_{c}(G)\to \pi(C^{*}(H))''$ is a well-defined c.p.c map such that $\Psi|_{\mathcal{C}_{c}(H)} = \pi$, so the lemma follows after extending $\Psi$ to $C^{*}(G)$ and  identifying $\pi(C^{*}(H))''$ with $C^{*}(H)^{**}$.
\end{proof}

\end{document}